\pdfoutput=1
\documentclass[reqno,11pt,a4paper]{amsart}
\usepackage[T1]{fontenc}
\usepackage[utf8]{inputenc}
\usepackage{lmodern}
\usepackage[english]{babel}
\usepackage[margin=25.8mm,headsep=6mm,headheight=14pt]{geometry}
\usepackage{amsmath,amssymb,amsthm,mathtools}
\usepackage{booktabs,array,tabularx,enumitem,microtype,tikz}
\usetikzlibrary{calc,positioning}
\usepackage{etoolbox,needspace}
\usepackage[hidelinks,hypertexnames=false,pdfauthor={Jakub Zabrzeski},pdftitle={The maximum chromatic number of (P6,K4)-free graphs}]{hyperref}
\newtheoremstyle{result}{8pt plus 2pt minus 1pt}{6pt plus 2pt minus 1pt}{\itshape}{}{\bfseries}{.}{.45em}{\thmname{#1 }\thmnumber{#2}\thmnote{ \textup{(#3)}}}

\theoremstyle{result}
\newtheorem{theorem}{Theorem}[section]
\newtheorem{lemma}[theorem]{Lemma}
\newtheorem{proposition}[theorem]{Proposition}
\newtheorem{corollary}[theorem]{Corollary}

\theoremstyle{definition}

\newcommand{\anti}[1]{\operatorname{anti}(#1)}

\newcommand{\file}[1]{\texttt{\detokenize{#1}}}
\setlist{topsep=4pt,itemsep=3pt,parsep=0pt,leftmargin=*}
\allowdisplaybreaks[1]
\makeatletter
\patchcmd{\@setauthors}{\@topsep30\p@}{\@topsep12\p@}{}{}
\patchcmd{\@setauthors}{\MakeUppercase{\authors}}{\authors}{}{}
\makeatother
\begin{document}
\title[Colouring $(P_6,K_4)$-free graphs]{The maximum chromatic number\\
of $(P_6,K_4)$-free graphs}
\author[J. Zabrzeski]{{\normalfont\small Jakub Zabrzeski}\\[1pt]
{\normalfont\scriptsize Faculty of Mathematics and Computer Science, Adam Mickiewicz University, Poznań, Poland}}
\date{15 December 2026}
\begin{abstract}
We prove, with the aid of a computer, that every graph with no induced path on six vertices and no clique of size four is seven-colourable. This is best possible. Indeed, let $r$ be the vertex of degree five of the Gr\"otzsch graph $W$. Substituting a copy of $W$ for each neighbour of $r$ gives a graph on $61$ vertices with chromatic number seven.
\end{abstract}
\maketitle
\section{Introduction}

All graphs in this paper are finite and simple. We denote the path
on $t$ vertices by $P_t$, and say that $G$ is $F$-free if no induced
subgraph of $G$ is isomorphic to $F$. As usual, $\chi(G)$ and
$\omega(G)$ denote the chromatic number and clique number of $G$,
respectively.

\begin{figure}[ht]
\centering
\begin{tikzpicture}[scale=.90,every node/.style={font=\small}]
\foreach \d in {0,7.3}{
\begin{scope}[xshift=\d cm]
\foreach \i in {0,1,2,3,4}{
 \coordinate (x\i) at ({90-72*\i}:2.2);
 \coordinate (y\i) at ({90-72*\i}:1.04);
}
\foreach \i in {0,1,2,3,4}{
 \pgfmathtruncatemacro{\j}{mod(\i+1,5)}
 \pgfmathtruncatemacro{\k}{mod(\i+4,5)}
 \draw[line width=.6pt] (x\i)--(x\j);
 \draw[thin] (x\j)--(y\i)--(x\k) (y\i)--(0,0);
}
\foreach \i in {0,1,2,3,4}{
 \fill (x\i) circle(2pt);
 \node at ({90-72*\i}:2.52) {$x_{\i}$};
 \ifdim\d pt<1pt
  \fill (y\i) circle(2pt);
  \node[fill=white,inner sep=.3pt,font=\scriptsize] at ({90-72*\i}:1.39) {$y_{\i}$};
 \else
  \node[circle,draw,fill=white,minimum size=5.7mm,inner sep=0pt,font=\footnotesize] at (y\i) {$W$};
 \fi
}
\fill (0,0) circle(2pt);
\node[fill=white,inner sep=.4pt] at (0,-.24) {$r$};
\end{scope}}
\draw[->,semithick] (2.92,0)--(4.38,0);
\end{tikzpicture}
\caption{Replace the five $y_i$ by copies of $W$. A line ending at a circle stands for all edges to that copy. The vertex $r$ has no neighbour on the outer pentagon.}
\label{example-fig}
\end{figure}
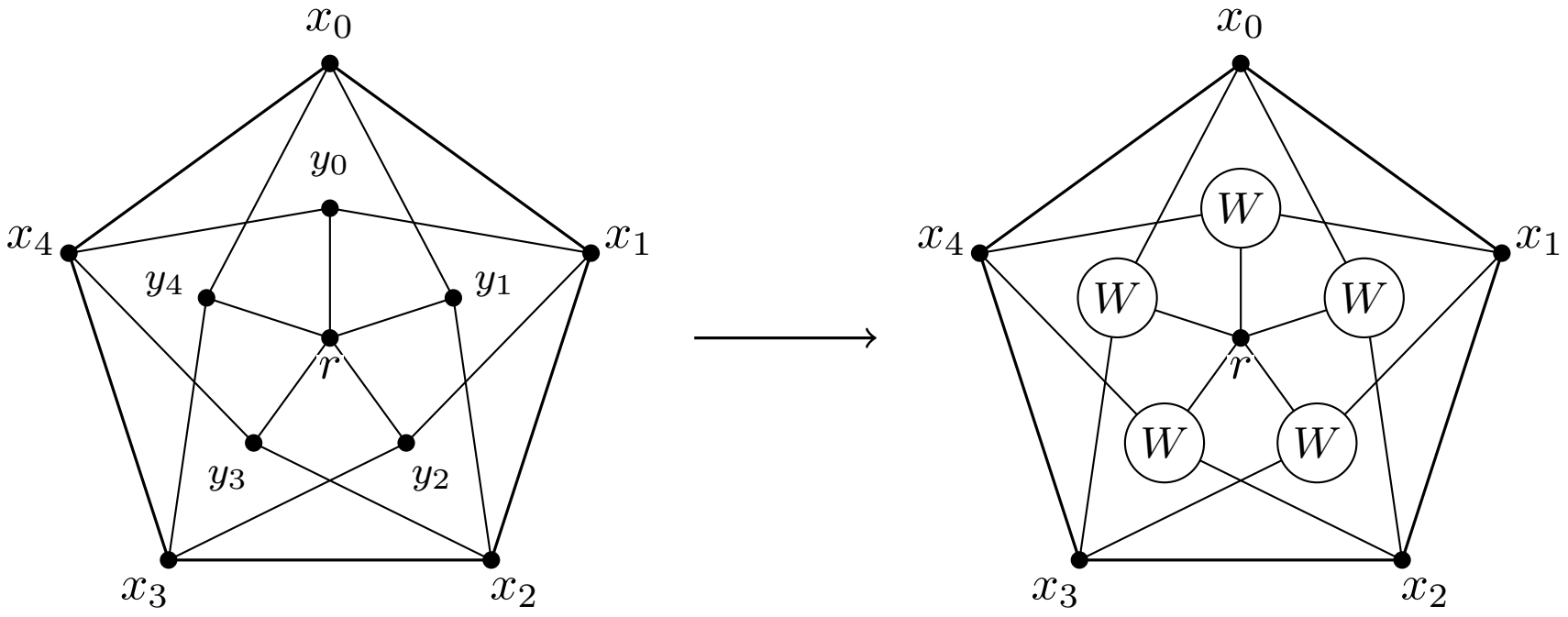

How large can the chromatic number of a $P_6$-free graph be if its
clique number is three? For clique number two the answer is four
(see~\ref{basic:cleb}), and an example attaining the bound is the
Gr\"otzsch graph $W$ of Figure~\ref{example-fig}. Now if $G$ is
$P_6$-free and $\omega(G)=3$,
the neighbours of any vertex of $G$ still induce a triangle-free graph,
so four colours suffice for them. It is perhaps less clear how many
more colours we might need for the rest of $G$. We shall use $W$
to construct a graph of clique number three for which we need
seven colours altogether. Our main result is that seven suffice.

\begin{theorem}\label{main}
If $G$ is $P_6$-free and $\omega(G)\leq 3$, then $\chi(G)\leq 7$. Moreover, seven colours are sometimes necessary.
\end{theorem}

We shall call a graph \emph{admissible} if it is both $P_6$-free
and $K_4$-free. Thus, writing $C(P_6,K_4)$ for the maximum of
$\chi(G)$ over all admissible graphs $G$, we have $C(P_6,K_4)=7$
by~\ref{main}.

For $P_6$-free graphs in general, Huang, Zhou and Zhou~\cite{HZZ} gave a quasi-polynomial bound on $\chi$ in terms of $\omega$. For $\omega\leq 3$ the bound of Gravier, Ho\`ang and Maffray~\cite{GHM} gives sixteen colours, and the recurrence of Oum~\cite[Theorem~2]{Oum} gives fifteen. Indeed, putting $t=6$ and $d=3$ in the latter, we obtain $B_2=3$, $F_2=4$, $T_3=\min\{3,4,5\}=3$, and consequently $B_3=11$ and $F_3=15$.

A \emph{diamond} is a $K_4$ with one edge deleted. Attaching a leaf to either vertex of degree three gives a \emph{dart}. Cameron, Huang and Merkel~\cite{CHM} proved that every diamond-free admissible graph is six-colourable. For dart-free admissible graphs Hong and Xu~\cite{HX} proved a bound of seven, subsequently reduced to six by Zhou and Lan~\cite{ZL}. Thus the example below, which requires seven colours, necessarily contains a dart.

We call a set of pairwise nonadjacent vertices \emph{stable}. Two disjoint sets are \emph{complete} to one another if all edges between them are present, and \emph{anticomplete} if none are. A set $M$ is a \emph{module} if every vertex outside $M$ is either complete or anticomplete to $M$. A graph is \emph{prime} if its only modules are the empty set, the singletons and the whole vertex set.

Let us first see how to get a graph requiring seven colours.
We use the following simple observation. Let $v$ be a vertex of
an admissible graph $G$, with $N(v)$ stable, and let $F$ be any
triangle-free $P_6$-free graph. Delete $v$, take a copy of $F$
and join each of its vertices to all the old neighbours of $v$ and
to no other vertex of $G\setminus v$. We say that we have
\emph{substituted} $F$ for $v$. (Thus the vertices of the copy of
$F$ form a module.)

The resulting graph is still admissible. A clique meeting both the old and the new vertices contains at most one old vertex and at most two new ones. An induced $P_6$ meeting both sets would contain just one new vertex, since the new vertices form a module and $P_6$ is prime. Indeed, a proper module of a path on at least four vertices, if it has at least two members, must consist of the two neighbours of some vertex. But one of these has a further neighbour that distinguishes them. Replacing the one new vertex of the path by $v$ would give an induced $P_6$ in the original graph.

Now suppose that $\chi(F)=4$, and that we have seven-coloured
$G\setminus v$. How many colours have we left for $F$? This
depends on how we coloured $N(v)$, even though $N(v)$ is stable.
For instance, take for $G$ a star with centre $v$ and four leaves.
If we give the leaves four different colours, only three are left
for $F$, whereas there is no difficulty if we give the leaves the
same colour. In general we can put back $F$ if and only if at most
three colours occur on $N(v)$. If we make several such substitutions
at pairwise nonadjacent vertices, we want \emph{one} colouring of the
remaining graph which does this for all their neighbourhoods.

\subsection*{An example}
Let $W$ be the Gr\"otzsch graph, obtained by applying the construction of Mycielski~\cite{Myc} to a pentagon. It has vertices $r,x_i,y_i$ for $i\in\mathbb Z/5\mathbb Z$ (there is only one $r$) and edges
\[
 x_ix_{i+1},\qquad y_ix_{i-1},\qquad y_ix_{i+1},\qquad ry_i .
\]
This graph is triangle-free and has chromatic number four. Indeed we may give each $y_i$ the colour of $x_i$ in a three-colouring of the pentagon, and use a fourth colour for $r$. Conversely, in a three-colouring, replacing the colour of every $x_i$ of colour $c(r)$ by $c(y_i)$ would give a two-colouring of the pentagon.

It is convenient to see $W$ inside the Clebsch graph $L$. Its vertices are the binary strings of length four, written as integers from 0 to 15. Two are adjacent when their sum over $\mathbb F_2$ belongs to
\[
 \{1,2,4,8,15\}.
\]
In the order $x_0,\ldots,x_4,y_0,\ldots,y_4,r$, the list
\begin{equation}\label{order}
 0,\ 4,\ 6,\ 9,\ 8,\qquad 12,\ 2,\ 11,\ 7,\ 1,\qquad 3
\end{equation}
induces $W$. To see that $L$ is $P_6$-free, write down the successive differences along a putative induced path. Any three consecutive differences are distinct, since a repetition gives a repeated vertex or a chord. Four consecutive differences cannot all be distinct, since their sum is the fifth generator. So five successive differences must read $a,b,c,a,b$. Their sum is $c$, making the ends adjacent.

Substitute a copy $W_i$ of $W$ for each $y_i$ in $W$. The graph so obtained is admissible and has $61$ vertices. Colour the pentagon on the $x_i$ with three colours. Since $r$ misses the pentagon it can take the colour of $x_0$. The same four further colours suffice for all five copies $W_i$.

Why do six colours not suffice? Suppose we have a six-colouring, with $r$ of colour 1. The three vertices $r,x_{i-1},x_{i+1}$ are complete to $W_i$, so between them they use at most two colours. Thus on every diagonal of the pentagon either an end has colour 1 or the ends have the same colour.

Delete from the pentagon the vertices of colour 1. There are at most two, and if there are two they are consecutive in the cycle formed by the diagonals. The remaining vertices are therefore connected by diagonals, so they all have the same colour. But at least three vertices remain, and two of them are consecutive on the original pentagon.

\subsection*{The proof of the upper bound}
In the example it was easy to satisfy all five requirements at once:
three colours sufficed for the pentagon and $r$ together. We shall
try to do much the same thing in the proof of the upper bound.

Let $G$ be a counterexample chosen as in Section~\ref{sec:reduce}.
We reverse the construction of the example. In each of the modules
chosen in that section we keep just one vertex, called a
\emph{marker}. Let $H$ be the graph that remains. There are
two useful facts about $H$: it is prime, and whenever a nonempty
connected set has no common neighbour, its antineighbourhood is
three-colourable.

Suppose first that there are no markers, that is, $G=H$. We can
apply the second assertion to a triangle, but we would like to
apply it to an edge, whose ends may well have a common neighbour.
In Section~\ref{sec:prime} we prove that the antineighbourhood of
every edge is three-colourable in this case. This is enough, as we
show in Section~\ref{sec:lastprime}. The last case there involves
an edge $ab$ of a triangle and two disjoint induced pentagons.
One of them is complete to $a$ and anticomplete to $b$, and for
the other it is the other way round.

If there are markers we can apply the second assertion straight
away to any edge incident with one of them. Most of the proof
concerns this case. We show that three colours suffice for the
union of all the marker neighbourhoods. This leaves four colours
for each of the modules, as we wanted. There is a difficulty, however.
The vertices outside the modules with no neighbour in any of them
may themselves need five or six colours. In that case we have to use
some of the three colours a second time. We shall see how to do this
in the last three sections preceding the proof of \ref{main}.

We shall several times fix a small induced subgraph and look at
the possible neighbourhoods of the remaining vertices in it.
Section~\ref{sec:finite} explains how a finite calculation of this
kind can be used when the order of $G$ is not bounded. The programs
and the data for these calculations accompany the paper.

\section{Short contacts and a separator}\label{sec:short}

We use $N(v)$ and $N[v]$ for the open and closed neighbourhoods of $v$. For a set $X$, $N(X)$ consists of the vertices outside $X$ with a neighbour in $X$, and $N[X]=X\cup N(X)$. Write
\[
  \anti{X}=V(G)\setminus N[X],\qquad N_X(v)=X\cap N(v).
\]
The graph in which these sets are taken will be indicated when necessary. We write $\anti{uv}$ for $\anti{\{u,v\}}$, and similarly for a triangle. We often identify a set with the subgraph it induces. A vertex \emph{sees} another if they are adjacent, and \emph{misses} it otherwise. A vertex sees a set if it has a neighbour in it, and is \emph{mixed} on the set if it has both a neighbour and a non-neighbour in it. All paths and cycles used as forbidden configurations are induced.

Randerath, Schiermeyer and Tewes~\cite{RST} showed that a connected triangle-free $P_6$-free graph that is not three-colourable is an induced subgraph of the Clebsch graph if no two distinct vertices $u,v$ satisfy $N(u)\subseteq N(v)$. We shall need to allow several vertices at the same position of the Clebsch graph. It will be useful to see how to recover the position of a vertex from its neighbours in just eleven of the positions.

\begin{lemma}\label{basic:cleb}
Let $C$ be a connected triangle-free $P_6$-free graph, and suppose that $\chi(C)>3$. Then $C$ contains a copy of $W$. Moreover, $C$ can be obtained from an induced subgraph of $L$ containing the eleven positions in \eqref{order} by substituting a nonempty stable set for each vertex. In particular every triangle-free $P_6$-free graph is four-colourable.
\end{lemma}
\begin{proof}
First let us find $W$. Choose $F$ induced in $C$, with as few vertices as possible subject to $\chi(F)>3$. Deleting any vertex of $F$ leaves a three-colourable graph, and so $\chi(F)=4$; that is, $F$ is \emph{4-vertex-critical}. Chudnovsky, Goedgebeur, Schaudt and Zhong~\cite[Table 1 and Appendix]{CGSZ} determined all $P_6$-free graphs with this property. There are 80 of them, but only one, $W$, is triangle-free.

(It matters here that $F$ was chosen among the \emph{induced} subgraphs of $C$. If we allow edge deletions as well, the corresponding list has only 24 members.) For the list of 80, \file{core/test/census.py} checks that the graphs are pairwise nonisomorphic, $P_6$-free and 4-vertex-critical, and that $W$ is the only one without a triangle. We rely on~\cite{CGSZ} for the completeness of the list.

Fix a copy of $W$ in $C$, labelled as in \eqref{order}. Each vertex
$v$ of $L$, whether in $W$ or not, gives us a set $T_v=N_W(v)$.
We shall use these sets to assign the vertices of $C$ to positions
in $L$.

First let $x\in C\setminus W$ have a neighbour in $W$. Of the
$2^{11}-1$ nonempty subsets of $W$ that we might take for $N_W(x)$,
just sixteen give neither a triangle nor an induced $P_6$ in
$W\cup\{x\}$. They are the $T_v$, all distinct. Thus there is just
one position for $x$.

Could a vertex of $C$ miss $W$ altogether? Since $C$ is connected,
there would then be a vertex $y$ at distance two from $W$.
Let $x$ be a neighbour of $y$ at distance one. Each of the
sixteen choices for $N_W(x)$ gives
an induced $P_6$ starting with $y$--$x$ and continuing in $W$.
(For instance, if $N_W(x)=T_r$, take
$y$--$x$--$y_0$--$x_1$--$x_2$--$x_3$.) Thus every vertex outside
$W$ has been assigned a position.

It remains to decide whether to join two vertices assigned to
positions $u,v$. If one of the vertices belongs to $W$, this is
settled by the definition of the sets $T_v$. Otherwise add two
vertices to $W$, one with neighbourhood $T_u$ in $W$ and the other
with neighbourhood $T_v$. For each of the $16^2$ ordered pairs
$u,v$, just one choice for the edge between the new vertices avoids
both a triangle and an induced $P_6$: we must join them precisely
when $uv\in E(L)$. This includes $u=v$, so the vertices at any one
position form a stable set. The three checks are made in
\file{core/separator.cpp}.

Finally, the four cosets of the subspace $\{0,3,5,6\}$ give a four-colouring of $L$, since no nonzero vector of this subspace is a generator. We use the colour of each position on the stable set that replaces it.
\end{proof}

We record two further facts about $L$ for use in the proof of~\ref{separator}. First, $L\setminus N_L(v)$ is three-colourable for every $v$. Secondly, among the nonadjacent pairs of distinct vertices of $L$, just five have no common neighbour among the eleven vertices in~\eqref{order}:
\begin{equation}\label{eq:matching}
 \{2,5\},\quad\{1,10\},\quad\{7,13\},\quad\{11,14\},\quad\{12,15\}.
\end{equation}
For each of these pairs $u,v$, the graph $L\setminus (N_L(u)\cup N_L(v))$ is bipartite. The same program checks the colourings and bipartitions. To find the five pairs one need only compare $T_u,T_v$ for nonadjacent $u,v$ and keep the pairs for which these two sets are disjoint.

Let $C$ be connected, and let $s$ be a vertex outside $C$ with a neighbour in $C$. How far can we go along an induced path starting at $s$ and otherwise in $C$? We say that $s$ has a \emph{short contact} with $C$ if we can go at most two edges, that is, if there is no induced path $s$--$x$--$y$--$z$ with $x,y,z\in C$. We shall often have an induced path $u$--$v$--$s$ with $u,v$ anticomplete to $C$. In a $P_6$-free graph this is enough to give a short contact, since we could otherwise prefix $u,v$ to $s$--$x$--$y$--$z$. We call $u$--$v$--$s$ a \emph{prefix}.

\begin{lemma}\label{short}
Let $C$ be a connected set in an admissible graph and let $s$ have a short contact with $C$.
\begin{enumerate}[label=\textup{(\roman*)}]
\item The components of $C\setminus N(s)$ are proper modules of $C$. If $C$ is triangle-free, then $C\setminus N(s)$ is stable.
\item $s$ is complete or anticomplete to every proper connected nonbipartite module of $C$.
\end{enumerate}
\end{lemma}
\begin{proof}
For (i), let $A$ be a component of $C\setminus N(s)$. To show that $A$ is a module of $C$ we need only consider the vertices in $N_C(s)$, since the other components miss $A$. But if $x\in N_C(s)$ is mixed on $A$, then, by connectivity, $A$ has an edge $yz$ with $x$ adjacent to $y$ and not to $z$, say. Hence $s$--$x$--$y$--$z$ is an induced path, a contradiction. Thus $A$ is a module, and a proper one since $s$ sees $C$. Now $A$ has a neighbour in $C$, necessarily complete to $A$, and so if $C$ is triangle-free there can be no edge in $A$.

For (ii), suppose that $s$ is mixed on $M$, where $M$ is a proper connected nonbipartite module of $C$. Let $r\in C\setminus M$ be complete to $M$. Then $M$ is triangle-free, since a triangle in $M$ together with $r$ would give a $K_4$. We can therefore apply (i) to $M$ in place of $C$ (the contact of $s$ with $M$ is still short). Thus $M\setminus N(s)$ is stable, and $N_M(s)$ contains an edge, $xy$ say, since $M$ is not bipartite.

But now $r$ misses $s$, since otherwise $r,s,x,y$ form a clique. Take any $m\in M\setminus N(s)$. The vertices $r,m$ are adjacent, and so belong to the same component of $C\setminus N(s)$. Applying (i) again, this time to $C$, we deduce that $x,y$, both adjacent to $r$, are also adjacent to $m$. This gives a triangle in $M$, a contradiction.
\end{proof}

\begin{lemma}\label{short:two}
In an admissible graph let the ends $p,q$ of an edge both have short contacts with a connected set $C$. If $C\setminus N(p)$ and $C\setminus N(q)$ are both bipartite, then $\chi(C)\leq3$.
\end{lemma}
\begin{proof}
Suppose not, and let $F$ be a 4-vertex-critical induced subgraph of $C$. Then $F$ is connected, and each of $p,q$ sees $F$, since neither of the two bipartite graphs in the hypothesis contains $F$.

We claim that every component of $F\setminus N(p)$ or $F\setminus N(q)$ with at least two vertices is a single edge. Indeed, such a component is bipartite and, by \ref{short}(i), a module of $F$. Keep the ends of one of its edges and delete the rest of the component. If we have deleted anything, we can three-colour what remains. But then the two colours of the edge suffice for the whole component, since every neighbour outside it sees both ends of the edge. This proves the claim.

Moreover, these edges are pairwise disjoint and anticomplete. For if two of them share an end, their union is a triangle and is itself a module of $F$. Since $\chi(F)=4$, the triangle is a proper module and so has a complete neighbour, giving a $K_4$. And if two disjoint edges are joined by an edge, modularity makes their four ends a clique.

Delete the ends of all these edges for the moment. The vertices left that miss $p$ form a stable set; give them colour 1. Of the others, those missing $q$ likewise form a stable set and we give them colour 2. Give colour 3 to the common neighbours of $p,q$, no two of which are adjacent since $pq$ is an edge.

Consider one of the deleted edges $M$, a component of $F\setminus N(p)$ say. Every neighbour of $M$ in $F$ sees $p$. We need only show that either all of them see $q$ or none of them do, for then they have the same colour. If $q$ is complete to $M$, none sees $q$, by the exclusion of $K_4$. Otherwise let $m$ be an end of $M$ missed by $q$. A neighbour $u$ of $M$ missed by $q$ would give a second edge $mu$ of our family meeting $M$, which we have just shown to be impossible. Thus all see $q$. The same argument applies with $p,q$ interchanged. We may therefore put back each deleted edge independently, using the two colours absent from its neighbourhood. Thus $\chi(F)\leq3$, a contradiction.
\end{proof}

Suppose that we want to give all the vertices of a stable separator the same colour, 7 say. It would be enough to six-colour each component left after deleting the separator. But this asks rather more than we need, since we can still use 7 on vertices of the component with no neighbour in the separator.

\begin{lemma}\label{separator}
Let $C$ be a connected set in an admissible graph and let $S$ be a nonempty set disjoint from $C$. If each $s\in S$ has a short contact with $C$, then $C$ admits a seven-colouring in which colour 7 does not occur on $N_C(S)$.
\end{lemma}
\begin{proof}
Let us first take account of just one member of $S$, say $p$, and put $V=N_C(p)$. By \ref{short}(i) each component $M$ of $C\setminus V$ is a proper module of $C$. Thus $B_M=N_C(M)$ is a nonempty subset of $V$ complete to $M$. In particular $M$ is triangle-free; and if $M$ contains an edge, $B_M$ is stable (an edge in each would give a $K_4$).

Keep one vertex $m$ of each nonsingleton $M$, and let $Y$ be the subgraph induced by $V$ and the vertices so chosen. Since $V\subseteq N(p)$, there is no triangle in $V$, and none of the vertices $m$ belongs to a triangle of $Y$, since its neighbourhood there is $B_M$. Thus we can colour $Y$ with $1,2,3,4$.

Let us see what we still need in order to extend this colouring to $C$. Each singleton component of $C\setminus V$ can take colour 5. On a nonsingleton $M$ we can use 5, 6 and the colour of $m$, since none of these occurs on $B_M$. What if $M$ needs a fourth colour? If $M$ misses $S$, colour 7 will do. If not, we shall arrange to have a second colour from $1,2,3,4$ available on $M$.

Call $M$ \emph{special} if $\chi(M)=4$ and some member of $S$ sees $M$. Thus it suffices to prove the following claim: we can four-colour $Y$ so that for \emph{each} special $M$ at most two colours occur on $B_M$.

For a special $M$ put $P_M=N_S(M)$. We can read off $P_M$ from any one vertex $b\in B_M$; in fact $P_M=S\setminus N(b)$. To see this, each $s\in P_M$ is complete to $M$ by \ref{short}(ii), and hence misses $b$ (use an edge of $M$). Conversely, suppose $s\in S$ misses both $b$ and $M$. Then $b$ and all of $M$ belong to the same component of $C\setminus N(s)$, so this component contains a triangle. But it is a proper module of $C$ and has a complete neighbour, a contradiction. In particular, if $B_M$ and $B_{M'}$ intersect for two special components, then $P_M=P_{M'}$.

Also, the union of the sets $B_M$ with a fixed nonempty $P_M$ is stable. For suppose that $b\in B_M$ is adjacent to $d\in B_{M'}$, where $P_M=P_{M'}$ contains $s$. Then $b,d$ lie in the same component of $C\setminus N(s)$. The representative $m$ sees $b$ and is outside this component, so sees $d$, contrary to the stability of $B_M$.

Work in one component of $Y$. If it is three-colourable, the claim holds since $B_M$ misses the colour of $m$. Otherwise apply \ref{basic:cleb}. Representatives of special components with different sets $P_M$ have no common neighbour. Their positions in $L$ must be different, since every position sees a vertex in \eqref{order}. They are nonadjacent, so the two positions form a pair in \eqref{eq:matching}. Since these pairs form a matching, at most two different sets $P_M$ occur.

If there is just one such set, give the union of its $B_M$ colour 1. What is left is contained in the graph obtained by deleting the open neighbourhood of one representative, and so is three-colourable by the property of $L$ above. If there are two sets, give their two disjoint stable unions colours 1 and 2. What is left is bipartite by \eqref{eq:matching} and the property following it. If there are none there is no restriction. This proves the claim and the lemma.
\end{proof}

In particular, let $S$ be a nonempty stable set in a connected admissible graph $G$. Give $S$ colour 7. For each component $C$ of $G\setminus S$, the set $S\cap N(C)$ is nonempty since $G$ is connected. If every vertex of this set has a short contact with $C$, we can extend the colouring to $C$ by \ref{separator}. Thus if all these contacts are short, $G$ is seven-colourable.

\section{The choice of a counterexample}\label{sec:reduce}

Suppose that \ref{main} is false. Choose a counterexample $G$ with as few vertices as possible and, subject to this, with as many edges as possible. We call $G$ an \emph{extremal counterexample}. Every proper induced subgraph of $G$ is seven-colourable, and so $G$ is connected and $\chi(G)=8$. Also, adding any nonempty set of edges to $G$ must give a four-clique or an induced $P_6$, since it cannot decrease the chromatic number.

\begin{lemma}\label{completion}
Let $C$ be a connected triangle-free set in $G$. If $N_G(C)$ is stable, then $C$ is a module of $G$.
\end{lemma}
\begin{proof}
Suppose not, and add all the missing edges between $C$ and $N_G(C)$, obtaining $G'$ say. A clique of $G'$ meeting both sets has at most two vertices in $C$ and at most one outside $C$, since $C$ is triangle-free and $N_G(C)$ is stable. Thus, by the choice of $G$, there is an induced $P_6$ in $G'$, and it uses at least one of the new edges. Now $C$ is a module of $G'$, and so, since $P_6$ is prime, just one vertex of the path, $v$ say, belongs to $C$.

We want to replace $v$ by one or more vertices of $C$ to obtain an induced path in $G$. Note that of the other vertices of the path only the neighbours of $v$ see $C$, and each of them already had a neighbour in $C$ before we added the edges. Thus if $v$ is an end we can simply use such a neighbour in its place. Otherwise the two neighbours of $v$ on the path are nonadjacent. Join them in $G$ by a shortest path with interior in $C$ (there is one since $C$ is connected). Replacing the two edges through $v$ by this path gives an induced path in $G$ on at least six vertices, again a contradiction.
\end{proof}

We now undo the substitutions described in Section~1. For this purpose take all proper connected modules of $G$ containing an edge, maximal subject to these conditions. Each has a complete neighbour, and so is triangle-free. Also its neighbourhood is stable, since otherwise an edge there and one in the module give a $K_4$.

\begin{lemma}\label{modules}
The modules so chosen are pairwise disjoint and anticomplete. If we retain one vertex of each and delete the others, the resulting graph $H$ is prime.
\end{lemma}
\begin{proof}
Suppose that two of the modules, $M,M'$ say, intersect. Neither
contains the other. We claim that every two of the sets
\[
  M\setminus M',\qquad M\cap M',\qquad M'\setminus M
\]
are complete to one another. Indeed, since $M$ is connected there
is an edge from the first set to the second. Its end in the first
set is therefore complete to $M'$. In particular every vertex of
the third set has a neighbour in $M$, and so sees all of $M$.
Interchanging $M,M'$ now gives the claim.

A vertex outside $M\cup M'$ with a neighbour in either module sees
their intersection, and hence is complete to both. This is
impossible, since a vertex from each of the three sets gives a
triangle. Thus $M\cup M'=V(G)$ by connectivity. But each of the
three sets is stable (an edge in it and one vertex from each of
the other two would give a $K_4$), and so $\chi(G)=3$.

This proves that our modules are disjoint. They are also
anticomplete: if two were joined by an edge, they would be complete
to one another, and an edge from each would give a $K_4$.

Call the vertex retained from a module its \emph{marker}. Let $I$
be the set of markers and let $M_i$ denote the module with marker
$i$. We show first that no proper connected module $A$ of $H$
contains an edge. For suppose it does. Since $H$ is connected,
some vertex outside $A$ is complete to $A$. Thus every vertex of
$A$ lies in a triangle, obtained by taking a neighbour in $A$ and
this outside vertex. In particular none is a marker, since the
neighbourhood of a marker is stable.

Now put back the deleted vertices. Each has the same neighbours
in $A$ as its marker, so $A$ is still a module in $G$. But then
$A$ is contained in some $M_i$, and the only vertex of $M_i$
belonging to $H$ is $i$, a contradiction. This also deals with
disconnected modules containing an edge, since each component of
a module is itself a module.

Finally, suppose that a stable module of $H$ contains two distinct vertices. They have the same neighbourhood and so represent two anticomplete sets in $G$ with the same external neighbourhood (an unmarked vertex represents a singleton). Delete the set of smaller chromatic number, breaking ties arbitrarily, and seven-colour what remains. We can put back the deleted set using the colours on the other. This contradicts the choice of $G$ and proves that $H$ is prime.
\end{proof}

We shall use the following notation:
\[
 S_i=N_H(i),\quad U=\bigcup_{i\in I}S_i,\quad
 D=V(H)\setminus (I\cup U),\quad P(u)=N_H(u)\cap I\quad(u\in U).
\]
Thus $U$, the \emph{boundary}, consists of all neighbours of markers, and $D$, the \emph{interior}, consists of the remaining vertices outside $I$. We call the vertices of $U\cup D$ \emph{ordinary}, and $P(u)$ the \emph{profile} of $u$. Both $I$ and each $S_i$ are stable. Since $\chi(M_i)\leq4$ by \ref{basic:cleb}, our aim is to prove
\begin{equation}\label{ext}\tag{P}
\begin{gathered}
\text{There is a seven-colouring of } H\setminus I \text{ in which each } S_i\\
\text{uses at most three colours.}
\end{gathered}
\end{equation}
For then, whatever the colours on $S_i$, at least four others are available for $M_i$. We may choose these four separately for each $i$, since distinct modules are anticomplete. Note also that $\chi(H)>4$, for in a four-colouring of $H$ we could replace each $i$ by $M_i$, using the colour of $i$ and the same three new colours for all the modules.

\begin{proposition}\label{antiA}
In $H$ we have
\begin{equation*}\tag{A}
 \chi(\anti{J})\leq 3
 \quad\text{if $J$ is connected, $J\ne\emptyset$, and $J$ has no common neighbour.}
\end{equation*}
In particular, (A) applies to every triangle and to every edge incident with a marker.
\end{proposition}
\begin{proof}
Suppose that a component $X$ of $\anti{J}$ needs at least four colours, and put $S=N_H(X)$. Let $s\in S$. Since $X$ is a component of $\anti{J}$, $s$ sees $J$, but by hypothesis it misses some vertex of $J$. Hence, by connectivity, $J$ contains an edge with just one end adjacent to $s$. This edge gives the prefix for a short contact of $s$ with $X$.

No proper connected module of $X$ is nonbipartite, since by \ref{short}(ii) it would be a module of $H$. Thus $X\setminus N(s)$ is bipartite for each $s\in S$. By \ref{short:two}, $S$ is stable. It contains no marker: the neighbours of a marker in $X$ would be stable and the non-neighbours bipartite.

Let $\widehat X$ be obtained by restoring all modules represented in $X$. This is a connected set in $G$ with external neighbourhood exactly $S$. Contacts from $S$ to $\widehat X$ are still short, using the same two vertices in $J$ for a prefix. If $\widehat X$ is triangle-free, \ref{completion} makes it a module, and $X$ is a proper nonsingleton module of $H$. Otherwise each $s\in S$ is mixed on $\widehat X$. An edge of $\widehat X$ distinguished by $s$ now gives the prefix for every contact of $s$ with every other component of $G\setminus S$. By \ref{separator} we can give $S$ colour 7 and colour all components, again a contradiction.
\end{proof}

We shall use (A) in $H$. It was important, however, to put the modules back before applying \ref{completion}: our choice of the number of edges was made in $G$, and says nothing of the kind about $H$.

\section{How the finite checks are used}\label{sec:finite}

How can a calculation on thirteen vertices, such as the one in Section~\ref{sec:lastprime}, help us colour a graph of arbitrary order? We use the thirteen vertices to partition the others into a bounded number of sets. We must show that our list covers every counterexample and that the colouring works whatever the sizes of the sets.

Let $B$ be an ordered induced subgraph, which we call the \emph{base}. The \emph{trace} of a vertex $v$ on $B$ is $N_B(v)$. We number the vertices of $B$ starting at zero, and represent a trace by the sum of $2^j$ over the positions $j$ in the trace. The \emph{type} of $v$ specifies its trace and sometimes also which of $I$, $U$ and $D$ contains $v$. In adding one or two vertices to $B$ we test only necessary conditions. Thus we may well keep choices which occur in no counterexample.

The tests we use most often are for a four-clique, an induced
$P_6$, and, where we have a bound, the chromatic number of an
antineighbourhood. For example, having found an induced path
$v_1$--$\cdots$--$v_j$, we can try as $v_{j+1}$ any unused
neighbour of $v_j$ missing $v_1,\ldots,v_{j-1}$. Starting at each
vertex in turn accounts for every induced $P_6$. Similarly, to
test whether a small graph is $k$-colourable we may take any
uncoloured vertex and try the colours not yet used on its
neighbours. Of the colours not used anywhere, it suffices to try
one, since we can permute their names. Only exhaustion of the
choices proves noncolourability; running out of time does not.

There is a small point about the vertices of $B$ itself. We often
want to give such a vertex $v$ a type too, although the test for
the type calls for adding a vertex to $B$. In that case we add
a copy $v'$ of $v$, with $N(v')=N(v)$. In particular $v,v'$ are
nonadjacent. An induced $P_6$ or $K_4$ cannot use both, and if it
uses just $v'$ we can substitute $v$. Also, $v'$ can always be
given the colour of $v$.

Consider, for instance, a bound on the chromatic number of the
antineighbourhood of every edge or triangle. For an edge or
triangle containing $v'$, look at the one obtained by substituting
$v$. Neither $v$ nor $v'$ belongs to either antineighbourhood,
since both see the other end of the edge or the other two vertices
of the triangle. For an edge or triangle containing neither, the
only possible change is that we have copied a vertex of its
antineighbourhood. Thus the bound still holds. Whenever we use
copies we need the tests in question to be preserved in this way;
we do not assume that the enlarged graph is prime or minimal.
If some of the specified vertices must be distinct we require
this separately.

Now fix two types and add a vertex of each type to $B$. Try first joining them and then leaving them nonadjacent. If either choice survives, the types are \emph{compatible}; if joining them survives, we have a \emph{possible edge}. Thus types which occur together are pairwise compatible, but a possible edge need not be present.

If the vertices of a type can be coloured with $b$ colours, assign the type a list of $b$ distinct colours (one for a stable type). If two distinct types joined by a possible edge always receive disjoint lists, we can colour each type from its own list, independently of all the others. In particular the lists work for \emph{every} realisation of the types, however often a type occurs.

It suffices to find such lists for each maximal set of pairwise compatible types, since we can use the same lists for any subset. Alternatively, given a set $S$ of types still under consideration, choose $t\in S$ and distinguish the cases that $t$ is absent and that it is present. The two sets to consider are then, respectively,
\[
 S\setminus\{t\},\qquad \{t\}\cup\{s\in S\setminus\{t\}:s\text{ is compatible with }t\}.
\]
Notice the distinction between compatibility and a possible edge. In the second branch we can discard a type incompatible with $t$. A type compatible with $t$ stays in the branch and, if there is no possible edge to $t$, may use the same colours as $t$. At a leaf it does not matter whether all the remaining types can occur together, provided we have lists for them all.

When we identify cases by symmetry, the permutation must preserve the base and the specified roles, except that it may interchange roles for which the conclusion is symmetric. The inverse permutation takes a colouring back to the original case. When the object of a calculation is to exclude a configuration, we specify the choices to be exhausted. Unless we say otherwise, file names are relative to the root of the accompanying verification package.

\subsection*{Reading a certificate}
For instance, consider the addition of $c$ in Figure~\ref{fig:pair}. The vertices of the pentagon $Q$ occupy the first five positions, followed by $a,b,c$. Of the vertices preceding $c$, just $q_0,q_2,a,b$ are adjacent to it, giving $1+4+32+64=101$. The mask tells us nothing about the neighbours of $c$ on the second pentagon, whose five vertices come later.

To check a particular calculation, run \file{python3 run.py} with the argument in the middle column. The file \file{AUDIT.md} gives the tests used in each calculation and the hypotheses that justify them.
\begin{center}\small
\begin{tabular}{@{}llp{.62\linewidth}@{}}
\toprule
Section&Check&What to compare with the proof\\
\midrule
1--2&\file{basic}&Substitution in $W$, the catalogue and the sixteen traces on $W$.\\
5&\file{prime}&The possible traces of a critical graph opposite a pentagon and the six colours outside $Y$.\\
6&\file{pair}&The two diagonals, possible edges, and each appeal to an earlier round.\\
8&\file{stable}&A single palette avoiding all the obstructions in a given case.\\
9&\file{boundary}&The marker traces covering a critical subgraph of $U$.\\
10&\file{six}&The private groups of a good pair, or the rows and columns when there is no good pair.\\
11&\file{early}&The array and the choices on overlapping pentagons.\\
12&\file{five}&The two lists of palettes for a component at a block.\\
\bottomrule
\end{tabular}
\end{center}
For an example small enough to follow without the search programs, \file{read_pair.py} checks the first-round tree for orbit 10 of Section~\ref{sec:lastprime}. It starts from the thirteen adjacency rows, obtains 96 types and 96 labels, and checks both leaves. It uses ordinary sets and does not call the main checker. This example does not replace the enumeration of the bases.

\section{An edge and its antineighbourhood}\label{sec:prime}

The following three conditions on a graph will be useful:
\begin{align*}
\textup{(E)}&\quad \chi(\anti{uv})\leq 3 \text{ for every edge }uv;\\
\textup{(T)}&\quad \anti{T}\text{ is bipartite for every triangle }T;\\
\textup{(Q)}&\quad \anti{Q}\text{ is stable for every induced five-cycle }Q.
\end{align*}
We use the primeness of $G$ to prove (E). For the deduction of
(T) and (Q) from (E) it suffices that $G$ be admissible and
$\chi(G)\geq8$.

\begin{lemma}\label{prime:E}
If the extremal counterexample $G$ is prime, then it satisfies \textup{(E)}.
\end{lemma}
\begin{proof}
Since $G$ is prime, $H=G$, and so by \ref{antiA} the antineighbourhood
of every triangle is three-colourable. Suppose that \textup{(E)} fails.
We claim that there are two disjoint connected sets $X,K$, anticomplete
to one another, with
\[
  \chi(X)\geq4,\qquad K\text{ contains an edge},\qquad N(X)=N(K)=S.
\]
Indeed, choose an edge for which \textup{(E)} fails, and a component
$X$ of its antineighbourhood with $\chi(X)\geq4$. The edge belongs
to some component $K$ of $\anti{X}$. Each neighbour of $X$ sees at
least one end of the edge, by the choice of $X$, and so belongs to
$N(K)$. Conversely, if a neighbour of $K$ missed $X$ it would belong
to $K$. This proves the claim.

Choose such a pair $X,K$ with $K$ nonbipartite if there is one.
In either case $\anti{X}$ is triangle-free, since a triangle in
$\anti{X}$ would have $X$ in its antineighbourhood.

Let $Y$ be the set of members of $S$ complete to $K$, and let $P=S\setminus Y$.
Then $Y$ is stable since $K$ contains an edge, and $P$ is nonempty since
$K$ is not a module of $G$. Every member of $P$ has a short contact with
$X$, by an edge of $K$ on which it is mixed.

\emph{For each $p\in P$, the graph $X\setminus N(p)$ is bipartite.}
Suppose on the contrary that $M$ is a nonbipartite component.
By \ref{short}, $M$ is a proper module of $X$, and every member of $P$
seeing $M$ is complete to it. Also $M$ is triangle-free since it has
a complete neighbour in $X$. Thus $N(M)\setminus Y$ consists of
vertices complete to $M$, and is stable.

If $K$ is nonbipartite, $p$ has a short contact with $K$, since $p$ is
mixed on $X$. As $K$ is triangle-free, $K\setminus N(p)$ is stable,
and hence $p$ sees both ends of an edge in $K$. Thus $p$ is anticomplete to
$Y$. For $y\in Y$ seeing $M$, choose a neighbour $k$ of $p$ in $K$.
The path $p$--$k$--$y$ gives $y$ a short contact with $M$. Consequently
$M\setminus N(y)$ is stable, so $y$ sees both ends of an edge of $M$.
This makes $y$ anticomplete to $N(M)\setminus Y$. Now $N(M)$ is stable,
contrary to \ref{completion} and the primeness of $G$.

If $K$ is bipartite, then $\chi(N(M))\leq 2$, since $Y$ and $N(M)\setminus Y$
are stable. As $\chi(M)\leq4$ by \ref{basic:cleb}, it follows that
$\chi(\anti{M})\geq6$: $M$ and $\anti{M}$ can use the same colours.
Take a component $X'$ of $\anti{M}$ with $\chi(X')\geq6$ and the
component $K'$ of $\anti{X'}$ containing $M$. Again $N(X')=N(K')$,
since every neighbour of $X'$ sees $M$. But $K'$ is nonbipartite,
contrary to our choice. This proves the assertion.

By \ref{short:two}, $P$ is stable. Fix $p\in P$, and choose one vertex
from each component of $X\setminus N(p)$ containing an edge.
Together with $N_X(p)$ these vertices induce a triangle-free graph.
Indeed, each chosen vertex has a stable neighbourhood in $N_X(p)$,
since its component is a module containing an edge. Take a four-colouring
of this graph. In each component from which we chose a vertex, give
its colour to the whole side of the bipartition to which it belongs.
This is possible since the component is a module of $X$. Give colour
5 to the other side in each case and to all isolated vertices of
$X\setminus N(p)$. Thus $\chi(X)\leq5$. We can use the same colours on
$\anti{X}$, since it is triangle-free, and give $P$ and $Y$ colours
6 and 7 respectively, a contradiction.
\end{proof}

\subsection{Triangles in an antineighbourhood}

\begin{lemma}\label{prime:rigid}
Let $G$ be admissible, with $\chi(G)\geq8$, and suppose that
\textup{(E)} holds. Let $xy$ be an edge of $G$. Then every component
$C$ of $\anti{xy}$ containing a triangle is complete tripartite.
Moreover, for each vertex of $N(C)$ seeing just one end of $xy$,
its neighbours in $C$ form one part or the union of two parts.
\end{lemma}
\begin{proof}
Choose a triangle $abc$ in $C$, and put $B=N(x)\cap N(y)$ and
$S=N(C)\setminus B$. Each $s\in S$ sees just one end of $xy$, and
so has a short contact with $C$. Since the components of
$C\setminus N(s)$ are proper modules of $C$, they are triangle-free.
Thus $s$ sees at least one of $a,b,c$, and it cannot see all three.

Let us first see what we gain if some $s\in S$ sees just one corner
of the triangle, $a$ say. The other two corners belong to the same
component $M$ of $C\setminus N(s)$, and $M$ is a module of $C$.
Since $a$ is outside $M$ and sees $b$, it is complete to $M$.
We would like a second such module, with $a$ in it and $b$ outside.

In fact at least two of the three singleton traces on $abc$ occur in
$S$. For suppose first that none occurs. Then we can colour $S$
with three colours, giving each vertex the colour of the corner it
misses. (Two adjacent vertices missing the same corner would form
a $K_4$ with the other two corners.) By \textup{(E)} we can use
colours $4,5,6$ on $C$ and the same three colours on $\anti{C}$,
applying \textup{(E)} to $xy$ and $ab$ respectively. This leaves
only a subset of $B$ to be coloured, and $B$ is stable, a contradiction.

Suppose next that $\{a\}$ is the only singleton trace, and take $s,M$
as above. In $G\setminus B$ every vertex seeing $b$ but not $c$
also sees $a$. Indeed, if it is in $C$ it belongs to $M$ (no vertex
of $C\setminus M$ distinguishes $b,c$), and if not, it belongs to
$S$ and cannot have trace $\{b\}$. The same holds with $b,c$
interchanged. Thus among the vertices of $G\setminus B$ we can give
one colour to those seeing just $b$ of $b,c$, one to those seeing
just $c$, and one to those seeing both. These three sets are stable,
being contained in the common neighbourhoods of the ends of $ab,ac,bc$
respectively. Notice that this colours $b$ and $c$ as well. What is
left outside $B$ lies in $\anti{bc}$ and takes at most three more
colours by \textup{(E)}. Again we can give $B$ the seventh colour.

Thus we can choose $s,t\in S$ with traces $\{a\},\{b\}$ respectively.
Let $M$ be as before and $L$ the component of $C\setminus N(t)$
containing $a,c$. Since $c\in M\cap L$, their union is a module of
$C$; and since it contains a triangle it cannot have a complete
neighbour in $C$. Hence $M\cup L=C$.

Now $a,b,c$ belong to $L\setminus M,M\setminus L,M\cap L$
respectively, and these are the three parts we want. For each
vertex of $M\setminus L$ sees $a$ and so is complete to $L$,
and it follows in turn that each vertex of $L\setminus M$ is
complete to $M$. The three sets are therefore pairwise complete;
an edge in any one of them would give a $K_4$.

Finally let $s\in S$. It misses a whole part, for otherwise it
would be complete to a triangle. Choose $v$ in a part it misses.
If $s$ sees $u$ and misses $u'$ in another part, then
$s$--$u$--$v$--$u'$ contradicts the shortness of its contact with $C$.
\end{proof}

\begin{lemma}\label{prime:triangles}
In a graph satisfying the hypotheses of \ref{prime:rigid}, no two triangles are anticomplete.
\end{lemma}
\begin{proof}
Let $T,T'$ be two anticomplete triangles. As before we can
three-colour $D=\{v:|N_T(v)|=2\}$ by the corner of $T$ missed.
(This includes the vertices of $T$ itself.) We show that three
more colours suffice for all of $G\setminus D$.

Take $v$ outside $D$ seeing at least one of $T,T'$. It must see
$T'$. For otherwise, choosing any edge of $T'$, we find $v$ in
the component of its antineighbourhood containing $T$. By
\ref{prime:rigid} this component is complete tripartite, and so
$v$ sees two corners of $T$, contrary to our choice of $v$.

Now $v$ misses some edge $e$ of $T$. By \ref{prime:rigid} the
component of $\anti{e}$ containing $T'$ is complete tripartite.
It contains $v$ and hence $v$ sees exactly two corners of $T'$.
It also contains every neighbour of $v$ in $Z=\anti{T\cup T'}$;
but no vertex of this component misses $T'$, so there is no such
neighbour. Thus we can colour all such $v$ by the missed corner
of $T'$ and use the same three colours on $Z$, by \textup{(E)}.
This gives a six-colouring of $G$, a contradiction.
\end{proof}

\subsection{An edge and a five-cycle}

\begin{proposition}\label{prime:main}
If $G$ is admissible, $\chi(G)\geq8$ and $G$ satisfies \textup{(E)}, then
$G$ satisfies \textup{(T)} and \textup{(Q)}.
\end{proposition}
\begin{proof}
For \textup{(Q)}, suppose that an induced five-cycle $Q$ is anticomplete
to an edge $ab$. Let $X$ be the component of $\anti{ab}$ containing $Q$.
This component is triangle-free, for by \ref{prime:rigid} it would
otherwise be complete tripartite and could not contain an induced
five-cycle. Put
\[
  Y=N(a)\cap N(b),\qquad P=N(X)\setminus Y.
\]
We have $\chi(X)\leq3$ and $\chi(\anti{X})\leq3$, by \textup{(E)} for
$ab$ and for an edge of $Q$. Also $Y$ is stable. Hence $\chi(P)\geq4$.

Every member of $P$ sees just one end of $ab$, so has a short contact
with $X$. By \ref{short}, its neighbours in $Q$ form a vertex cover of
$Q$. This cover contains an edge, since $Q$ is not bipartite.
In particular any member of $P$ complete to $Q$ is isolated in $P$.
Choose a 4-vertex-critical induced subgraph $F$ of $P$. Every member
of $F$ sees an end of $ab$. In fact we have more:
\begin{equation}\label{prime:cover}
   \text{if }uv\text{ is an edge anticomplete to }Q,\quad
   F\subseteq N(u)\cup N(v).
\end{equation}
For if $f\in F$ missed both $u$ and $v$, it would lie in the component
of $\anti{uv}$ containing $Q$. Together with two consecutive neighbours
on $Q$ it would give a triangle in this component. By \ref{prime:rigid}
the component would be complete tripartite, which is impossible since
it contains $Q$.

Since $Y$ is stable, it suffices to six-colour $G\setminus Y$. We take
$B=Q\cup\{a,b\}\cup F$ as base. The type of each vertex $v$ of
$G\setminus Y$ is $N_B(v)$; this applies also to the vertices of $B$.

\emph{Each type class is stable.} For suppose that two adjacent
vertices of the same type both miss $Q$. Every member of $F$ sees
at least one of them by \eqref{prime:cover}, and therefore both,
since $F\subseteq B$. Any edge of $F$ now gives a $K_4$ with the
two vertices. For a type meeting $Q$ but missing $a,b$, the class
lies in $X$ and has a common neighbour on $Q$, so is stable since
$X$ is triangle-free. In the remaining case all vertices of the
class belong to $P$. They see the same vertex cover of $Q$, so
there is an edge of $Q$ complete to the class. Thus the class is
again stable.

It remains to find six colours for the types that occur together.
In doing this we test for admissibility and \textup{(E)}.
(For a triangle, the corresponding bound of three follows by
applying \textup{(E)} to any one of its edges.) We may test on
induced subgraphs, and we may use an independent copy whenever
the vertex under consideration is itself in $B$. Indeed, neither
$P_6$ nor $K_4$ has nonadjacent twins, and in the antineighbourhood
of an edge all we have done is to duplicate some vertices.

\emph{The bases.} Take $F$ from the catalogue of~\cite{CGSZ} as
in \ref{basic:cleb}, omitting $K_4$. Number the vertices of $Q$
cyclically from 0 to 4, and let $a,b$ have numbers 5 and 6.
All the edges of $F$ are prescribed. Thus for each $f\in F$ we
have only to say which end of $ab$ it sees and which vertices
of $Q$ it misses. The latter form a nonempty stable set: they
are either one vertex or the ends of a diagonal. This gives
$2(5+5)=20$ choices. For the first $f$ there are really only
two. We may name the end it sees $a$, and number $Q$ so that
$f$ misses just 0, or just 1 and 4, on $Q$.

Once we have made a choice for $f$, we can cross out some choices
for the other vertices of $F$. For instance, for $g$ still to be
added we know whether $fg$ is an edge, so we can already test the
graph on the first seven vertices and $f,g$. We take next a vertex
with as few choices left as possible and try each in turn, testing
the whole graph so far as well. (Two vertices may well have the
same neighbours among the first seven.) This gives $3478$ bases.

\emph{The types.} Now we want the neighbours in the base of an
arbitrary vertex $v$ of $G\setminus Y$. There is a slight difference
here. If $v$ sees just one end of $ab$, it may miss $Q$ altogether.
If it sees $Q$ it belongs to $P$, so its neighbours on $Q$ form
a vertex cover, but now the cover may be all of $Q$. Thus for
each end we have the ten covers above and two more choices.
If $v$ sees neither end we start with all $32$ subsets of $Q$.
This accounts for $v$ on the first seven vertices, since a common
neighbour of $a,b$ belongs to $Y$. We take the vertices of $F$
in turn, each time trying both choices of adjacency to $v$ and
testing the graph obtained so far.

There are two questions about a pair of distinct surviving types.
Can the two types occur together? And if so, can there be an edge
between them? For the first we allow the pair if adjoining
representatives passes the tests for at least one choice of
adjacency. For the second we require the tests to pass with adjacent
representatives and, if both types miss $Q$, we require
\eqref{prime:cover} as well. Thus failure of \eqref{prime:cover}
alone rules out the edge but leaves the types compatible.
We may keep extra edges and compatibilities, but lose no actual ones.

\emph{The colourings.} At the root we have all the types of the
given base. At a branch on a type $t$ we delete $t$ in one child,
and delete just the types incompatible with $t$ in the other.
Whichever types occur in $G\setminus Y$, they all survive together
in some leaf: at each branch take the first child if $t$ is absent
and the second otherwise. It suffices therefore to check at each
leaf a six-colouring of the possible edges, since each colour
given to a type can be used on its whole class. The counts are
\[
\begin{array}{c|r|r}
 \text{bases}&\text{internal nodes}&\text{six-colourings}\\ \hline
 3478&2402&5880 .
\end{array}
\]
The program \file{prime/check.py} reconstructs the bases and types
and checks the certificate \file{prime/edges.json.gz}, verifying both
children at each branch and every colour at each leaf.
With \file{--audit} it uses a second test for induced paths and
extends the traces over $F$ in reverse order. (The original numbering
is restored before the lists are compared.)
The additional check \file{prime/direct.py} starts
from the recorded bases. Instead of extending one bit at a time, for
each base it tests all $56\cdot 2^{|F|}$ masks directly, using separate
graph tests. It checks $104\,581\,120$ masks in all, and verifies the
same trees and leaf colourings. None of these verifications searches
for a six-colouring.

Consequently $G\setminus Y$ is six-colourable. Giving $Y$ a seventh
colour proves \textup{(Q)} by contradiction. Finally, if the
antineighbourhood of a triangle were not bipartite, a shortest odd
cycle there would be a triangle or an induced five-cycle. The former
contradicts \ref{prime:triangles}, the latter \textup{(Q)}. This proves
\textup{(T)}.
\end{proof}

\section{Two private pentagons}\label{sec:lastprime}

We can now dispense with both primeness and criticality. The local condition (E) suffices for the upper bound.
\begin{theorem}\label{local}
Every admissible graph in which the antineighbourhood of each edge is three-colourable is seven-colourable.
\end{theorem}

Throughout the proof suppose that $G$ is a counterexample to \ref{local}, not necessarily extremal. By \ref{prime:main}, it satisfies (T) and (Q). It follows from \ref{prime:rigid} that
\begin{equation}\label{edgeparts}\tag{B}
 \text{every component of the antineighbourhood of an edge is bipartite or complete tripartite.}
\end{equation}
Indeed, if a triangle-free component is not bipartite, a shortest odd cycle in it is an induced pentagon by $P_6$-freeness, contrary to (Q).

\begin{lemma}\label{last:triangle}
There is a triangle each of whose edges has bipartite antineighbourhood.
\end{lemma}
\begin{proof}
There is a triangle by \ref{basic:cleb}. If every triangle has stable antineighbourhood then no edge has a triangle in its antineighbourhood, and we are done by (B). Choose therefore a triangle $T=\{a,b,c\}$ with an edge $xy$ in $Z=\anti{T}$. Put
\[
 X_i=\{v:N_T(v)=\{i\}\}\qquad (i\in T).
\]
The vertices outside $Z\cup X_a\cup X_b\cup X_c$, including $T$, can be given three colours, according to the corner of $T$ they miss. We shall use this if we can colour $Z\cup X_a\cup X_b\cup X_c$ with four colours.

Fix $i\in T$. If a vertex of $X_i$ missed both ends of an edge in $Z$, it would lie with $T$ in one component of the antineighbourhood of that edge. By \ref{prime:rigid} it would then see two corners of $T$. Thus each vertex of $X_i$ sees an end of every edge in $Z$.

Let $Z_0$ consist of the isolated vertices of $G[Z]$, and put $Z^*=Z\setminus Z_0$. All vertices of $X_i$ have a neighbour on the same edge $xy$, and any one of them has a neighbour in every component of $G[Z^*]$. Hence for $X_i\ne\emptyset$ there is a component $L_i$ of
\[
 G[X_i\cup Z]=G[\anti{T\setminus\{i\}}]
\]
containing all of $X_i\cup Z^*$. Split $X_i$ into $P_i,Q_i,F_i$ according as the set of its neighbours in $\{x,y\}$ is $\{x\},\{y\},\{x,y\}$. Write $P,Q,F$ for the respective unions. In either possibility of (B), $P_i,Q_i$ are stable, lying in the parts of $y,x$ respectively.

Suppose $F\ne\emptyset$, say $F_a\ne\emptyset$. Then $L_a$ is complete tripartite. Since $Z$ is bipartite, $Z^*$ occupies only the parts of $x,y$, and is complete bipartite with sides $Z_x,Z_y$ containing $x,y$ respectively. No vertex of $Z_0$ belongs to $L_a$, since it would see $x$ or $y$. This applies to every nonempty $F_i$, so $Z_0$ misses $F$. Every vertex of $P$ sees exactly $Z_x$ in $Z^*$, and similarly for $Q$ and $Z_y$. Indeed, this follows from the parts if $L_i$ is complete tripartite; if $L_i$ is bipartite, each vertex of $X_i$ sees exactly one end of every edge of the connected graph $G[Z^*]$.

There are no edges from $P_a$ to the rest of $P$. For $p\in P_b$, the prefix $c$--$b$--$p$ gives $p$ a short contact with $L_a$. It misses a whole part of $L_a$, since otherwise it is complete to a triangle, and it cannot be mixed on either other part, by the last argument in \ref{prime:rigid}. Since it misses $y$, it misses $P_a$. The same holds for $P_c$, and dually for $Q$. Thus if at least two of the $F_i$ are nonempty, both $P,Q$ are stable. Give $P,Q,F$ colours $1,2,3$ respectively, $Z_x,Z_y$ colours $2,1$ respectively and $Z_0$ colour 4. This works since $F$ is in the common neighbourhood of $x,y$.

We may therefore suppose $F=F_a$. Fix $f\in F$. Every member of $P$ is complete or anticomplete to $F$, by the same short contact argument or by membership in $L_a$. Each edge $pr$ of $P$ has exactly one end seeing $f$. Indeed, we may assume $p\in P_b,r\in P_c$. If both see $f$ we have a four-clique with $f,x$, and if neither does we have the induced path
\[
 y\text{--}f\text{--}a\text{--}b\text{--}p\text{--}r .
\]
Moreover no $p\in P$ missing $f$ sees a vertex $t\in Z_0$: we may assume $p\in P_b$, and replace $r$ by $t$ in the same path. Interchanging $x,y$ proves the corresponding statements for $Q$. We can now colour as follows:
\[
\begin{array}{c|c}
\text{colour}&\text{vertices}\\ \hline
1 &(P\cap N(f))\cup Z_y\\
2 &(Q\cap N(f))\cup Z_x\\
3 &(P\setminus N(f))\cup F\\
4 &(Q\setminus N(f))\cup Z_0 .
\end{array}
\]
Thus in both cases we have a seven-colouring of $G$, a contradiction.

We conclude that $F=\emptyset$. No $L_i$ is complete tripartite, for a vertex in its third part relative to $x,y$ would have to belong to $F_i$. All $L_i$ are therefore bipartite. The rest of $X_i\cup Z$ consists of isolated vertices, or all of $Z$ if $X_i$ is empty. This proves the lemma.
\end{proof}

Take a triangle as in \ref{last:triangle}. We can name its vertices $a,b,c$ so that either both $N(a)$ and $N(b)$ are three-colourable or neither is. Put
\[
 A=N(a)\setminus N[b],\qquad B=N(b)\setminus N[a].
\]
If $A$ is bipartite, $N(a)$ is three-colourable: $b$ misses $A$ and the common neighbours of $a,b$ are stable. By the choice of $a,b$ the set $N(b)$ is three-colourable as well. The partition
\[
 N(b),\qquad A,\qquad \anti{ab}\cup\{b\}
\]
now gives $3+2+2$ colours. The same applies with $A,B$ exchanged. So $A,B$ are both nonbipartite. Since each is triangle-free, a shortest odd cycle in each is a pentagon.

We finish with a lemma that will also apply when we change the choice of our triangle. Its hypotheses do not require that the three edge antineighbourhoods of this new triangle be bipartite.

\begin{lemma}\label{last:pair}
Let $G$ be admissible and satisfy \textup{(T)} and \textup{(B)}. Let $a,b,c$ form a triangle. If $N(a)\setminus N[b]$ and $N(b)\setminus N[a]$ each contain an induced pentagon then $\chi(G)\leq7$.
\end{lemma}
\begin{proof}
Let $Q,R$ be such pentagons in the order stated. By (B) no edge
is anticomplete to a pentagon. In particular $c$ has a neighbour
on $Q$, since $b$ has none. It cannot have just one, say $q_0$,
for then, numbering $Q$ cyclically, we obtain the induced path
$b$--$c$--$q_0$--$q_1$--$q_2$--$q_3$. Nor can $c$ see two consecutive
vertices of $Q$, since together with $a,c$ they would form a $K_4$.
Consequently the neighbours of $c$ on $Q$ are the ends of a diagonal,
and the same holds for $R$. Applying the first observation to the
edges $br$ for $r\in R$, we see that every vertex of $R$ has a
neighbour on $Q$, and similarly every vertex of $Q$ has a neighbour
on $R$.

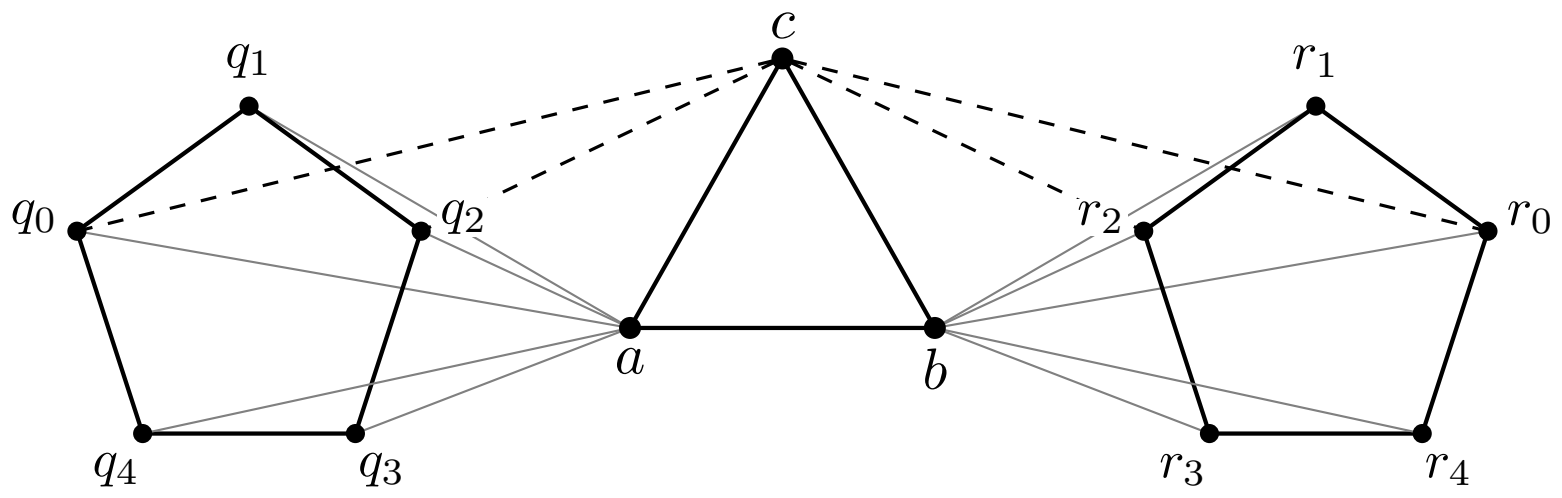
\begin{figure}[ht]
\centering
\begin{tikzpicture}[scale=.90]
\coordinate (a) at (-1.12,-.4);
\coordinate (b) at (1.12,-.4);
\coordinate (c) at (0,1.58);
\foreach \s/\name/\v in {-1/q/a,1/r/b}{
\foreach \i in {0,...,4}{
 \coordinate (\name\i) at ({\s*(3.92+1.33*cos(90+72*(\i-1)))},{1.33*sin(90+72*(\i-1))-.1});
}
\foreach \i in {0,...,4}{
 \pgfmathtruncatemacro{\j}{mod(\i+1,5)}
 \draw[thin,gray] (\v)--(\name\i);
 \draw[thick] (\name\i)--(\name\j);
}
\draw[semithick,dashed] (\name0)--(c)--(\name2);
\foreach \i in {0,...,4}{
 \fill (\name\i) circle(2pt);
 \node[fill=white,inner sep=.5pt,font=\small] at ({\s*(3.92+1.66*cos(90+72*(\i-1)))},{1.66*sin(90+72*(\i-1))-.1}) {$\name_{\i}$};
}}
\draw[thick] (a)--(b)--(c)--cycle;
\foreach \k in {a,b,c} \fill (\k) circle (2.3pt);
\node[below] at (a) {$a$}; \node[below] at (b) {$b$}; \node[above] at (c) {$c$};
\end{tikzpicture}
\caption{The thirteen vertices of the base. Only the adjacencies between the two pentagons remain to be chosen.}
\label{fig:pair}
\end{figure}

\emph{The bases.} Number each pentagon cyclically so that $c$ sees
positions 0 and 2, and take the vertices in the order
$q_0,\ldots,q_4,a,b,c,r_0,\ldots,r_4$ (Figure~\ref{fig:pair}).
When we add $r_i$, its neighbours among the preceding vertices are
prescribed except on $Q$, where we try all 31 nonempty traces.
At each step we test admissibility, (T) and (B), since all three
conditions are hereditary. There remain $30\,698$ labelled bases.
We can read either pentagon in the other direction, provided we
keep the pair of neighbours of $c$ in place as a set; the reflection
is $i\mapsto 2-i$. We can also exchange the two pentagons if at
the same time we exchange $a,b$. These permutations generate a
group of order eight, with $3986$ orbits on the bases.

\emph{The classes.} Fix a base $h$. As in Section~\ref{sec:finite},
we can count a vertex of $h$ itself among the vertices of a type
by making an independent copy. For (B), if the vertex copied lies
in a bipartite component we put the copy on the same side, and in
a complete tripartite component we simply enlarge one part.

We try the $2^{13}$ masks on $h$. For two surviving masks, which
may be the same, first add two adjacent vertices with these masks.
If the test fails, try the same two vertices without the edge.
Only if this fails too can we exclude their occurring together.

The difference from the preceding section is that a class of
vertices with the same mask need no longer be stable. We can,
however, colour it with two colours. To see this, take a class
containing an edge $xy$. At most one of $a,b,c$ sees the class,
since two of them would form a $K_4$ with $x,y$. If none does,
use (T). Otherwise, say $a$ sees the class. It lies in
$\anti{bc}$, and it cannot contain a triangle since it is a
subset of $N(a)$. Thus in any complete tripartite component of
$\anti{bc}$ it uses at most two parts. All other components are
bipartite by (B), as required.

For a type whose test forbids an edge we use one label. For each
other type we use two adjacent labels, one for each side of the
bipartition. If an edge is possible between two distinct types,
join every label of one to every label of the other. We obtain a
graph on at most 208 vertices. Given a colouring of this graph we
can give each vertex the colour of its label, irrespective of how
many vertices have that label.

\emph{Changing the base.} Suppose we try to seven-colour the labels
for each base separately, branching on a label as before (delete
it if absent, and delete just the labels incompatible with it if
present). This settles all but eight orbits. But we have not used
the fact that we were free to choose the two pentagons and the
triangle. A completed tree gives a colouring of \emph{every} graph
satisfying our hypotheses and containing its base, whatever other
bases it may contain.

Thus, given one of the remaining bases $h$, let us first see whether
its thirteen vertices in some other order give a base settled in a
strictly earlier round. If so we have finished with $h$. If we
need one more vertex, of type $t$ say, to obtain such a base,
we may assume that $t$ does not occur, since otherwise the earlier tree
again gives the required colouring. This applies even when the vertex
we add is an independent copy of a vertex of $h$: we colour the
enlarged graph and restrict to $G$. In both cases we compare all
edges and nonedges on the thirteen selected vertices. We use no
tree from the round in progress.

The table counts only completed trees. A failed search for a colouring never eliminates a case.
\begin{center}
\begin{tabular}{crrr}
\toprule
Round&New orbits&Leaf colourings&Orbits left\\
\midrule
1&3978&$62\,294$&8\\
2&7&252&1\\
3&1&51&0\\
\bottomrule
\end{tabular}
\end{center}
From the certificate \file{pentagons/palettes.json.gz} the checker \file{pentagons/verify.py} reconstructs the orbits and checks that the labelled bases they contain are exactly those obtained by enumeration. It verifies each change of base, both branches at every split and the colouring at every leaf. It need not search for a colouring. Since the third round accounts for the last orbit, this proves the lemma.
\end{proof}

\begin{proof}[Proof of \ref{local}]
Choose a triangle as in \ref{last:triangle}, and choose $a,b$ as in the argument following its proof. Unless $G$ is seven-colourable, each of $N(a)\setminus N[b]$ and $N(b)\setminus N[a]$ contains an induced pentagon. But then \ref{last:pair} gives a seven-colouring after all.
\end{proof}

Together, \ref{prime:E} and \ref{local} show that the extremal counterexample of Section~\ref{sec:reduce} cannot be prime.

\section{The neighbourhoods of the markers}\label{sec:markers}

We return to the extremal counterexample $G$ and the graph $H$ of
Section~\ref{sec:reduce}. We now know that $I\ne\emptyset$.
Unless stated otherwise, neighbourhoods are taken in $H$. Thus
$S_i=N_H(i)$, and for $u\in U$ its profile $P(u)$ is $N_H(u)\cap I$.
Recall that no vertex of $D$ sees a marker. Let us say that $u\in U$
is \emph{active} if it has a neighbour in $U$.

\begin{lemma}\label{mark:sets}
If $i,j$ are distinct markers, then $S_i,S_j$ are incomparable under inclusion.
\end{lemma}
\begin{proof}
Suppose that $S_i\subseteq S_j$. We can do with one module
in place of two, but there are two choices to be made. For its
neighbourhood we take the larger of the two sets, namely $S_j$;
for the module itself we take whichever of $M_i,M_j$ needs more
colours (either in case of equality).

Indeed, if we take $M_j$ we have simply deleted $M_i$. If we
take $M_i$, delete $M_j$ and give $M_i$ the neighbourhood $S_j$
in place of $S_i$. This too gives an admissible graph, by the
substitution argument of Section~1, since $S_j$ is stable. In
either case we have fewer vertices, so we can seven-colour the
graph obtained. The colours on the one module suffice for each
of the original two. None occurs on $S_j$, hence none on $S_i$,
and $M_i,M_j$ are anticomplete. This gives a seven-colouring of
$G$, a contradiction.
\end{proof}

\begin{lemma}\label{mark:kempe}
Let $S$ be a stable set in a $P_6$-free graph. Suppose we can partition
$S$ into $k$ parts in such a way that no induced $P_4$ of the graph
has both ends in the same part. Then we can change any colouring of
the graph, using no new colours, so that at most $k$ colours occur on
$S$.
\end{lemma}
\begin{proof}
Order the parts arbitrarily. We shall arrange that each part
introduces at most one colour not used on the earlier parts.
Suppose that on the part $A$ now under consideration we have
two such colours $a,b$.

Take a vertex of $A$ of colour $b$. We would like to interchange
$a,b$ on its component in the subgraph induced by these two
colours. The only difficulty would be if the component also
contained a vertex of $A$ of colour $a$. But a shortest path in
the component between the two vertices would be induced and of
odd length. Its ends are nonadjacent, since $A\subseteq S$,
and its length is at most four, since the graph is $P_6$-free.
Thus it would be a $P_4$ with both ends in $A$.

We may therefore make the interchange on every such component.
This gets rid of $b$ on $A$ and changes nothing on the earlier
parts. Repeating as necessary gives the assertion.
\end{proof}

\begin{lemma}\label{mark:private}
If $p,x\in U$ are nonadjacent and $P(p),P(x)$ are incomparable, then
\[
  \chi\big(D\setminus (N_D(p)\cap N_D(x))\big)\leq3.
\]
In particular, if $\chi(D)\geq5$, there is an edge of $D$ complete
to $\{p,x\}$. Moreover, suppose $p,x,y\in U$ induce only the edge
$xy$, and each has a \emph{private marker} (one seeing it but
neither of the other two). Then $\chi(D)\leq4$.
\end{lemma}
\begin{proof}
Choose $i\in P(p)\setminus P(x)$ and $j\in P(x)\setminus P(p)$.
The point of choosing $i,j$ is that we can put them at the ends
of any induced path from $p$ to $x$ with interior in $D$. Thus
such a path can have only two edges.

In fact the same holds with $D$ replaced by any set $X$ disjoint
from $\{p,x,i,j\}$ and anticomplete to $\{i,j\}$. Put
$B=N_X(p)\cap N_X(x)$. On deleting $B$ we have removed the middle
vertex of every such path. Consequently no component of
$X\setminus B$ sees both $p$ and $x$, since otherwise a shortest
path between them through the component would do. A component
missing $p$ lies in $\anti{ip}$, and one missing $x$ lies in
$\anti{jx}$. We can use the same three colours on all of them
by (A). Taking $X=D$ proves the first assertion. If $\chi(D)\geq5$,
$B$ must contain an edge, since otherwise one more colour suffices.

Now let $i,j,l$ be private markers of $p,x,y$ respectively, and
take $X=D$ again. This time a fourth colour does suffice for $B$.
For if $d\in B$ missed $y$, we would have the induced path
$i$--$p$--$d$--$x$--$y$--$l$. Thus $B$ is in the common
neighbourhood of the ends of the edge $xy$, and so is stable.
Here too we may replace $D$ by any set disjoint from the six
vertices and anticomplete to the three markers.
\end{proof}

For two distinct markers $i,j$ write
\[
 A=S_i\setminus S_j,\qquad B=S_j\setminus S_i,\qquad Z=S_i\cap S_j.
\]
We call $A,B$ the \emph{private sides}. Let us say that $i,j$
form a \emph{good pair} if they have a common neighbour and there
is an edge between the private sides. A vertex is \emph{good} if
it is a common neighbour of some good pair.

To describe the edges between $A$ and $B$ it is convenient to look
at the missing pairs instead. Form a bipartite graph on $A,B$ with
these pairs as edges. Suppose $a,a'\in A$ and $b,b'\in B$ induce
a $P_4$ in this graph. Of the
four pairs across the two sides, just one, say $ab$, is an edge of
$H$. Since $A$ and $B$ are stable in $H$, the path
$a'$--$i$--$a$--$b$--$j$--$b'$ is then an induced $P_6$ in $H$.
Hence every component with an edge is complete bipartite: otherwise a
shortest path between two nonadjacent vertices on opposite sides of the
component would contain an induced $P_4$.

We call each component with an edge a \emph{block}. In $H$ we
can give the whole block one colour, since every pair across its
two sides is missing. There may also be vertices of $A$ complete
in $H$ to $B$; these are precisely the isolated vertices on the
$A$ side of the graph of missing pairs. We put them all together,
and do the same on the $B$ side.

Thus $A\cup B$ is partitioned into \emph{groups}, one for each
block and at most two more, one on either side. Each group is
stable in $H$. Between any two groups we can choose vertices on
opposite sides, one from each group, and they are adjacent in $H$.
The reason for keeping track of the groups is that a component
missing the common neighbour $z$ below can see at most one of
them if it contains an edge.

\begin{lemma}\label{mark:good}
Let $i,j$ be a good pair, let $z\in Z$, and put
\[
 V_0=S_i\cup S_j,\qquad X=(U\cup D)\setminus V_0,\qquad
 R_z=X\setminus N_X(z).
\]
Then the following hold.
\begin{enumerate}[label=\textup{(\roman*)}]
\item Each vertex of $A\cup B$ is complete or anticomplete to each
component $K$ of $R_z$. If $K$ sees a block, it is complete to that
block. If $K$ contains an edge, it sees at most one group.
\item For $u\in U\setminus V_0$ and $l\in P(u)$, $u$ sees $z$ if and
only if $l$ misses $z$.
\item $R_z$ is bipartite.
\end{enumerate}
\end{lemma}
\begin{proof}
Fix a component $K$ of $R_z$. For $b\in B$ we already have
four vertices of a path, $i$--$z$--$j$--$b$, the first three
missing $K$. If $b$ has a neighbour in $K$ and also a non-neighbour,
an edge of $K$ joining the two sets completes an induced $P_6$.
Thus if $b$ sees $K$ it is complete to $K$. Moreover,
$K\cup\{b\}\subseteq\anti{iz}$, so by (A) there are two colours
left for $K$ after colouring $b$. The same argument applies to
$a\in A$ with $i,j$ interchanged.

If $a\in A$ and $b\in B$ are nonadjacent, no vertex of $R_z$ distinguishes
them, since it would extend the path $a$--$i$--$z$--$j$--$b$ at one end.
It follows that if $K$ sees a block, it is complete to the block. If $K$
saw two groups, it would therefore be complete to both ends of some edge
between $A$ and $B$. These ends together with any edge of $K$ would form
a four-clique. This proves (i).

For (ii) and (iii) we shall want to colour the components behind a
separator, or to apply the maximality of the number of edges. For
both purposes we return to $G$. Put
$Y=V(G)\setminus(M_i\cup M_j\cup V_0)$ and choose an edge $ab$
with $a\in A$ and $b\in B$. We claim that $Y\setminus N_G(z)$ is
triangle-free. (Here $Y$ includes the whole of each of the other
modules.)

Suppose a component $L'$ of $Y\setminus N_G(z)$ contains a triangle.
No vertex outside $L'$ can be complete to it. In particular no
private vertex sees $L'$, by the argument of (i). Nor does any
$t\in Z$ see $L'$, for then $t$ is mixed on $L'$ and we could
extend $b$--$a$--$i$--$t$ by an edge of $L'$ to obtain an induced
$P_6$. Here we use the vertex of $M_i$ retained as $i$.

Thus $S=N_G(L')\subseteq N_Y(z)$. Take $s\in S$. Since $s$ is mixed
on $L'$, there is an edge $xy$ of $L'$ with just one end, $x$ say,
adjacent to $s$. If $s$ missed some $a'\in A$, then
$a'$--$i$--$z$--$s$--$x$--$y$ would be an induced $P_6$. Thus $s$
is complete to $A$ and similarly to $B$. In particular $S$ is stable,
since its members all see the ends of the edge $ab$.

The prefix $i$--$z$--$s$ gives $s$ a short contact with $L'$.
For any other component of $G\setminus S$ seen by $s$ we can use
$y$--$x$--$s$ instead. Thus we can give $S$ colour 7 and colour each
component of $G\setminus S$ by \ref{separator}. This contradiction
proves the claim.

Let $u\in U\setminus V_0$ and $l\in P(u)$. At most one of $u,l$ sees
$z$, since $S_l$ is stable. If neither did, $u$ would form a triangle
in $Y\setminus N_G(z)$ with the ends of any edge of $M_l$, contrary
to the claim. This proves (ii).

For (iii), suppose $R_z$ has a nonbipartite component $K$. By the
claim $K$ is triangle-free. We examine its neighbours in $G$.
No private vertex sees $K$, by the bound on $\chi(K)$ in the proof
of (i), and no $t\in Z$ is mixed on $K$, since otherwise we could
extend $b$--$a$--$i$--$t$ by an edge of $K$.

Let $s\in N_Y(z)$ be mixed on $K$. With $xy$ now an edge of $K$,
the same path $a'$--$i$--$z$--$s$--$x$--$y$ as before shows that
$s$ is complete to $A$, and similarly to $B$. All such $s$ therefore
form a stable set. What about the vertices complete to $K$?
The prefix $i$--$z$--$s$ gives $s$ a short contact with $K$, and
so $K\setminus N_G(s)$ is stable by \ref{short}(i). Hence $s$ sees
both ends of some edge of $K$, since otherwise $K$ would be bipartite.
A vertex complete to $K$ must therefore miss $s$, and any two
vertices complete to $K$ are nonadjacent, in both cases by the
exclusion of $K_4$.

It remains to account for the modules $M_l$, $l\notin\{i,j\}$.
Suppose one of them sees $K$. If $z$ misses $M_l$, a neighbour of
$M_l$ in $K$, together with the ends of any edge of $M_l$, gives
a triangle in $Y\setminus N_G(z)$, contrary to our claim. Thus
$M_l\subseteq N_Y(z)$. Take $s\in M_l$ seeing $K$. It cannot be
complete to $K$, since $S_l$ is stable. But then $s$ is mixed on
$K$, so by what we just proved it sees $a,b$, again contradicting
the stability of $S_l$.

We have thus shown that $N_G(K)$ is stable. By \ref{completion},
$K$ is a module of $G$, and hence also of $H$, contrary to the
primeness of $H$.
\end{proof}

\section{One colour on the boundary}\label{ind:section}

Suppose for the moment that $U$ is stable. We should like to give it
colour 7, say. This leaves us six colours for $D$ and the modules.
There is no difficulty with the modules (four colours suffice for
each, and they all miss $D$), but why should six colours suffice
for $D$? Let us first see what happens if $U$ contains an edge.
As before, $S_i=N_H(i)$ and $P(u)=N_H(u)\cap I$.

\begin{lemma}\label{ind:edge}
If $ay$ is an edge of $H[U]$ and $j\in P(y)$, then
$\chi(N_H(a)\setminus S_j)\leq 3$. Consequently, if $U$ is not stable,
then $\chi(D)\leq 6$.
\end{lemma}

\begin{proof}
Suppose that a connected induced subgraph $K$ of $N_H(a)\setminus S_j$
needs four colours. It is triangle-free. Since $j$ misses $K$, $y$ has
a neighbour in $K$, by (A) applied to $jy$. Now $N_K(y)$ is stable,
since $a$ is complete to $K$ and adjacent to $y$.
For each component $L$ of $K\setminus N_K(y)$, take a vertex $b$ in
$N_K(y)$ with a neighbour in $L$. The path $j$--$y$--$b$ gives a short
contact of $b$ with $L$. Thus the non-neighbours of $b$ in $L$ are
stable, as are its neighbours. Hence $K\setminus N_K(y)$ is bipartite.
A third colour for $N_K(y)$ suffices, a contradiction.

Now $N_D(a)\subseteq N_H(a)\setminus S_j$, since $j$ misses $D$.
The remaining vertices of $D$ belong to $\anti{ia}$ for any
$i\in P(a)$. Thus three colours suffice on each set, by the first
assertion and (A), respectively.
\end{proof}

In the absence of an edge in $U$ we have to work rather harder.
In fact we shall prove a little more than we need here. We include
the assertion about the colours on $S_j\cap N_U(a)$ since we shall
use it later when $U$ is not stable. The hypotheses we need are that
$H$ is admissible, $I$ and each $S_i$ are stable, and (A) holds for
triangles and for edges incident with a marker.

\begin{proposition}\label{ind:active}
Let $i\in I$ and $a\in S_i$. Then $E_i=H\setminus N_H[i]$ admits a
six-colouring in which at most three colours occur on $S_j\cap N_U(a)$
for each $j\in I$.
\end{proposition}

\begin{corollary}\label{ind:main}
If the extremal counterexample has a marker, then $U$ contains an edge.
\end{corollary}
\begin{proof}
Take a marker $i$ and $a\in S_i$. By \ref{ind:active} we can
six-colour $D\subseteq E_i$. The same colours suffice for all the
modules, leaving a seventh for $U$ if it is stable.
\end{proof}

\subsection{The four-chromatic component}

For the proof of \ref{ind:active} let $E=E_i$ and put
\[
  B=N_E(a),\qquad R=E\setminus B.
\]
We know that $R$ is three-colourable, since it lies in $\anti{ia}$
and we can apply (A). Moreover $N_U(a)\subseteq B$ (recall that
$S_i$ is stable). Thus, if we can give $B$ three colours, we can
use three other colours on $R$ and both assertions follow. Now
$B$ is triangle-free, so we may assume that $\chi(B)=4$. What we
have to arrange, then, is that some of the colours used on $B$ can
be used again on $R$. We first look at the components of $B$ which
need all four colours. (If $N_U(a)$ is empty we may assume
$\chi(E)\geq6$, since in this case we only have to six-colour $E$.)

\begin{lemma}\label{ind:unique}
There is a unique four-chromatic component $C$ of $B$, and it
contains $N_U(a)$.
\end{lemma}

\begin{proof}
Let $K$ be a four-chromatic component of $B$. Suppose $x$ outside
$K$ sees $K$ and has a neighbour $y$ outside $K$ missing $K$.
We claim that $x$ sees both ends of some edge of $K$. For let $L'$
be a component of $K\setminus N(x)$ and choose $b\in N_K(x)$
with a neighbour in $L'$. As in the proof of \ref{ind:edge}, the
prefix $y$--$x$--$b$ gives a short contact with $L'$, and so $L'$
is bipartite. If $N_K(x)$ were stable, a third colour for it would
give a three-colouring of $K$, a contradiction. This proves the claim.

Now take $y\in N_U(a)$, and choose $j\in P(y)$. By \ref{ind:edge},
$j$ sees $K$, for otherwise $K\subseteq N_H(a)\setminus S_j$.
But $N_K(j)$ is stable. If $y$ lay in another component
of $B$, it would miss $K$, contrary to the claim with $x=j$.
Thus $y\in K$. This proves
both assertions if $N_U(a)$ is nonempty.

Suppose then that $K_1,K_2$ are two distinct four-chromatic components
of $B$. We have just seen that $N_U(a)=\emptyset$, so $\chi(E)\geq6$.
Let $A=N_H(K_1)\cap N_H(K_2)$. We shall show that $A$ is stable
and that deleting it leaves a triangle-free graph.

For $x\in A$ the same argument as in \ref{ind:edge}, given in the
claim above, shows that $x$ sees both ends of an edge in $K_1$
(take for $y$ a neighbour of $x$ in $K_2$), and similarly in $K_2$.
If $x,y\in A$ are adjacent, neither can be complete to $K_2$, since
the other sees an edge there. Thus for each of $x,y$ there is an
edge of $K_2$ between a neighbour and a non-neighbour, giving a
short contact with $K_1$. Consequently the three stable sets
\[
  K_1\setminus N(x),\qquad K_1\setminus N(y),\qquad
  N_{K_1}(x)\cap N_{K_1}(y)
\]
cover $K_1$, a contradiction. So $A$ is stable.

In $H\setminus A$ let $L_h$ consist of $K_h$ and its neighbours
($h=1,2$), and let $L_0$ consist of the remaining vertices.
These sets are disjoint by the choice of $A$. Each is triangle-free,
since a triangle missing either $K_1$ or $K_2$ would contradict (A).
In fact no edge joins two different sets. For suppose that $x\in L_1$
has a neighbour $y$ in $L_0\cup L_2$. Then $x\notin K_1$ and $y$
misses $K_1$, so by the claim $x$ belongs to a triangle in $L_1$.
The same applies to $L_2$. Thus $H\setminus A$ is triangle-free,
as promised. Four colours suffice for it by \ref{basic:cleb}, and
one more for $A$, contradicting $\chi(E)\geq6$.
\end{proof}

By \ref{basic:cleb} there is a set $P\subseteq V(L)$ of positions of
the Clebsch graph $L$ such that $C$ is obtained from $L[P]$ by
replacing each $p\in P$ by a nonempty stable set $C_p$. Let $W$ be
a copy of the Gr\"otzsch graph in $C$. We know how the other vertices
of $C$ can be joined to $W$. We shall need a similar assertion for
vertices outside $C$, where we can no longer exclude triangles.

\begin{lemma}\label{ind:traces}
Let $W$ be an induced Gr\"otzsch graph in a $P_6$-free graph, labelled as in \eqref{order}. Then the possible nonempty stable neighbourhoods in $W$ of vertices outside
$W$ are the sixteen distinct, pairwise incomparable traces $N_L(p)\cap W$.
A vertex with such a trace has no neighbour anticomplete to $W$.
Two vertices with traces at distinct
positions $p,q$ are adjacent if and only if $pq\in E(L)$, even if
triangles are allowed outside $W$.
\end{lemma}

\begin{proof}
When $W$ lies in the component $C$ above, the labelling can be made consistent with the positions of $C$, up to an automorphism of $L$. Indeed, since $W$ has no nonadjacent twins, we can choose representatives of the $C_p$ that include $W$. We may then use \eqref{order}:
the enumeration below shows that the eleven-vertex subsets of $L$ that
are not three-colourable form a single orbit under automorphisms of $L$.

The tests in the proof of \ref{basic:cleb} give the sixteen traces and
exclude a neighbour anticomplete to $W$. Each trace has at least three
elements, whereas distinct positions of $L$ have at most two common
neighbours. This proves incomparability.

For the last assertion we repeat the calculation of \ref{basic:cleb}
with one change: when we add the two vertices to $W$ we allow
triangles. Even so, if $p\ne q$, just one choice for the edge
between them avoids an induced $P_6$. If $p=q$ either choice will do.
All ordered pairs are checked in \file{modules/stable_boundary/verify.py}
by the routine \texttt{type\_test}.
\end{proof}

\subsection{Two new colours}

We can now colour $B\setminus C$ with $1,2,3$, and we fix such a
colouring. On $C$ we have a choice to make. Take any four-colouring
of $L$ with $1,2,3,4$, and give all vertices of $C_p$ the colour of
$p$, for each $p\in P$. We call the restriction of the colouring
of $L$ to $P$ a \emph{palette}. (The reason for starting with all
of $L$ will appear in the proof of the next lemma.)

What colours are left for a vertex $x\in R$? There are the two
new colours, 5 and 6, and any of the four old ones not used on
$N_B(x)$. Let $\Lambda(x)$ be the list of these old colours.
We say that $x$ is \emph{saturated} if $\Lambda(x)=\emptyset$.

\begin{lemma}\label{ind:touch}
If a three-chromatic component $X$ of $R$ contains a saturated
vertex, then $N_W(X)$ contains an edge for every induced Gr\"otzsch
graph $W$ in $C$.
\end{lemma}

\begin{proof}
Let $Y=N_W(X)$. A saturated vertex of $X$ sees a vertex of $B$
of colour 4, necessarily in $C$. If this neighbour lies outside $W$,
its trace on $W$ is stable and nonempty by \ref{basic:cleb}, so
the saturated vertex sees $W$ by \ref{ind:traces}. Hence $Y\ne\emptyset$.

Suppose that $Y$ is stable. We shall find one old colour which
we can use on \emph{any} vertex of $X$. To do this we shall
associate a single position of the Clebsch graph with all of $X$.

Contract $X$ to a single vertex $x$ in $H[W\cup X]$, so that
$N(x)=Y$. No induced $P_6$ arises in this way. Indeed, such a
path would have to contain $x$. If it ended at $x$, we could
end it instead at a neighbour in $X$ of the penultimate vertex.
If it went through $x$, say by way of $u$--$x$--$v$, we could
join $u$ to $v$ by a shortest path with interior in $X$, since
$X$ is connected. In either case we would have an induced path
on at least six vertices in $H$: the other vertices of the path
miss $X$ and, in the second case, $u,v$ are nonadjacent.

By \ref{ind:traces}, $Y=N_L(p)\cap W$ for some position $p$.
Now take a vertex of $X$ seeing $W$. Its trace is contained in
$Y$, and hence is $Y$, since the sixteen traces are incomparable.
Moreover, every neighbour of this vertex in $X$ sees $W$, by the
same lemma. By connectivity, then, every vertex of $X$ has trace
$Y$. In particular $X$ is triangle-free, since any member of $Y$
is complete to $X$.

Extend our palette to $L$. The colour we want is that of $p$.
(Here we need the extension, since $p$ may not belong to $P$.) Certainly
no vertex of $Y$ has this colour. Let $b\in B\setminus W$ have
a neighbour in $X$. Applying \ref{ind:traces} to this neighbour,
we see that $b$ sees $W$, and so $b\in C$. We need only check
that $b$ does not itself occupy position $p$.

Indeed, the prefix $i$--$a$--$b$ gives $b$ a short contact with
$X$, and so $X\setminus N(b)$ is stable. Since $\chi(X)=3$,
$N_X(b)$ contains an edge. Both ends are complete to $Y$, and
therefore $b$ misses $Y$, by $K_4$-freeness. Thus the nonempty
stable trace of $b$ on $W$ differs from $Y$. By \ref{ind:traces}
its position is adjacent to $p$, as $b$ sees a vertex of $X$.
This proves that the colour of $p$ is missing from $N_B(X)$,
contrary to saturation.
\end{proof}

Certainly we cannot extend the colouring if three saturated vertices
form a triangle, or if five of them induce a cycle. There is a variant
of the second difficulty where not all five vertices are saturated.

Let $Q$ be an induced five-cycle in $R$. Mark some pairwise
nonadjacent vertices of $Q$ (possibly none). We call $Q$ a
\emph{marked cycle} if every unmarked vertex is saturated and, for
each marked vertex $x$, the list $\Lambda(x)$ is a singleton and
there is a vertex $x'\in R\setminus Q$, its \emph{partner}, with
$\Lambda(x')=\Lambda(x)$, seeing precisely $x$ and its two neighbours
on $Q$. Notice that at least one of $x,x'$ must receive a new
colour. Thus we can choose at each of the five positions a vertex
receiving a new colour, and the five chosen vertices still form
a cycle (possibly with a chord). We show that these are the only difficulties.

\begin{lemma}\label{ind:list}
If $R$ contains neither a triangle of saturated vertices nor a marked
cycle, the colouring of $B$ extends to a six-colouring of $E$.
\end{lemma}

\begin{proof}
Let $X$ be a component of $R$. We have two new colours for it,
so we may assume that $\chi(X)=3$. Even then, if one old colour
is missing from $N_B(X)$, we can use it as our third colour on
all of $X$. Thus we may assume that all four old colours occur
on $N_B(X)$, and in particular that $X$ has a neighbour in $C$.

Call $b\in N_B(X)$ \emph{active} on $X$. Since $i$--$a$--$b$ gives
a short contact, each component of $X\setminus N(b)$ is a proper
module of $X$. Every such module is bipartite, having a complete
neighbour in the three-colourable graph $X$.

Suppose first that $X$ is complete tripartite. An active vertex $b$
misses some part, since it is not complete to a triangle. If $b$
distinguished two vertices in another part, these two, with a
vertex of the missed part between them, would extend $b$ to an
induced four-vertex path, contrary to shortness. Thus the vertices
in each part have the same list. Not all three lists are empty
(take one vertex from each part), so we can colour one part from
its list and give the other two parts colours 5 and 6.

We may assume therefore that $X$ is not complete tripartite.
Let $M$ be a maximal proper connected module of $X$ containing an
edge. We call such a set a \emph{block}. It is bipartite since
it has a complete neighbour in $X$. No two blocks overlap. For if
$M,M'$ overlap, there is an edge of $M$ from $M\setminus M'$ to
$M\cap M'$, by connectivity. Its end in $M\setminus M'$ sees
all of $M'$, so every vertex of $M'\setminus M$ sees all of $M$;
and now every vertex of $M\setminus M'$ sees all of $M'$. Thus
the two differences and the intersection are pairwise complete
and each is stable, since there is no $K_4$. But $M\cup M'$ is a
module containing a triangle, and so must be all of $X$, making
$X$ complete tripartite. Nor can there be an edge between two
disjoint blocks, for then each is complete to the other, and we
obtain a $K_4$ by taking the ends of an edge in each.

Make a block of each vertex not yet accounted for. The advantage
of this partition is that we can use the old colours in one block
without regard to their use in any other block. To see this,
let $xy$ be an edge joining different blocks and take any old
colour, 1 say. Choose $b\in N_B(X)$ of colour 1. If $b$ misses
both $x,y$, the component of $X\setminus N(b)$ containing $xy$
is a proper connected module containing an edge, and so is
contained in a block. This is impossible. Hence 1 is absent from
at least one of the two lists. The same holds for each old colour,
and so $\Lambda(x)\cap\Lambda(y)=\emptyset$.

We have only to decide where to use 5 and 6. Colour a block $M$
by itself, respecting the lists, and using as few \emph{distinct}
new colours as possible. Call their number the \emph{weight} of
$M$. For a singleton this is one or zero according as its vertex
is saturated or not.

Let $M$ have an edge. We claim that we have just one list on
each side of $M$. It suffices to see how an active $b$ can be
mixed on $M$. Take $y\in M$ missed by $b$. Every $x\in N_X(M)$
sees $y$, and so sees $b$ by the argument for the edge $xy$
above. In particular $N_M(b)$ is stable: an edge in it would
give a $K_4$ with $b$ and any such $x$. But $M\setminus N(b)$
is stable too, by shortness applied to $M$. Thus $b$ sees
precisely one side of $M$, since a connected bipartite graph
has only one bipartition. This proves the claim.

Thus it suffices to colour the ends of any one edge of $M$ and
give their colours to the two sides. In particular $M$ has weight
two just when both lists are empty. In that case all neighbouring
blocks are singletons of weight zero, for a saturated neighbour
and the ends of the edge would form a saturated triangle. So we
may give $M$ colours 5 and 6.

This leaves the blocks of weight one. Either new colour will do
on any one of them, since 5 and 6 are interchangeable. It suffices,
then, to show that the graph on these blocks is bipartite.
By taking one vertex from each block we obtain this graph as an
induced subgraph of $X$. A shortest odd cycle thus has length three
or five, if one exists. A triangle could contain no nonsingleton
block, since that would give a $K_4$, and three singletons of weight
one would give a saturated triangle.

Consider then an induced five-cycle of blocks. Choose a saturated
vertex from each block that contains one. Each remaining block is nonsingleton.
Its two lists are nonempty, and they must be the same singleton,
since otherwise we could colour the two sides with distinct old
colours. In each such block choose any vertex, mark it, and take a
neighbour in the block as its partner. No two nonsingleton blocks
are adjacent, and the partners have the required adjacencies on the
cycle since they belong to the same blocks as the marked vertices.
We have a marked cycle, a contradiction.

Thus we can assign colours 5 and 6 to the blocks of weight one so
that adjacent blocks get different colours. Within each such block
use the assigned colour and old colours, and in blocks of weight zero
use only old colours. Disjointness of the lists across adjacent blocks
now gives a colouring of $X$.
\end{proof}

\subsection{Choosing the palette}

It remains to choose the four-colouring of $C$. We could try to
find, for each triangle in $R$, a palette leaving an old colour
available at one of its vertices. But even if we did this, the
palette might depend on the triangle. We must find \emph{one}
palette which works for every triangle and also gives no marked
cycle, so that we can apply \ref{ind:list}.

First let us see how much we can tell about the lists on a few
vertices $x_1,\ldots,x_k$ of $R$ by looking at just one vertex
$v_p$ in each $C_p$. Fix these representatives, the same for all
the tuples, and form the array with columns
\[
  A_j=\{p\in P:v_p\text{ is adjacent to } x_j\}.
\]
Row $p$ records the neighbours of $v_p$ on the tuple. Test the
graph on the tuple, the representatives and $a,i$ for an induced
$P_6$ or a $K_4$. Here $a$ sees all representatives, $i$ sees
only $a$, and both miss the tuple.

If the positions in $A_j$ use colour $c$, certainly $x_j$ cannot
use $c$. The converse could fail even if $x_j$ had no neighbours
in $B\setminus C$. Indeed $C_p$ need not be a module of $H$, and
$x_j$ might see a vertex of $C_p$ other than $v_p$ and miss $v_p$.
But then we can choose that neighbour in place of $v_p$, and this
changes only row $p$. Accordingly, given a list of possible arrays,
let $A_j^+$ be the union of the $j$th columns of all listed arrays
differing from ours in \emph{at most one row}.
Suppose that for our tuple we have listed the arrays for all
choices of representatives. Then we have accounted for every
neighbour of $x_j$ in $C$: indeed, if $y\in C_p$ sees $x_j$,
taking $y$ for $v_p$ puts $p$ in $A_j^+$.

A possible neighbour in $B\setminus C$ may cost us three colours.
Add one vertex of $B\setminus C$ at a time; it sees $a$, misses $i$
and all the representatives, and we try all allowable choices
of its neighbours on the tuple. Let $O$ be the union of the
sets of indices so obtained. If $j\in O$, we do not know which
of $1,2,3$ such a neighbour of $x_j$ might receive, so we give
up all three at $x_j$. Thus we put
\[
  F_j(\phi)=
  \{c\in\{1,2,3,4\}: A_j^+\cap\phi^{-1}(c)=\emptyset
                     \text{ and }(c=4\text{ or }j\notin O)\}.
\]
With the proviso above about the list of arrays,
$F_j(\phi)\subseteq\Lambda(x_j)$. For instance, if $4\in F_j(\phi)$,
no position in $A_j^+$ has colour 4, and no vertex outside $C$
in $B$ has colour 4 either. For the other three colours we use
also the fact that $j\notin O$.

\paragraph{The cycle test.}
Let $x_0,\ldots,x_4$ in order form a marked cycle $Q$, with
subscripts taken modulo five, and let $X$ be its component in $R$.
Then $\chi(X)=3$. Since the marks form a stable set there are
at least three saturated vertices on $Q$; in particular $X$ has
a neighbour in $C$.

We can tell from a row of the array whether its representative
$b$ sees $X$. For if it does, $X\setminus N(b)$ is bipartite
and so $b$ must see $Q$. Also, by shortness applied to $Q$,
the vertices of $Q$ missed by $b$ form a stable set. Thus for
each row we try the empty set and the complements of the stable
sets of $Q$, rejecting an induced $P_6$ or a $K_4$ as soon as
one occurs. We have the same choices for the extra row in
computing $O$. Among the representatives there is a copy of the
Gr\"otzsch graph, and by \ref{ind:touch} some edge of this copy
has both ends seeing $X$. Hence two adjacent positions must have
nonempty rows.

Fix a palette $\phi$. We need not guess all the marks on $Q$.
For each $j$ with $F_j(\phi)\ne\emptyset$, we already know that
$x_j$ is marked: it has an old colour available. Moreover
$F_j(\phi)=\Lambda(x_j)$, since the latter is a singleton. Let
us see what the array tells us about its partner $x'_j$.

Keep the representatives, but take $x'_j$ in place of $x_j$ on
the cycle. This changes at most one column, $A_j$ to $A'_j$ say.
Writing $Y=\bigcup_\ell A_\ell$, we have
\[
   A_{j-1}=A_{j+1}=Y\setminus (A_j\cap A'_j),
   \qquad A_j\cap A'_j\text{ is stable}.
\]
Indeed, the representatives with positions in $Y$
are just those seeing $X$, and so are the same for the two cycles.
Take one such representative $b$. If $b$ sees both $x_j,x'_j$,
then $b,x_j,x'_j$ form a triangle, and neither $x_{j-1}$ nor
$x_{j+1}$ can be complete to it. Thus $b$ misses both. If $b$
misses $x_j$, it must see both $x_{j-1},x_{j+1}$ by shortness
on $Q$, and if it misses $x'_j$ the other cycle gives the same
conclusion. This proves the equality. The intersection is stable
since it represents common neighbours of the ends of the edge
$x_jx'_j$.

The second cycle need not be marked. But it still contains the
saturated vertices of $Q$, so its array passes all the preliminary
tests, whatever the choice of representatives. Consequently we
can form $F'_j(\phi)$ for it just as before, and
$F'_j(\phi)\subseteq\Lambda(x'_j)=\Lambda(x_j)=F_j(\phi)$.

We discard $\phi$ if we find an array with the following
properties. The indices $j$ with $F_j(\phi)\ne\emptyset$ are
pairwise nonconsecutive; for each of them $F_j(\phi)$ is a
singleton and there is a second array as above, satisfying also
$F'_j(\phi)\subseteq F_j(\phi)$. In particular we discard $\phi$
if all five sets are empty. If there are two indices, we look
for the two partners separately. We may lose a palette this way
if the proposed partners cannot occur together, but we are sure
to lose every palette giving a marked cycle. Let $\Phi$ consist
of the palettes left.

\paragraph{The triangle test.}
Suppose, for a contradiction, that each $\phi\in\Phi$ saturates a
triangle of $R$. These triangles need not be the same. Call a triangle
\emph{relevant} if some palette in $\Phi$ saturates it.
Each vertex $x_j$ of a relevant triangle has a neighbour in $C$,
since otherwise it could take colour 4. In fact $x_j$ sees every
copy $W$ of the Gr\"otzsch graph in $C$. For if its neighbour lies
in $C\setminus W$, this follows from \ref{ind:traces} applied to
that neighbour.

We show that two vertices $x,y$ of a relevant triangle cannot have
different stable traces on the same $W$. Suppose they do. By
\ref{ind:traces}, their positions $p,q$ in $L$ are distinct and
adjacent. All neighbours of $x$ in $B$ lie in $C$, since
$B\setminus C$ misses $W$. Every such neighbour outside $C_p$ is on
a position adjacent to $p$, again by \ref{ind:traces}, using the
definition of the trace for neighbours in $W$. Fix a palette saturating
the triangle and extend it to $L$. Since $x$ sees the colour of $p$,
it has a neighbour $b\in C_p$, and similarly $y$ has a neighbour
$d\in C_q$. But $x$ sees $d$, $y$ sees $b$, and $b,d$ are adjacent,
a contradiction. This is why we use colourings extending to all of $L$.

Enumerate nonempty subsets of $P$ as single columns, then adjacent
pairs, then unordered triples $s=(A_1,A_2,A_3)$ forming a triangle;
repetitions are permitted. Test for the forbidden subgraphs as before.
In particular the pairwise intersections must be stable and the
triple intersection empty. Let $\mathcal T$ be the resulting list
and put $Y(s)=A_1\cup A_2\cup A_3$. For $O$ try every proper subset
of the triangle. Retain on the initial list $\mathcal L$ of candidates
for relevance only triples satisfying the following conditions.
\begin{enumerate}
\item $L[P\setminus Y(s)]$ is bipartite: together with the vertex $a$,
complete to it, it lies in the three-colourable antineighbourhood of
the triangle in $H$.
\item On each $W$ among the representatives the three traces are
nonempty. Any stable traces among them are equal, and not all three
are stable. The latter follows since three equal nonempty traces
would have a common neighbour.
\item Each $L[A_j]$ is three-colourable. Otherwise $A_j$ contains
the positions of some $W$, and the two other vertices of the triangle
have stable traces there by the exclusion of $K_4$. They cannot be
equal since the three traces would intersect, nor different by the
preceding exclusion.
\end{enumerate}

\paragraph{One palette for all triangles.}
Fix a triple $s$ on our list. Suppose that a triangle giving $s$
really occurs. The question is whether some palette in $\Phi$
works for this triangle and for every triangle that could occur
with it. If so we have the colouring we want. This suggests the
following way of shortening the list.

At the start of each round enlarge the columns as before, using
$\mathcal T$ in the first round and the current list $\mathcal L$
thereafter, and allowing all permutations of the three columns. Put
\[
  \mathcal F(s)=\{\phi\in\Phi:F_j(\phi)\ne\emptyset
                                \text{ for some }j\}.
\]
First delete all $s$ with $\mathcal F(s)=\Phi$. For remaining
triples $s,u$, write $u\mid s$ if each vertex of $u$ can be added
\emph{separately} to the graph for $s$, with its prescribed column
and missing $a,i$, subject to the following rule.

All the triangles in one component $X$ of $R$ give the same
union. Indeed, if $T$ is such a triangle, every $b\in N_B(X)$
sees $T$, since $X\setminus N(b)$ is bipartite. Thus
$N_B(T)=N_B(X)$, and the union just records which representatives
lie in this set.

Consequently, if $Y(s)\ne Y(u)$, the two triangles must belong to
different components; we require the added vertex to miss the
triangle of $s$. If $Y(s)=Y(u)$, we try all adjacencies to that
triangle which give neither forbidden subgraph. We must also allow
the two triangles to have a vertex in common. So if a vertex of
the triangle of $s$ already has the required column, we may use
it instead of adding a vertex. In particular $s\mid s$.
In the second step we delete $s$ if
\[
                \bigcap_{u:\,u\mid s}\mathcal F(u)\ne\emptyset,
\]
making these deletions simultaneously.

To justify the two steps, take an actual relevant triangle $T$.
We claim that its triple stays on the list throughout, for
\emph{every} choice of the representatives. The initial list
has this property by construction. Suppose the claim holds at
the start of a round, fix the representatives, and let $s$ be
the triple of $T$.

Choose a palette saturating $T$. It still saturates $T$ if we
change a representative, since we give the whole of $C_p$ the
same colour. Thus, by induction, all the changes of one row
needed for $T$ are available when we form the enlarged columns.
It follows that $F_j(\phi)\subseteq\Lambda(x_j)$ for the vertices
of $T$, for every $\phi\in\Phi$. In particular, for the palette
we chose all three sets are empty. This palette is missing from
$\mathcal F(s)$, so the first step does not delete $s$.

For the second step we need a triangle for each $\phi\in\Phi$,
and this is where we use our assumption that every $\phi$ saturates
one. Choose such a triangle and let $u$ be its triple, using
\emph{the same} representatives as for $T$. By the first step
$u$ is still on the list and $\phi\notin\mathcal F(u)$. But
$u\mid s$, since the two triangles actually occur together.
So $\phi$ does not belong to the intersection. This holds for
every $\phi\in\Phi$, proving the claim by induction. Hence it
will suffice to check that $\Phi$ is nonempty and the list of
triples becomes empty.

\paragraph{The enumeration.}
We can make the calculation for just eight choices of $P$.
Indeed, each permutation of the five generators of $L$ extends
to an invertible linear map, since the only dependence among
them is that their sum is zero. Together with the translations
this gives $16\cdot 5!=1920$ automorphisms. List the stable
subsets of $L$ and take all unions of three of them. This accounts
for precisely the three-colourable subsets, leaving the eight
orbits in the table. In particular the remaining sets of size
eleven form one orbit, as used in \ref{ind:traces}. Enumerate the $1190$
partitions of $L$ into four stable sets by taking three disjoint stable
sets and testing their complement. Restrict each partition to $P$,
distinguish colour 4 in all four ways, and identify permutations of
colours $1,2,3$. These permutations preserve the tests since $O$ treats
all three equally. For a fixed $P$ use its stabiliser to test one
palette or one anchor $s$ per orbit, always restoring \emph{all}
images of the possible $u$ in the intersection.

Here $m=\sum_{p\in P}2^p$ and $q$ counts cycle arrays before the
palette test. The last column counts surviving orbits of triples,
first just after step one of round one, then after each full round.
\begin{center}
\begin{tabular}{rrrrrl}
$|P|$ & $m$ & $q$ & $|\Phi|$ & $|\mathcal T|$ & Remaining orbits\\
\hline
11&7135 &4470&80  &142542&$9748,20,1,0$\\
12&7167 &2480&1118&187958&$32425,12,0$\\
13&8191 &1530&2184&205574&$10726,6,0$\\
13&15871&1830&2016&258229&$20758,4,0$\\
14&16383&1100&3568&230354&$2432,8,0$\\
14&28671&1180&2556&290779&$7848,3,0$\\
15&32767&750 &4240&269331&$1250,3,0$\\
16&65535&400 &4760&272792&$114,0$\\
\hline
\end{tabular}
\end{center}
See \texttt{verify.py}, \texttt{cycles.cpp} and \texttt{triangles.cpp}
in \file{modules/stable_boundary}. Each row ends in zero. Hence some
palette in $\Phi$ saturates no triangle and by \ref{ind:list} extends
to a six-colouring of $E$.

For the last assertion of \ref{ind:active}, take $j\in I$ seeing
$N_U(a)\subseteq C$ (\ref{ind:unique}). Since $j$ misses $a$,
$j\notin C$. Fix a copy $W$ in $C$. The stable set $N_C(j)$ meets
$W$, by \ref{ind:traces} applied if necessary to a neighbour of $j$
in $C$. Let $p$ be the position of the trace of $j$ on $W$.
All neighbours of $j$ in $C$ occupy positions adjacent to $p$:
one at $p$ itself would form a triangle with $j$ and a common
neighbour in $W$. Thus $S_j\cap N_U(a)$ misses the colour of $p$
in the extension to $L$, for every $j$ in this one colouring.
This proves \ref{ind:active}.

\section{Three colours on the boundary}\label{bdy:sec}

We return to the graph $H$ obtained from the extremal counterexample
$G$ by keeping just one vertex $i$ of each $M_i$. Suppose that we
have coloured $U$ and are about to put back the modules. For $M_i$
we need at most four colours, and any four will do provided none
occurs on $S_i$. Thus we could allow three colours on each $S_i$,
and use quite different triples for different markers. In fact, if
we disregard $D$ for the time being, one triple suffices.

\begin{proposition}\label{bdy:main}
If $I\ne\emptyset$, then $\chi(H[U])\leq 3$.
\end{proposition}

Suppose the proposition is false. Choose $F\subseteq U$ minimal
with $\chi(H[F])>3$, and write $F$ also for the graph it induces.
Then $F$ is connected and 4-vertex-critical, and so is one of the
$80$ graphs considered earlier.

We have not yet used the fact that $F$ lies in $U$. It means that
we can cover $F$ by the stable sets $S_i\cap F$, $i\in I$. Take
$J\subseteq I$ minimal giving such a cover. Now each $i\in J$ has
a \emph{private} vertex in $F$, that is, one seeing $i$ but no
other member of $J$; otherwise we could drop $i$ from $J$. In
particular the sets of the cover are nonempty and distinct.

We keep the markers giving this cover, as well as $F$. Later we
shall need to know how many colours each of them sees. There is
a more immediate advantage in keeping them: a module of $F$
containing an edge can no longer be a module when we adjoin $J$.

\begin{lemma}\label{bdy:short}
Let $X=F\cup J$. No proper connected module of $H[X]$ contains an
edge. Consequently $X\setminus N(v)$ is stable whenever $v$ has
a short contact with $X$.
\end{lemma}
\begin{proof}
For suppose that $M$ is such a module and $xy$ is an edge of $M$.
Since $H[X]$ is connected, some vertex of $X\setminus M$ is complete
to $M$. So every edge of $M$ belongs to a triangle. But no marker
belongs to a triangle, and every vertex of $M$ lies on an edge of
$M$ (since $M$ is connected). Thus $M\subseteq F$. Now choose
$i\in J$ seeing $x$. Since $i\notin M$, it sees $y$ as well, again
a contradiction.

If $v$ has a short contact with $X$, each component of
$X\setminus N(v)$ is a proper module of $H[X]$, and hence has only
one vertex. This proves the second assertion.
\end{proof}

\begin{lemma}\label{bdy:outside}
If $F$ contains a triangle, then $\anti{F}$ is bipartite in $H$.
If, moreover, no stable set of $F$ meets every triangle of $F$,
then $\anti{F}$ is stable.
\end{lemma}
\begin{proof}
Let $K$ be a component of $\anti{F}$ containing an edge.
There is no triangle in $K$, for $F$ would lie in its
antineighbourhood, contrary to (A) since $\chi(F)=4$.
For the same reason no edge of $K$ has a marker as an end, and
so there is no marker in $K$.

Put $S=N_H(K)$, and let $p\in S$. Then $p$ sees $F$ (otherwise
$p$ would belong to $K$), but is not complete to $F$, since $F$
contains a triangle. Thus there is an edge $xy$ of $F$ with $p$
adjacent to $y$ and not to $x$, say. The path $x$--$y$--$p$ gives
$p$ a short contact with $K$, and so $K\setminus N(p)$ is stable
since $K$ is triangle-free.

Suppose first that $K$ is not bipartite. Then $N_K(p)$ cannot
also be stable, and this holds for every $p\in S$. Hence $S$
contains no marker. Thus $K\subseteq D$ and putting back the modules
does not change $S$, that is, $N_G(K)=S$. If $S$ is stable,
\ref{completion} makes $K$ a module of $G$, and hence of $H$,
contrary to primeness.

Thus $S$ has an edge $pq$. Neither end is complete to $K$, since the
other sees both ends of an edge of $K$. But $K$ is anticomplete to $X$, and an edge
of $K$ distinguishing the neighbours and non-neighbours of $p$ gives $p$
a short contact with $X$. The same holds for $q$. By
\ref{bdy:short}, $X$ is covered by the three stable sets
$X\setminus N(p)$, $X\setminus N(q)$ and $X\cap N(p)\cap N(q)$, a
contradiction.

Suppose now that no stable set of $F$ meets every triangle of $F$.
If a marker $i$ sees $K$, it also sees $F$. Since $S_i$ is stable,
an edge of $K$ with just one end in $S_i$ gives $i$ a short contact
with $F$. As $S_i\cap F$ is stable, $F\setminus S_i$ contains a
triangle. The component containing this triangle is a proper module
of $F$ and has a complete neighbour. That neighbour and the triangle
form a $K_4$, a contradiction. Thus $K$ is anticomplete to $J$.
By primeness some vertex $v$ has a neighbour and a non-neighbour in $K$.
It sees $F$; an edge of $K$ whose ends it distinguishes gives it
a short contact with $X$, since $K$ is anticomplete to $X$. Now $F\setminus N(v)$ is stable by
\ref{bdy:short} and meets every triangle of $F$ (otherwise $v$
would be complete to a triangle), again a contradiction.
\end{proof}

\subsection{From a critical graph to a list of colouring problems}

The order of $F$ is bounded, but neither the order of $H$ nor the
number of markers is bounded by the argument. We explain how to
eliminate a choice of $F,J$ by giving a seven-colouring of $G$,
irrespective of the number of vertices outside $F\cup J$.

\paragraph{Frames.}

Number the graphs in the accompanying copy of the catalogue
of~\cite{CGSZ} from zero and write $F_k$ for entry $k$.
We need the list of \emph{vertex}-critical graphs, not the shorter
list of critical graphs. To check the input we verify that the file
contains 80 pairwise non-isomorphic $P_6$-free graphs and that each
is not 3-colourable but becomes so on deleting any vertex. The count
of 80 in~\cite{CGSZ} then ensures that no graph is missing. The only triangle-free entry is the Gr\"otzsch graph.

Call $H[F\cup J]$, with the roles of the vertices specified, a
\emph{frame}. To enumerate frames take each $K_4$-free entry and
adjoin nonadjacent markers, one for each of a minimal cover of the
entry by stable sets. We use the following tests throughout this section:
\begin{enumerate}
\item reject an induced $P_6$, a $K_4$, adjacent markers, or a marker
in a triangle;
\item test 3-colourability of the antineighbourhood of each triangle
and of each edge at a marker;
\item for each visible good pair and each common neighbour apply
the bipartiteness and incidence tests of \ref{mark:good}.
\end{enumerate}
These are necessary tests on induced subgraphs retaining any subset
of the markers. In the last test the edge between the private sides and the
common neighbour are present, so the pair is good in the original
graph. To enumerate covers, choose an uncovered vertex, try each
remaining stable set containing it, and recurse, discarding a branch
already containing a $P_6$. At the end require each set to have a
private element.

There is a short reason why the Gr\"otzsch graph $W$ admits no such
cover. By \ref{ind:traces}, the positions in $L$ of markers seeing
$W$ form a stable set. None is in $W$, for then that vertex of $W$
would not be covered. But the five positions outside $W$ induce the
cycle $5,10,14,15,13,5$ in the labelling \eqref{order}. At most two
can be used, each covering only three vertices. Thus every triangle-free
induced subgraph of $H[U]$ is 3-colourable and our $F$ contains a triangle.

The tests leave 22 graphs and 95 labelled covers, or 37 up to
automorphisms of the respective graphs. We use three different kinds
of labels. A \emph{catalogue number} $k$ names the graph $F_k$.
A \emph{cover number} names one of the 95 labelled covers. Finally
the \emph{positions} in a frame are the vertices of $F_k$ in catalogue
order, followed by its markers. All three numberings start at zero.

For comparison with the programs, the code of a trace $T$ is
$\sum_{r\in T}2^r$. The markers of a cover are ordered by increasing
code, and the covers by catalogue number and then lexicographically
by the tuple of codes. Thus, for instance, the four markers of
cover 0 (a cover of $F_1$) see respectively $\{0\},\{1,2\},\{3,4\}$
and $\{5\}$ in $F_1$, giving the tuple $(1,6,24,32)$. We usually
give the sets themselves.

\paragraph{Types.}

An ordinary vertex $v$ missing all the markers of $J$ need not
belong to $D$, since it may see a marker outside $J$. Thus in
specifying the \emph{type} of $v$ we give its neighbours in the
frame and also say whether $v$ belongs to $U$ or to $D$. For a marker
its type is just its trace on $F$. Here we include the vertices
of the frame itself, taking open neighbourhoods as usual.

To test a type we adjoin one vertex to the frame, and to test a
pair of types we adjoin two, trying both choices for the edge
between them. A vertex of $D$ misses every marker. For a vertex
of $U$ missing $J$ we may go a little further and adjoin a marker
seeing it, trying all permissible traces on $F$ (including the
empty trace). If two adjacent vertices require such witnesses,
the witnesses are distinct and each misses the other vertex, since
a marker has a stable neighbourhood.

To use a vertex twice in a test (for instance, a vertex already in
the frame), we make a copy of it, nonadjacent to it and with the
same neighbours.
Neither a $K_4$ nor an induced $P_6$ can contain both, and in
colouring an antineighbourhood we may give the copy the colour
of the original. As for the test on good pairs, identifying the two
copies preserves both the common neighbour and the edge between the
private sides. (A marker and its own copy cannot be a good pair.)

Similarly we may reject a copy in $U$ of a catalogue entry already
excluded. The identification is one-to-one on this copy, since
a vertex-critical graph has no nonadjacent twins. If only some
covers of the entry have been excluded, we must check the marker
traces as well. Markers with distinct traces remain distinct.
We appeal to primeness and criticality only in the original graphs.

\paragraph{Supports.}
We use two graphs on the types. In the first we join two types if
the tests allow an edge between them. In the second we join them
if at least one of the two choices of adjacency passes the tests.
Extra edges in either graph do no harm. The types occurring in $H$
lie in a maximal clique of the second graph containing all the
frame types. We call such an upper bound on the set of types
a \emph{support}.

We either list these maximal cliques or choose two incompatible
types and delete one in each of two branches.
To list maximal cliques we keep, besides
the current clique, two sets of vertices which can be added to it:
those still to be tried and those already tried. Choose a pivot in
either set. Of the vertices still to be tried it suffices to take
the non-neighbours of the pivot (including the pivot itself if
still to be tried), moving each to the second set after its branch.
Indeed, a maximal clique extending the current one must contain
the pivot or a non-neighbour of it.

\paragraph{How many colours does a type need?}
The vertices of an ordinary type induce a triangle-free graph:
they have a common neighbour if the trace is nonempty, and otherwise
we can use \ref{bdy:outside}. Thus if we can exclude an edge, one
colour suffices, and if we can exclude an induced $C_5$, two suffice
(a longer odd hole contains a $P_6$). For a type missing $F$,
\ref{bdy:outside} gives two colours, or one under its additional
hypothesis.

In any event three colours suffice. We proved this above for every
triangle-free induced subgraph of $H[U]$. For a $D$-type, choose a
triangle in $F$. The whole type misses some vertex of this triangle
and also a marker covering that vertex, so we can apply (A) to the
edge between them. Some certificates use the weaker bound of four.

\paragraph{How many colours does a marker see?}
We give each ordinary type a list of colours from $\{1,\ldots,7\}$,
at least as many as its bound requires. Distinct types joined in the first
graph get disjoint lists. Now we could give each marker type a list
of four colours, disjoint from the lists of all the types that may
see it. This would do, but it may ask too much. For suppose that
$i,j$ have the same trace on $F$. The rest of $S_i$ and the rest
of $S_j$ may be quite different, and there is no reason to insist
on the same four colours for $M_i$ and $M_j$.

Fix a marker $i$ with trace $T$. To bound the number of colours
on $S_i$, it is only the types occurring \emph{together} in $S_i$
that concern us. Take as vertices the types in our support that
can see a marker with trace $T$. Join two if we can adjoin to the
frame a marker with this trace and two nonadjacent neighbours of
it, one of each type, without failing any of the tests.

Now choose one vertex of each type occurring in $S_i$. Any two
of the vertices chosen are nonadjacent, since $S_i$ is stable,
and $i$ itself serves as the marker in the test. Thus their types
form a clique. For each maximal clique we take the union of the
lists on its members and ask that this union have size at most
three. This is the \emph{single-marker test}. If it succeeds,
we may colour all the ordinary vertices from their lists, and then
choose four colours for each $M_i$ separately. It makes no
difference how many vertices of any one type we have.

\paragraph{Three refinements.}
\begin{enumerate}
\item Suppose we can find lists if we allow three colours for one
type and two for another, and also if we interchange the two
bounds, but not if we allow three for each. It would be enough to
show that the two types cannot both contain an induced $C_5$.

More generally, for an ordinary type and $k=1,2,3$ consider the
event that the vertices of the type need at least $k$ colours.
By the bounds above, a witness is a vertex for $k=1$, an edge
for $k=2$ and an induced $C_5$ for $k=3$. For a marker type the
only event is that it occurs. For two different types we test
compatibility by trying all ways of putting edges between the two
witnesses. We count events for the same type as compatible. The
events that hold in $H$ therefore form a clique in this graph.

If several events cannot all hold, we branch on which one fails.
For instance, on ruling out an edge we also rule out a five-cycle.
In general, when we discard an event we discard all higher
thresholds for that type as well. The largest remaining threshold
gives the length required of its list; if none remains we may
omit the type.
\item Sometimes we already know that a type occurs. If we are
testing a vertex or a pair, adjoin a representative of that type
and try all its possible adjacencies to the vertex or pair.
We do the same for a prescribed edge, cycle or set of markers.
Here we can use several witnesses one at a time. Indeed, any
choice that occurs in $H$ must pass each test separately. We may
therefore reject it as soon as one test fails, without having to
fit the witnesses in the different tests together.
\item Let $K_t$ consist of all ordinary vertices with trace $t$ on
the whole frame. We can often rule out a neighbour of a vertex
in $K_t$ if we know that the vertex also has a neighbour in
$K_t$ itself. We therefore leave the isolates of $H[K_t]$ in
their old types and give the rest of $K_t$ a separate list.
There is no edge between the two sets, so their lists may overlap.

To test a possible edge from a vertex in the new set, adjoin a
neighbour of that vertex in $K_t$. If the two ends are in new
sets for different traces, adjoin a neighbour for each. Between
the two pairs one edge is prescribed and we try all eight choices
for the other three. To bound the colours needed within $K_t$
we test ordinary vertices without requiring marker witnesses.
If $t$ misses the fixed markers this amounts to the test for the
$D$-type; otherwise $K_t$ is stable. There is one further way
to show that $K_t$ is stable. If no possible vertex outside $K_t$
can distinguish the ends of an edge in it, then any nontrivial
component of $H[K_t]$ would be a proper module of $H$.
\end{enumerate}

We write $U(r_1,\ldots,r_k)$ and $D(r_1,\ldots,r_k)$ for the
ordinary types in $U$ and $D$ with trace \emph{exactly}
$\{r_1,\ldots,r_k\}$ on the current frame. Write $K(r_1,\ldots,r_k)$
for their union, and $K(\emptyset)$ for the class with empty trace.
These are classes of vertices, not cliques. For example, $K(5)$
contains the ordinary vertices whose sole neighbour in the frame is
position 5.

\subsection{The non-wheel frames}

The table gives the order of the proof. A row is finished only when
the listed frames have been excluded in \emph{every} realisation.
From then on we may exclude a copy of such a frame anywhere in $H$
with the specified vertex roles.
In particular, once all covers of $F_k$ have been treated, we may
exclude $F_k$ anywhere in $U$. The first column gives directory prefixes
in \file{modules/boundary_bound}. The last two rows will be treated
in the next subsection.
\begin{center}
\small
\begin{tabular}{clrr}
\toprule
Files & Representatives of cover orbits & New covers & Total\\
\midrule
01&56,57,63,66,69,70,78,83,84,85,86,87,88,89,94&32&32\\
05&77&1&33\\
07&54&2&35\\
08,09&62,64&3&38\\
10&10,13,16,22,23,25,26&18&56\\
11&17,21,67,68,76&5&61\\
12&18&3&64\\
13&28,29,43&21&85\\
16--19&0&5&90\\
14,15&3&5&95\\
\bottomrule
\end{tabular}
\end{center}
All lists, edge tests and branches below are checked by the programs.
We say that a support is settled \emph{directly} if one assignment
of lists suffices for the entire support.

\paragraph{The first two rows: using an earlier exclusion.}
The first row needs just 27 assignments. In cover 77 we can now
discard two $U$-types. Here are the traces and, in catalogue order,
the vertices of the induced $F_{24}$ they give. The new vertex is
denoted by $x$; the positions $0,\ldots,8$ are those of $F_{25}$.
\[
\begin{array}{c|l}
\text{trace of }x&\text{copy of }F_{24}\\ \hline
\{0,1,5,6,9,12\}&1,5,3,x,2,8,0,6,7\\
\{2,3,4,5,11,12\}&0,8,2,4,3,5,1,x,7
\end{array}
\]
The remaining 64 types admit one assignment.

\paragraph{Cover 54: enlarging the frame.}
One of the four maximal supports is settled directly. In each of
the other three we have an assignment if any one of
\[
 U(0,1,3,4),\qquad U(0,1,6,8,9),\qquad U(2,3,4,5,7,10)
\]
is absent. Otherwise choose representatives $u,v,w$ respectively,
and a marker $m$ adjacent to $u$. Its trace on $F_7$ is empty:
every possible nonempty marker trace meets $\{0,1,3,4\}$, and the
neighbours of $m$ are stable. Of the 32 choices for $mv,uv,mw,uw,vw$
only the following survive. The middle column gives the codes used
in the files, with the five bits in the order above, $mv$ the low bit.
\[
\begin{array}{l|r|r}
\text{edges in addition to }mu&\text{code}&\text{assignments}\\ \hline
uv,mw,vw&22&56\\
mv,uw,vw&25&88\\
uv,uw,vw&26&1260
\end{array}
\]
Here the frame has been enlarged by $m,u,v,w$. If we combine the
refined parts of an old type, we keep its old bound whenever an
internal edge is possible. Otherwise the maximum of the bounds on the
parts suffices.

\paragraph{Covers 62 and 64: two uses of a six-vertex path.}
In cover 62 all but two of the 176 supports are settled directly.
In each exception we can omit any one of the following four types
and obtain an assignment:
\[
 U(1,4,5,7,9),\quad U(2,3,5,8,9),\quad
 D(0,1,2,3),\quad D(0,1,3,4).
\]
We claim that the four types cannot all occur. For suppose that
$u,v,x,y$ represent them in order. Since $u,v$ share marker 9, they are nonadjacent. For the remaining five pairs, each condition below forces
the induced path displayed next to it.
\[
\begin{array}{l|l@{\qquad}l|l}
ux\notin E(H)&2,x,3,5,u,9 &vy\notin E(H)&4,y,1,5,v,9\\
vx\in E(H)&4,6,10,5,v,x &uy\in E(H)&2,6,10,5,u,y\\
xy\in E(H)&5,10,6,2,x,y &\text{none of these}&7,u,x,0,y,v
\end{array}
\]
This accounts for all $2^5$ choices.

In cover 64, 533 of the 608 supports are settled directly.
Put $A=D(0,1)$ and $B=D(2,3,4)$. If $x\in A$ and $y\in B$ are
nonadjacent, then $0,x,1,7,2,y$ is an induced $P_6$. Thus $A$ is
complete to $B$. Both miss the marked edge $5$--$9$, so by (A)
their union is three-colourable. Either $B$ is empty or $A$ is
bipartite. These are the two assignments in each remaining support.

\paragraph{The fifth row: two tests on lists.}
Covers $10,22,25,26$ use the single-marker test. The others use
the threshold events described above:
\[
\begin{array}{c|rrr}
\text{cover}&13&16&23\\ \hline
\text{maximal cliques of events}&331&84&1090\\
\text{assignments}&6&67&22
\end{array}
\]

\paragraph{The sixth row: three colours on a neighbourhood.}
Here we use a different division of the colours. In each of the
following frames there are three vertices $x,y,p$ in the neighbourhood
of $z$ with just one edge $xy$, and three markers seeing respectively
just $x,y,p$ on this triple. The triple in the table is unordered.
\[
\begin{array}{c|ccccc}
\text{cover}&17&21&67&68&76\\ \hline
z&0&0&7&7&8\\
\text{triple}&3,4,5&1,2,4&1,4,0&1,4,2&1,4,5
\end{array}
\]
Put $Q=N(z)\setminus I$. The set $Q\cup(I\setminus N(z))$ is
triangle-free: $Q$ is contained in a neighbourhood and no triangle
contains a marker. It contains the three marked edges, since each
of their markers misses $z$. We claim that it
is 3-colourable. Otherwise it contains the Gr\"otzsch graph $W$.
Each marked edge must meet or have a neighbour in $W$, by (A).
Hence all six ends are in the component of $W$. In the description
of this component by independent sets on the Clebsch graph, the path
consisting of $xy$ with its two markers must occupy four distinct
positions, since an induced $P_4$ has no nonadjacent twins. They miss
both positions of the third marked edge. But in the Clebsch graph
the antineighbourhood of an edge has maximum degree one. This last
check on 40 edges is also made in directory 11. This proves the claim.

Use such a colouring on $Q$. On the remaining ordinary types use
lists from four further colours. The verifier checks disjointness and
sizes as before, and that the union of lists visible to each marker
type has size at most three, or at most one if it can see $Q$. In the
latter case a marker meeting $Q$ misses $z$, so its own colour was
absent from its neighbours in $Q$. This leaves at most three colours
on its entire neighbourhood, as required.

\paragraph{Cover 18: the last orbit of $F_2$.}
Exclude copies in $U$ of $F_5,F_8,F_{11},F_{24},F_{33}$. For $F_2$
and $F_{25}$ use only the covers $10$--$16$ and $77$, respectively.
This removes eight types and eleven possible edges. When a vertex of
$U$ misses all fixed markers, we also test for a marker witnessing
its membership in $U$ in the presence of a second, nonadjacent
ordinary vertex, trying both incidences to the latter when permitted.

There are 278 maximal supports of threshold events. The following
seven additional exclusions reduce the list problem to 307 assignments.
Here the numbers are \emph{type indices}, starting at zero, with
$U$-types first, then markers, then $D$-types, and traces in increasing
code order within each group. A repeated index requires an edge.
For example, the first two rows require an edge in $D(3)$, type 52.
\[
\begin{array}{l|l}
\text{indices of representatives}&
  \text{outcome on trying all adjacencies}\\ \hline
(52,52,32,40)&\text{no realisation}\\
(52,52,25,41)&\text{no realisation}\\
(19,25,41),\ (25,34,41)&F_{24}\\
(11,32,41)&F_{25}\text{ with cover }77\\
(11,25,32,40),\ (11,25,40,41)&F_{33}
\end{array}
\]

\paragraph{The complement of a seven-cycle.}
This is $F_6$. None of its stable sets meets every triangle, as is
checked on its 128 subsets. Thus $\anti{F_6}$ is stable by
\ref{bdy:outside}. We treat its three cover orbits in turn.

\emph{Cover 29.} Of 3789 supports all but 14 are settled directly;
in the others split on the presence of $U(1,2,5,6,7,9)$.

\emph{Cover 28.} Of 86 supports, 44 are settled directly.
In each remaining support consider $K(1,4)$ and $K(2,5)$. Both are
triangle-free and miss the marked edge $0$--$7$.
If either contains an induced five-cycle, adjoin the cycle to the
frame, allowing every possible trace on it. This gives
$2\cdot42$ assignments. Otherwise both classes are bipartite.
Separate the isolates from the other vertices for the traces
\[
 \{0\},\quad\{1,2\},\quad\{1,4\},\quad\{3,4\},\quad
 \{2,5\},\quad\{5,6\}.
\]
The remaining parts are all bipartite, by the assumption for
$\{1,4\},\{2,5\}$ and the internal tests for the others.
We obtain 48 assignments by splitting, where necessary, according
as $U(0,3,6)$, $U(0,1,6,9)$ and $U(1,2,5,6,7,9)$ occur or not.

\emph{Cover 43.} Write $\mathcal A$ for the four fixed marker traces
and $\mathcal B$ for the three other pairs that can be marker traces:
\[
 \mathcal A=\{\{1,2\},\{0,3\},\{1,4\},\{5,6\}\},\qquad
 \mathcal B=\{\{3,4\},\{2,5\},\{0,6\}\}.
\]
Apart from these, only $\emptyset$ and $\{1\}$ are possible.
For each trace in $\mathcal A\cup\mathcal B$ and for $\{1\}$,
separate the isolated vertices of the corresponding ordinary
class. In both cases that follow, we use the extra markers in
the tests, but always refer to the original frame of cover 43
when splitting on a type.

Suppose at least two traces in $\mathcal B$ occur. By an automorphism we
may take the six specified traces to be
$\mathcal A\cup\{\{3,4\},\{2,5\}\}$. Adjoin the two extra markers;
for each new vertex try both choices of adjacency to each of
them. There are 162 supports. Splitting
ten of them on $U(0,3,4,7,10)$ gives 172 assignments.

Otherwise at most one trace in $\mathcal B$ occurs. Together with
the presence or absence of $\{1\}$ this gives $(1+3)\cdot2=8$
choices. Adjoin a marker for each further nonempty trace chosen.
For each ordinary trace in $\mathcal A$ and for $\{1\}$, no vertex
outside its class can distinguish the ends of an internal edge;
thus these classes are stable. Of 784 supports, 756 are settled
directly. The others are split as needed on the following types,
in order:
\[
 U(1,2,4,8,10),\quad U(0,3,4,7,10),\quad
 U(0,2,3,9,10),\quad U(4,5,6,7,8).
\]
Their indices are $40,39,41,25$, respectively. This gives 876
assignments in all. We have now excluded 85 of the 95 labelled
covers, without assuming that there is no wheel elsewhere in $U$.

\subsection{The wheel}

The ten remaining covers are those of $F_1$, the wheel with rim
$0,2,4,1,3,0$ and hub 5. They fall into two orbits. The representatives
differ only at marker 6:
\[
\begin{array}{c|cccc}
\text{cover}&6&7&8&9\\ \hline
0&\{0\}&\{1,2\}&\{3,4\}&\{5\}\\
3&\{0,1\}&\{1,2\}&\{3,4\}&\{5\}
\end{array}
\]
The entries give the neighbours of each marker on the wheel.
A pair of nonconsecutive rim vertices is a \emph{diagonal}. A marker
seeing both ends of a diagonal sees no other vertex of the wheel,
since its neighbourhood is stable.

\paragraph{Which trace classes can contain an edge?}
Here are the traces left by the internal edge test, grouped by
the number of colours allowed for the class. The entries are traces
on the whole frame; in particular none of the vertices in these
classes sees a fixed marker.
\[
\begin{array}{c|l|l}
\text{cover}&\text{at most two colours}&\text{at most three colours}\\ \hline
0&\emptyset,\{0\},\{1,2\},\{3,4\}&\{2,3\},\{5\}\\
3&\emptyset,\{0,1\},\{1,2\},\{2,3\},\{0,4\},\{3,4\},\{5\}&\{1\}
\end{array}
\]
For the empty trace use \ref{bdy:outside}. For the other bounds of
two the internal test excludes an induced five-cycle. The classes in
the last column miss the marked edge $0$--$6$, so (A) applies.

We claim that only $K(2,3)$ and $K(5)$ need be considered in cover 0,
and only $K(5)$ in cover 3. Suppose another class contains an edge.
A nontrivial component of the class cannot be a module of $H$.
Some vertex $w$ outside the class is therefore mixed on that component;
following a path in it gives an edge $xy$ with $w$ adjacent to $x$
and not $y$.

Testing all types for $w$, including markers, leaves only ordinary
vertices with the trace of a frame vertex $a$, where $a=5$ in
cover 0 and $a\in\{1,5\}$ in cover 3. In every surviving case $a$
misses both $x,y$. The vertices $a,w$ are nonadjacent. There must be
a vertex $b$ adjacent to $a$ and not $w$, for otherwise
$N_H(a)\subseteq N_H(w)$. The inclusion would persist in $G$,
and in a seven-colouring of $G-a$ we could give $a$ the colour of
$w$. Since $a,w$ agree on the frame, $b$ is outside it. Also
$b\notin\{x,y\}$.

Test every type of $b$ and all four choices for its adjacencies to
$x,y$. In the remaining cases $a=5$, $w$ has the trace of the hub,
namely $\{0,1,2,3,4,9\}$, and $b$ is ordinary and sees both $x,y$.
Adjoin $x,y,w,b$ to the frame, try all traces on these four vertices
and separate isolates as before. The following assignments settle
all cases, proving the claim.
\[
\begin{array}{c|c|c|r}
\text{cover}&\text{trace of }x,y&\text{trace of }b&\text{assignments}\\ \hline
0&\emptyset&\{5\}&16\\
0&\emptyset&\{2,3,5\}&18\\
3&\{1\}&\{2,3,5\}&156\\
3&\{1\}&\{0,4,5\}&156\\
3&\{2,3\}&\{1,5\}&27\\
3&\{0,4\}&\{1,5\}&27
\end{array}
\]

\paragraph{Cover 0, with $K(2,3)$ not bipartite.}
Fix an induced $C_5$ in $K(2,3)$. Separate the isolates for traces
$\{2,3\},\{5\}$, and divide the rest of $K(2,3)$ into the union of its
bipartite components and the union of the others, with bounds two and
three.

If a marker $m$ sees a nonbipartite component $C$ of $K(2,3)$, we
claim that $N(m)\subseteq K(2,3)$. Take an edge $xy$ of $C$ with
$m$ adjacent to $x$, hence not to $y$. Testing $m$ with this edge
leaves only the empty marker trace. Suppose $u\in N(m)\setminus K(2,3)$.
Then $u$ misses $x$. Require that the type of $u$ can occur with the
fixed cycle, trying all 32 traces; separately test $x,y,m,u$ with
both choices for $uy$. The only possibility is that $u$ has the trace of the hub,
$\{0,1,2,3,4,9\}$, and $uy$ is an edge.
On an induced three-vertex path in $K(2,3)$, the eight choices for the
neighbours of such a vertex leave only the empty set, the middle vertex
or the two ends. Since $u$ sees just one end of $xy$, it sees just one
end of every edge of $C$: consecutive edges give induced three-vertex
paths since $C$ is triangle-free. This gives a bipartition of $C$,
a contradiction.

Testing vertices and pairs with the fixed cycle leaves a single
assignment on 51 ordinary positions. Its lists on $K(2,3)$ together
use just three colours. For markers missing the nonbipartite part the
single-marker test suffices; for the others the claim suffices.

\paragraph{Cover 0, with $K(2,3)$ bipartite and $K(5)$ not bipartite.}
Put $K=K(5)$. If a marker $m$ sees a nonbipartite component $C$
of $K$, there is an induced path $m,a,b,c$ with $a,b,c\in C$.
Otherwise $m$ has a short contact with $C$ and $C\setminus N(m)$ is
stable, impossible since $N(m)$ is stable. If $z\in K\setminus C$
is a neighbour of $m$, every neighbour $p$ of $z$ sees $C$. Indeed,
if not, $p$ is different from $m$ and nonadjacent to it (no triangle
contains a marker), and
$p,z,m,a,b,c$ is an induced $P_6$. In particular $z$ is isolated in $K$.

Let $Y$ consist of all the nonbipartite components of $K$, together
with the isolates sharing a marker with one of these components.
Every vertex outside $K$ seeing $Y$ therefore sees a nonbipartite
component, and every marker seeing $Y$ misses $K\setminus Y$. Testing
a marker at one end of an edge in $K$ gives only the empty trace on
the wheel. Thus $Y$ and all markers seeing it miss the edge $7$--$1$.
Colour them together with three colours by (A), and retain only the
colours on $Y$. Every marker sees at most two of these colours on $Y$.

We are left with $K\setminus Y$, which is bipartite and
anticomplete to $Y$. Consider a marker $m$ seeing $Y$. We have
already allowed two colours for its neighbours in $Y$, and it has
none in $K\setminus Y$. Thus we can afford one colour for all
its neighbours outside $K$.

Separate the isolates in $K\setminus Y$ and in $K(2,3)$, and
fix an induced $C_5$ in $K$ for the tests on types and edges.
There is a point to bear in mind when testing a vertex $v$ outside
$K$ with a neighbour in $Y$. We know that $v$ sees a nonbipartite
component of $K$, but it need not be the one containing the cycle
we fixed. If $v$ is mixed on this component it distinguishes the
ends of some edge in it; otherwise it is complete to the component
and hence to a five-cycle in it. We test for these two possibilities
separately, using a fresh edge or cycle.

In the single-marker test for $m$ we require a possible neighbour
in a nontrivial component of $K$, and apply the bound of one colour
outside $K$ just obtained. For a marker missing $Y$ we use the
usual bound of three on its whole neighbourhood. Of the original
103 supports, 76 remain after restricting to the types passing the
tests and keeping only maximal supports. Each has an assignment.

\paragraph{Cover 0, with both classes bipartite.}
Here we use the graphs already excluded from $U$. Adjoin two
vertices of $U$ to the wheel, specifying whether or not they are
adjacent. In 74 cases the resulting graph contains an induced
$F_2,F_3,F_5,F_6,F_7$ or $F_8$, so we may exclude that choice.
Separate the isolates in both classes. We obtain 114 supports,
and for 110 of them one assignment each suffices. For each of
the remaining four we distinguish two cases according as a type,
either $U(3,4,5,6,7)$ or $U(0,3,4,7,9)$, is present or absent.
This gives 118 assignments in all and finishes cover 0.

\paragraph{Cover 3, with three diagonals.}
The frame supplies $\{0,1\},\{1,2\},\{3,4\}$. Suppose first
that neither $\{2,3\}$ nor $\{0,4\}$ occurs as a marker trace.
The only class that may still contain an edge is $K(5)$. It lies
in $D$: the type test with a neighbouring marker rules out $U(5)$.
Separate its isolates and allow two colours for the remainder.

There are 71 exclusions using two vertices of $U$ and the earlier
exclusion of $F_2,F_5,F_6,F_8$. Delete the two absent marker traces.
Form maximal supports on the original types, delete $U$-types without
a possible marker in the support, and allow the nonisolated part of
$K(5)$ in every support. There are 688 inclusion-maximal results.
For each compatible triple of distinct original types (where $D(5)$
now means just the isolates) try all eight edge sets, subject to the
edge exclusions. We obtain 2094 forbidden triples, and 3908 rules of
the form: if one type is present there is no edge between two others.
Indeed, one representative of the first type and the two ends of any
such edge suffice for this test.

At each node maintain the types required to occur, initially the frame
types. Delete types and edges excluded by these requirements and then
$U$-types with no remaining possible marker. Stop if a required type
has been lost. Otherwise either supply lists, using the single-marker
test, or split on whether one type is present. The certificate gives
5730 splits, 34 contradictions and 6081 assignment checks, allowing
reuse of a subproblem only with its requirements checked.

\paragraph{Cover 3, with at least four diagonals.}
The reflection of the rim fixing vertex 1 interchanges the two
missing diagonals and preserves the three already specified as a set.
We may therefore adjoin a marker 10 with trace $\{2,3\}$. Let
\[
 Z=\{d\in D:\{1,2,3\}\subseteq N(d)\}.
\]
It is stable since 1 is adjacent to 3. Also $D\setminus Z$ is
bipartite: add the vertices of a triangle or induced five-cycle in
cyclic order, trying every trace missing the markers and at least one
of $1,2,3$. Neither cycle is possible. Thus $\chi(D)\leq3$.

\emph{Exactly four diagonals.} There are 31 possible $U$-types,
all stable. Six pairs are incompatible: each requires an edge giving
a copy of $F_6$ in $U$. Of the 82 maximal supports on $U$, 46 admit
four colours on $U$, leaving three for $D$. Another 34 admit five
colours on $U\cup Z$, leaving two for $D\setminus Z$.

The two remaining supports have much the same description.
For the first consider the four $U$-types with traces
\[
 \{2,3,4,6\},\qquad \{0,3,4,7\},\qquad
 \{0,1,4,10\},\qquad \{0,1,2,8\}.
\]
For the second, add marker 9 to each of these traces. In order of
increasing trace code, numbering the 31 types from zero, these tuples
have indices $(4,7,23,11)$ and $(19,20,30,21)$ respectively.
In either case, if one of the four types is absent, five colours
suffice on $U\cup Z$. Otherwise adjoin representatives of the four
types as positions $11,12,13,14$ in the order displayed. Trying the
$2^6=64$ edge sets for each tuple leaves eight frames in all.

Enlarge $Z$ to $P$ by adding the vertices of $D$ which see all
four representatives and have trace on the wheel either $\{2,3,5\}$
or $\{1,2,5\}$. Equivalently, writing $J'=\{11,12,13,14\}$, the
two extra traces on the enlarged frame are
\[
 J'\cup\{2,3,5\},\qquad J'\cup\{1,2,5\}.
\]
Their codes in the verifier are $30764$ and $30758$: the common
contribution from $J'$ is $2^{11}+2^{12}+2^{13}+2^{14}=30720$.

We claim that $D\setminus P$ is stable. Testing an edge in this
set forces its ends to have the same trace. Test a third vertex
adjacent to just one end, trying all $U$-types and all $D$-types of
different trace. None is possible. Every nontrivial component of
$D\setminus P$ would therefore have constant trace, and no outside
vertex could distinguish the ends of any of its edges: markers
miss $D$, and all $D$-vertices of the same trace are themselves
in $D\setminus P$. By connectivity the component would be a
proper nontrivial module of $H$. This proves the claim. In all
eight frames six colours suffice on $U\cup P$, so we can use
colour 7 on $D\setminus P$.

\emph{All five diagonals.} Adjoin marker 11 with trace $\{0,4\}$.
There are 23 possible $U$-types, all stable. For a diagonal $\ell$
let $m_\ell$ be its specified marker, and put $R=\{0,1,2,3,4\}$.
Distinguish two types $A(\ell),B(\ell)$ by their respective traces
\[
 (R\setminus\ell)\cup\{m_\ell\},\qquad
 (R\setminus\ell)\cup\{m_\ell,9\}.
\]
Call $\ell$ active if either type occurs. For distinct intersecting
diagonals $\ell,\ell'$ we cannot have both $A(\ell)$ and $B(\ell')$.
By symmetry take $\ell=\{0,1\}$ and $\ell'=\{1,2\}$. Representatives
$12,13$ of the two types must be adjacent by the tests, but then
$0,2,13,4,3,5,12$ induce $F_6$.

Suppose at most two diagonals are active. We can colour $U$ with
four colours, using eleven assignments in all. One deals with the
case when no diagonal is active. Otherwise the type with trace
$\{5,6,7,8,10,11\}$ is absent, since it is incompatible with each
of the ten special types. Choose a pair of diagonals containing
all the active ones. For each of the $\binom{5}{2}$ choices a
single assignment allows all four special types on the pair.
We use three further colours on $D$.

Finally suppose at least three diagonals are active. Two of them
meet, since the rim has only five vertices. By the exclusion above
we have an $A$-type on each of the two, or a $B$-type on each.
By symmetry take the diagonals to be $\{0,1\}$ and $\{1,2\}$.
In either case, on adjoining one representative of each type,
only the choice making them nonadjacent passes the tests.

We shall now use six colours on $U$, so that in $D$ we have only
one new colour to spend. Let $Z'$ consist of the vertices of $D$
complete to the rim. We claim that we can give all of $Z'$ the
colour of the hub, whatever six-colouring of $U$ we use. Indeed,
$Z'$ is stable, since an edge in it and a rim edge would give a
$K_4$. Also, on testing an edge between $Z'$ and $U$, we find
that its end in $U$ is always adjacent to the hub and so cannot
have its colour. As for $D\setminus Z'$, the same test with an
edge and a third vertex as for $D\setminus P$ shows that it is
stable. This is where we use colour 7.

It remains to choose the six-colouring of $U$ so that no marker
sees more than three colours. Subject to the exclusions between
$A$- and $B$-types, there are twelve maximal sets of special types
with at least three active diagonals. For each of the twelve,
taking the remaining possible types as well, we have such a
six-colouring.

In each case four colours are now available for each module, and
we may put the modules back independently. This finishes the last
row of the table and proves \ref{bdy:main}. \hfill$\Box$

Run \texttt{python3 audit.py} in \texttt{modules/boundary\_bound}
to reproduce the calculation. The directory \texttt{checks/boundary}
contains a second implementation of the local tests.

\section{When six colours are needed on the interior}\label{sec:six}

\begin{proposition}\label{six:main}
If $U$ contains an edge, then $\chi(D)\leq 5$.
\end{proposition}

Let $uv$ be an edge in $U$ and choose a marker $i$ adjacent to $u$.
We can colour $N_D(u)$ with three colours by \ref{ind:edge}, and
$D\setminus N_D(u)$ with three more by (A) applied to $iu$.
We have to show that equality in this bound of six is impossible.
The proof divides according as there is a good pair of markers or not.
With a good pair, we choose a common neighbour so as to colour the
two private sides and the vertices behind them together. Without a
good pair, we can arrange the boundary in rows and columns; it will
suffice to treat arrays with two or three rows. We shall use
\ref{six:two} and \ref{six:grid} again when $\chi(D)=5$, so we
specify where the assumption $\chi(D)=6$ is needed.

\subsection{A common five-cycle and the local tests}

What does equality force on the neighbours of several boundary
vertices at once? Call a marker \emph{private} to a member of $T$
if it is adjacent to that member and to no other member of $T$.

\begin{lemma}\label{six:meet}
Suppose $\chi(D)=6$ and $T$ is a nonempty stable subset of $U$
such that each member has a private marker.
Then there is an induced five-cycle in $D$ complete to $T$.
\end{lemma}
\begin{proof}
Put $F=\bigcap_{t\in T}N_D(t)$. We want to use three colours on
$D\setminus F$, for then $F$ itself will need at least three. Each
vertex of $D\setminus F$ misses some member of $T$, but to apply
(A) we would like to choose the same member for a whole component.

First observe that every induced path between distinct members of
$T$ with interior in $D$ has length two. The ends are nonadjacent,
and we can extend the path at both ends by their private markers.
(Neither marker sees any vertex of $D$.) A path of length at least
three would therefore give an induced $P_6$.

Now let $K$ be any nonempty connected subset of $D$. We claim that
there is a vertex $v\in K$ with $N_T(v)=N_T(K)$. Choose $v$ with
$|N_T(v)|$ maximum, and suppose that $t\in N_T(K)\setminus N_T(v)$.
Take a shortest path $P$ in $K$ from $v$ to $N_K(t)$, ending at
$y$ say. Thus $y$ alone on $P$ sees $t$. Since $y$ sees $t$
and $v$ does not, our choice of $v$ implies that some $s\in N_T(v)$
misses $y$. Let $x$ be the last neighbour of $s$ as we go along $P$
from $v$ to $y$. The subpath from $x$ to $y$ has at least one edge,
and adding $s$ at one end and $t$ at the other gives an induced path
of length at least three, a contradiction. This proves the claim.

Apply the claim to a component $K$ of $D\setminus F$. Since $v\notin F$,
some $t\in T$ misses $v$, and hence misses all of $K$. If $i$ is its
private marker, then $K\subseteq\anti{it}$. Thus by (A) we can use
the same three colours on all the components, as desired.

It follows that $\chi(F)\geq3$, since $\chi(D)=6$. Take a shortest
odd cycle in $F$. It has no chord, and it is not a triangle since
any member of $T$ would complete it to a $K_4$. Its length is
therefore five, since a longer odd cycle without a chord contains
a $P_6$.
\end{proof}

\emph{Local tests.}
Two applications of \ref{six:meet}, even to disjoint sets, may
give cycles with a common vertex. We explain why we may nevertheless
give this vertex a separate name on each cycle. File names in this
section are relative to \file{modules}.

Unless we say otherwise, we check admissibility and require that
the antineighbourhood of each triangle, and of each edge at a
designated marker, be three-colourable. These conditions hold in
$H$ by its choice and (A), and pass to induced subgraphs. They
also hold if we replace a vertex by independent
copies with the same open neighbourhood. Indeed, neither $K_4$ nor
$P_6$ can contain two such copies. If one copy belongs to an edge
or triangle being tested, the others see another vertex of that
edge or triangle. Thus the only change possible in an
antineighbourhood is the duplication of some of its vertices, and
we give each copy the colour of the original. We make no appeal to
extremality after taking copies.

\emph{Colouring a type.}
Fix an induced subgraph as base. We take the neighbourhood of a
vertex in the base as its type, whether or not the vertex belongs
to the base. We test the type by adding a vertex with just these
neighbours in the base.
For two surviving types, not necessarily different, try both choices
for the edge between the new vertices. If adjacency fails, there
can be no edge between vertices of these types. Otherwise distinct
types must receive disjoint lists in a list certificate.

The following bounds on the number of colours needed for a whole
type hold regardless of its multiplicity.
\begin{itemize}
\item One colour suffices if two vertices of the type cannot be
adjacent. In particular this holds if the type sees both ends of an
edge, by the exclusion of $K_4$.
\item Six colours suffice in $D$, four in any neighbourhood, and
three in $N_D(u)$ if $u$ is incident with an edge of $H[U]$,
by \ref{ind:edge}.
\item Suppose the type lies in the antineighbourhood of a triangle
or a marked edge and is complete to an $r$-clique there. In a
three-colouring of this antineighbourhood the $r$ distinct colours
on the clique are forbidden on the entire type, leaving at most
$3-r$ colours.
\end{itemize}
In the programs a set $L$ of positions is encoded by the mask
$\sum_{i\in L}2^i$, numbering the positions from zero. Thus, for
example, the mask of the diagonal $\{0,2\}$ of a pentagon is $1+4=5$.

\subsection{Two colours on the private vertices}

Fix a good pair $i,j$ and put
\[
 A=S_i\setminus S_j,\qquad B=S_j\setminus S_i,\qquad
 Z=S_i\cap S_j,\qquad V_0=S_i\cup S_j.
\]
As in \ref{mark:good}, put $X=(U\cup D)\setminus V_0$ and, for
$z\in Z$, put $R_z=X\setminus N_X(z)$. Let $q$ count the groups in
$A\cup B$. Thus we count one group for each block of the graph of
missing cross-edges, one for the isolated vertices in $A$ if there
are any, and similarly for $B$. We have $q\geq2$ since $i,j$ form
a good pair. From any two groups we can choose adjacent vertices
on opposite shores.

Recall from \ref{mark:good} that a component of $R_z$ with an edge
sees at most one group. Every private vertex seeing the component
is complete to it, and the component is complete to any block it
sees. We shall use the fact that we can vary $z$, and hence $R_z$,
while keeping $V_0$ fixed. For the next lemma we do not need
$\chi(D)=6$.

\begin{lemma}\label{six:two}
If $q=2$, we can choose $z\in Z$ and three-colour $R_z\cup V_0$
so that each group is monochromatic, the two groups have different
colours, and all of $Z$ has the colour of one of them.
\end{lemma}
\begin{proof}
\emph{What can prevent the colouring?}
Give the groups colours 1 and 2. Fix $z\in Z$ and give all of $Z$
one of these colours. A singleton component of $R_z$ may receive 3.
A component $K$ with an edge is bipartite by \ref{mark:good}. It has
two colours available if it sees neither group or if the group it
sees has the colour of $Z$. Otherwise, if all vertices of $K$ with
neighbours in $Z$ lie on one side of its bipartition, give that side
3 and the other the colour of $Z$.

If this last rule fails, $K$ has an edge both of whose ends have
neighbours in $Z$. Indeed, take $t\in Z$ seeing $K$. A private vertex
$p$ of the other group and its marker $\ell$ give the prefix
$p$--$\ell$--$t$ for a short contact with $K$. Thus
$K\setminus N_K(t)$ is stable. If the set of vertices in $K$ with
neighbours in $Z$ were also stable, this set and its complement in
$K$ would give the bipartition of $K$.

If both choices for the colour of $Z$ fail, we obtain an ordered
pair $O=(xy,uv)$ of such edges, one for each group. They are
anticomplete, being in different components. Fix opposite shores for
the representatives of the groups, once for all choices of $O$.
Choose $a\in A$ complete to $xy$ and $b\in B$ complete to $uv$;
this is possible by the group rule. Let $S(O)$ consist of the
members of $Z$ with a neighbour on either edge. Call a member
\emph{strong} if it has a neighbour on each. Note that $z\notin S(O)$.

\emph{One obstruction.}
Every $S(O)$ has a strong member. To see this, suppose $s\in Z$
sees $x$ but misses $y$. Then $s$ sees both $u$ and $v$, since if
it missed, say, $v$, the path $v$--$b$--$j$--$s$--$x$--$y$ would be
induced. The same holds with the edges interchanged. In the absence
of a strong member there must therefore be vertices $s,t\in Z$
with respective traces $\{x,y\}$ and $\{u,v\}$ on $O$, since all
four ends have neighbours in $Z$. But then
$a$--$x$--$s$--$j$--$t$--$v$ is an induced $P_6$.

In the order $x,y,u,v$, the routine \texttt{one} in
\file{D6_good_pair/validate.cpp} gives the same check. Starting
with $i$--$a$--$b$--$j$, the two edges and $z$, it tries all
sixteen traces of a further member of $Z$. Each member of $Z$
sees $i,j$ and misses $a,b$, and $Z$ is stable. The surviving masks
are $0,3,7,11,12,13,14,15$; masks 3 and 12 cannot coexist.

\emph{Two obstructions.}
Suppose $s\in S(O)\setminus S(O')$ and $t\in S(O')\setminus S(O)$.
We claim that neither $s$ nor $t$ is strong for its own pair. Here
is the enumeration in routine \texttt{two}. As in \texttt{one},
only $K_4$ and induced $P_6$ are forbidden. Retain the two markers
and both pairs of representatives. The representatives on one shore
are complete to those on the other. Each edge is complete to its own
representative, misses the opposite group, and is complete or
anticomplete to the other representative of its group. Try these
four binary choices and all $2^{16}$ adjacency matrices between
$O$ and $O'$. By interchanging ends of each edge, each nonempty
trace on its own pair is represented by one of the masks $3,7,12,13,15$.
Of the 25 ordered choices only $(3,3),(12,12)$ survive, each with
ten assignments. Thus each of $s,t$ sees the ends of just one edge,
proving the claim.

\emph{Choosing $z$.}
Now let $z$ vary over $Z$. If no pair $O$ arises, any $z$ works.
Otherwise choose $O$ with $S(O)$ minimal under inclusion and take
a strong member $s$ of $S(O)$. If $s\notin S(O')$ for some other
pair, minimality gives a $t\in S(O')\setminus S(O)$, contrary to the
claim. Thus $s$ belongs to every $S(O')$. Taking $z=s$ now works,
since a pair arising from this choice would have to miss $s$.
\end{proof}
\subsection{The good pair with six colours on the interior}

Suppose now that $\chi(D)=6$. For every $z\in Z$ we have
$\chi(N_D(z))=4$: the rest of $D$ is contained in the bipartite
graph $R_z$, and $N_D(z)$ is triangle-free. This has two consequences.

First, $z$ has no neighbour in $U$, by \ref{ind:edge}. Hence
\[
 N_X(z)=N_D(z),\qquad U\setminus V_0\subseteq R_z .
\]
It suffices to find a $z$ for which $R_z\cup V_0$ is three-colourable.
The four remaining colours suffice for $N_D(z)$ and, independently,
for every module. This disposes of $q=2$ by \ref{six:two}.

Secondly, by \ref{basic:cleb}, $N_D(z)$ contains an induced
Gr\"otzsch graph $W$. We describe once how to test this necessary
condition for the next two proofs.

\emph{The $W$-test.}
We know that $z$ sees a copy of $W$, but we do not know which
vertices of this copy are adjacent to the private vertices.
Fix a base containing $i,j,z$ and some private vertices, each
with a private neighbour on the opposite shore. Let us write the
adjacencies in question as a matrix, with one row for each of
these private vertices and one column for each vertex of $W$.
There are two ways of getting information about the same entry.
\begin{itemize}
\item For a column, corresponding to $w\in W$ say, take all the
possible types of $w$ on the base. Here $w$ sees $z$ and misses
$i,j$. If $w,w'$ are adjacent in $W$, their types must allow an
edge, and if not, they must allow a nonedge.
\item A row gives the trace of a private vertex on $W$. This trace
is three-colourable by \ref{ind:edge}, since the private vertex
has a neighbour on the other shore. To find which rows we can use
together, take $i,j,z$, a copy of $W$ complete to $z$ and missing
$i,j$, and two private vertices. Try all pairs of three-colourable
traces, subject to the local tests. Each row has to occur in
at least one such pair for adjacent private vertices (here we use
again the choice of the base). This leaves 271 rows. The numbers
of ordered pairs of these rows are $26\,881$ if the two vertices
are on the same shore, $5\,421$ if they are on opposite shores
and nonadjacent, and $4\,580$ if they are adjacent.
\end{itemize}
For instance, on choosing a row for $p$ which contains $w$, we
can strike out every type of $w$ missing $p$, and conversely.
In general we delete a choice on one list whenever we cannot
match it on some other list, and branch on all the choices left
on a list if there is more than one. By symmetry we need only
consider the first row up to rotations and reversals of the
pentagon defining $W$ (permuting the five copy vertices accordingly).
An actual copy of $W$ supplies consistent choices on all the lists,
so we can reject the base if every branch fails. Note that when
we have two centres in $Z$ we do this separately for each of them;
there is no reason to expect the same $W$ to do for both.

\emph{The trace of a different group.}
Let $a_k,b_k$ be on opposite shores of a block, and choose an
induced five-cycle $Q_k$ in $D$ complete to both, by \ref{six:meet}.
What can a private vertex $p$ in another group see on $Q_k$?
It sees one of $a_k,b_k$, say $a_k$, and so cannot see two
consecutive vertices of $Q_k$, since these with $a_k,p$ would
give a $K_4$. If it sees just one vertex, take four consecutive
vertices of $Q_k$ starting with this one, and prefix a marker of
$p$ and $p$ to obtain an induced $P_6$. Thus its trace is empty
or a diagonal, that is, a pair of nonconsecutive vertices.

\begin{lemma}\label{six:few}
If $\chi(D)=6$ and $i,j$ are a good pair, then $q\leq3$.
\end{lemma}
\begin{proof}
Suppose $q\geq4$. At most two groups are not blocks. Thus we can
take two blocks, and either a third block or an isolated vertex of
the missing-edge graph on each shore.
Choose $a_k\in A,b_k\in B$ in each of the first two blocks and take
$a_3,b_3$ from the third block or as the two isolated vertices.
Thus all cross-edges between different subscripts are present, and
$e=1$ or $0$ according as $a_3b_3$ is present or absent.

Choose $z\in Z$. We first consider the cycles belonging to the
first two blocks. In \file{D6_extra/many/verify.py} begin with the two markers,
the six private vertices, $z$ and $Q_1$. Try the empty trace or
any diagonal for the four private vertices not in the first block,
normalising the diagonal of $a_2$, if present, to $\{0,2\}$.
Try all 32 traces of $z$. After the local tests and the $W$-test,
both $a_2,b_2$ see precisely $\{0,2\}$. By symmetry we obtain the
same list for $Q_2$, with the first two blocks interchanged.
Combine the lists by trying the 32 possible neighbourhoods on
$Q_1$ of each successive vertex of $Q_2$, running the local tests at
each step. Take orbits by the two reflections preserving the fixed
diagonals, exchange of the first two blocks with their cycles, and
simultaneous exchange of shores. The program checks equality of the
expanded list with the labelled list.
\[
\begin{array}{c|rr|rr|rrrr}
 &\multicolumn{2}{c|}{Q_1}&\multicolumn{2}{c|}{Q_1,Q_2}
 &\multicolumn{4}{c}{\text{disposition of the orbits}}\\
 e&\text{initial}&W\text{-test}&\text{labelled}&\text{orbits}
 &\text{no }W&\chi(D)\leq5&\chi(N_D(z))\leq3&\text{left}\\ \hline
 0&27&22&2256&298&270&27&0&1\\
 1&47&30&272&21&0&17&4&0
\end{array}
\]
The two colouring columns use the type lists described above:
the base consists of the two cycles and the nine original vertices.
Try every type missing both markers, or just those also seeing $z$
for the second colouring column. The lists are in \texttt{palettes.json}.
Neither bound is possible here.

The one remaining orbit occurs when $e=0$, so that the third pair
also comes from a block. In a representative, the traces on $Q_1$ are
\[
\begin{array}{c|ccc}
 & a_2,b_2 & a_3,b_3 & z\\ \hline
 \text{positions} & \{0,2\} & \{0,3\} & \{0,1,3\}\\
 \text{mask} & 5 & 9 & 11
\end{array}
\]
Both members of a pair have the displayed trace. The same description
holds on $Q_2$ with the first two blocks interchanged. In particular,
in every image of this representative, $z$ sees just one end of the
second block's diagonal on $Q_1$ but both ends of the third block's
diagonal. Keep $Q_1$ and all six private vertices fixed, and repeat
the argument with $Q_3$ in place of $Q_2$. Now $z$ must see just one
end of the third block's diagonal on the very same $Q_1$, a contradiction.
\end{proof}

\begin{lemma}\label{six:three}
If $\chi(D)=6$ and $i,j$ are a good pair, then $q\ne3$.
\end{lemma}
\begin{proof}
Suppose $q=3$. At least one group is a block; call it $P$. Fix $a_1\in A\cap P$, $b_1\in B\cap P$,
and order the other two groups $A^*,B^*$ so that we may take
$a_0\in A\cap A^*$ and $b_0\in B\cap B^*$. We can vary $a_0,b_0$
while keeping their shores fixed. The cross-edges among these four
vertices are precisely $a_0b_0,a_0b_1,a_1b_0$.

Fix $z\in Z$. Every member $t$ of $Z$ is complete or anticomplete
to each component $K$ of $R_z$ containing an edge. Indeed, at least
two groups miss $K$; take adjacent representatives $a\in A,b\in B$
of them. A mixed contact would extend $b$--$a$--$i$--$t$ to a
$P_6$. For a group $h$ consider the following possibilities:
\begin{description}[leftmargin=2.2em,labelwidth=1.5em]
\item[$e_h$] an edge of $R_z$ complete to a member of $h$ and to
some $t\in Z$;
\item[$s_h$] a singleton component of $R_z$ seeing $Z$ and exactly
the two groups other than $h$.
\end{description}
We will show that no singleton sees all three groups, and that among
the six possibilities just listed only $e_P,s_P$ can occur. If
either is absent we shall be able to colour $Z$.

\emph{The possible contacts.}
The calculation is in \file{D6_good_pair/three_groups.py}.
Start with the four private representatives, $i,j,z$ and $Q_1$.
On $Q_1$ allow $a_0,b_0$ the empty trace or any diagonal, and
$z$ an arbitrary trace. By symmetry we may take the trace of $a_0$
to be $\{0,2\}$ if nonempty. Of the 27 descriptions left by the
local tests, 23 pass the $W$-test.

Suppose first that a singleton of $R_z$ sees all three groups.
We can arrange that it sees all four representatives. For it is
complete to each block, and in a group consisting of isolated
vertices we are free to choose a neighbour of the singleton.
Thus, for each of the 23 descriptions we need only try adjoining
one vertex missing $i,j,z$ and seeing the four representatives.
No such extension passes the $W$-test.

In both $e_h$ and $s_h$ we also have a vertex $t\in Z$ different
from $z$. Adjoining $t$ with all possible traces on $Q_1$ and
applying the $W$-test at $z$ and at $t$ gives 43 descriptions.
For each we add one vertex in the case of $s_h$, and two adjacent
vertices in the case of $e_h$. They see $t$ and miss $i,j,z$.
Their adjacencies to the four representatives are prescribed by
$s_h$ or $e_h$ (again choosing neighbours as representatives where
necessary). We try all their traces on $Q_1$ and repeat the
$W$-test at both centres. The table gives the number of the 43
descriptions for which this is possible.
\[
\begin{array}{c|rrr}
h&P&A^*&B^*\\ \hline
 e_h&20&0&0\\
 s_h&18&0&0
\end{array}
\]
Thus of the six possibilities only $e_P,s_P$ need concern us.

\emph{The colour of $Z$.}
Give the three groups different colours, and for convenience call
the colours $P,A^*,B^*$ after the groups. We can give all of $Z$
any one of the three, $h$ say, since $Z$ is stable and misses all
three groups. The two entries in the column headed $P$ make
opposite demands on $h$.

Indeed, take a component $K$ of $R_z$ containing an edge. We need
two colours for $K$, since it is bipartite. If $K$ misses $Z$ this
is easy, since $K$ sees at most one group, and likewise if it misses
all the groups. Suppose then that $K$ sees $Z$ and a group $g$.
Some member of $Z$ and some member of $g$ are both complete to $K$,
so any edge of $K$ witnesses $e_g$. By the first row of the table
$g=P$. Thus we have two colours left for $K$ if and only if $h=P$.

For a singleton we need only one colour. Since it cannot see all
three groups, it has no colour left precisely when it sees $Z$ and
just the two groups other than $h$. This is $s_h$, so by the second
row of the table it can happen only for $h=P$. Thus in the absence
of $s_P$ we take $h=P$, and in the absence of $e_P$ we take
$h=A^*$.

\emph{Choosing $z$.}
We may assume then that for every $z\in Z$ there is an edge $xy$
as in $e_P$ and a singleton $d$ as in $s_P$, both in $R_z$. Write
$O=(xy,d)$ and let $S(O)$ be the set of members of $Z$ seeing at
least one of $x,y,d$. This set is nonempty. The point of keeping
track of it is that none of its members can serve as $z$ for this
particular $O$, since $z$ misses $R_z$. It will suffice, therefore,
to find one member of $Z$ belonging to all the sets $S(O)$.

In fact the sets $S(O)$ are linearly ordered by inclusion, even
when we take the obstructions from different choices of $z$. For
suppose that $s\in S(O)\setminus S(O')$ and
$t\in S(O')\setminus S(O)$. By the path argument above, $s$ sees
both ends of $xy$ or neither. Code its neighbours in $O$ by $1$
if it sees just $x,y$, by $2$ if it sees just $d$, and by $3$ if
it sees all three. Use the same convention for $t$ on $O'$.
In \texttt{simultaneous.cpp} keep $i,j,s,t,a_1,b_1$ and take a
separate pair $a_0,b_0$ of neighbours for each singleton. Both edges
are complete to $a_1,b_1$ and miss all other private representatives;
the singletons miss $a_1,b_1$. Try the four bits for the contacts of
each singleton with the other pair of representatives, and the nine
bits between the two triples. Excluding $K_4$ and $P_6$ leaves one
description with codes $(1,1)$ and three with codes $(3,3)$.
All four fail the $W$-test with the six private representatives, at
each of $s,t$ (\texttt{three\_groups.py}). This proves the ordering.
Choose $z$ in a smallest $S(O)$. Then $z$ belongs to every $S(O)$,
whereas an obstruction for this choice of $z$ would give an $S(O)$
not containing $z$, a contradiction.
\end{proof}

Thus $\chi(D)=6$ rules out a good pair. To describe the boundary
when there is no good pair we shall need only $\chi(D)\geq5$.
\subsection{Rows and columns}

\begin{lemma}\label{six:grid}
Suppose $\chi(D)\geq5$ and there is no good pair. We can arrange
the vertices of $U$ in rows and columns so that two vertices are
adjacent if and only if they differ both in row and in column.
A cell may be empty or contain more than one vertex. Each $S_i$
is contained in a row.

If some vertex of $U$ distinguishes two vertices in the same row
but in different columns, their profiles are comparable by inclusion.
In particular, this is so if either column meets another row.
\end{lemma}
\begin{proof}
\emph{The rows.} Join two vertices of $U$ in an auxiliary graph
if they have a common marker, and take its components for rows.
Certainly each $S_i$ lies in one row. We claim that every row is
stable in $H$. If not, choose an edge of $H$ within a row with the
distance $d$ between its ends in the auxiliary graph as small as
possible. Since $S_i$ is stable for every $i$, we have $d\ne 1$.
If $d=2$, the two markers witnessing a shortest path would have its middle
vertex as a common neighbour and its ends as adjacent private
neighbours. They would form a good pair. Hence $d\geq3$.

Take a shortest such path in the auxiliary graph. Between each
two consecutive vertices insert a marker they have in common.
We claim that this gives, together with the edge we started with,
an induced cycle in $H$. Indeed, a repetition of a marker, or a
marker seeing a third vertex of the path, would give a shorter
path in the auxiliary graph. The markers themselves are stable,
and any further edge of $H$ between the original vertices would
contradict the minimality of $d$. But the cycle has length
$2d+1\geq7$, and so contains an induced $P_6$. Thus each row is stable.

There are two consequences of \ref{mark:private} which we shall need.
Three vertices in different rows cannot induce just one edge, since
any marker of one is private to it among the three. Also, if two
vertices of a row have incomparable profiles, no vertex in another
row distinguishes them. For otherwise take a marker from each
profile difference and any marker of the third vertex. Again there
are three private markers and just one edge, contrary to \ref{mark:private}.

\emph{The columns.}
Two nonadjacent vertices in different rows must go in the same
column if we are to have the desired adjacency rule. Thus let $J$
be the graph on $U$ whose edges are just these pairs, and take
its components for columns. We have to check that this does not put
two adjacent vertices of $H$ in the same column.

Let us work in $J$ for the moment. Every path of length two on
three rows makes a triangle with the edge joining its ends (for
otherwise there would be just one edge in $H$). A component meeting
at least three rows contains such a path, since otherwise every
walk alternates between two rows. Starting with the triangle, add
the other vertices of the component one at a time, each with a
neighbour already present. Suppose we add $v$ with neighbour $w$
and that so far every two vertices in different rows are adjacent
in $J$. Then every earlier vertex outside the rows of $v,w$ is
adjacent to $w$, and hence to $v$ by the observation about paths
of length two. There is at least one such vertex, $u$ say, in our
initial triangle. Applying the same observation to paths through
$u$ shows that $v$ also sees all earlier vertices in the row of $w$.

There remains the case of a component meeting just two rows.
If two vertices in opposite rows are nonadjacent in $J$, a shortest
path between them in $J$ begins with an induced $P_4$. Name its
vertices $a,a'$ in one row and $b,b'$ in the other, so that $a'b'$
is the only edge of $H$ on these four vertices. Now $b'$ distinguishes $a,a'$, and
$a'$ distinguishes $b,b'$. Hence each pair has comparable profiles,
and so has a common marker, say $i$ for $a,a'$ and $j$ for $b,b'$.
But then $a$--$i$--$a'$--$b'$--$j$--$b$ is an induced $P_6$ in $H$.

This proves the claim, and hence the adjacency rule. Finally, given
two vertices of a row in different columns, any vertex in either
column but in a different row distinguishes them.
\end{proof}

Suppose again that $\chi(D)=6$ and $U$ is not stable. Since there
is no good pair we may use the array of \ref{six:grid}. We first
show that \emph{every column meets at least two rows}. Suppose
a column meets only row $A$, and choose $a$ in this column and
$i\in P(a)$. Then $N_U(a)=U\setminus A$ and, since $S_i\subseteq A$,
we have $D\cup(U\setminus A)\subseteq E_i=H\setminus N_H[i]$.
By \ref{ind:active} there is a six-colouring of $E_i$ using at most
three colours on each $S_j\cap N_U(a)$. Restrict this colouring to
$D\cup(U\setminus A)$ and give colour 7 to $A$. Each $S_j$ lies
entirely in $A$ or entirely in $N_U(a)$, so we can restore every
module, a contradiction.

Choose two columns, and in each choose two vertices in different
rows. Denote the two pairs by $T_1,T_2$. By \ref{six:meet}, for
$k=1,2$ there is a five-cycle $Q_k$ in $D$ complete to $T_k$.
The chosen vertices in any one row have comparable profiles; hence
we may choose a single marker seeing them all in that row.

Each member of $T_2$ sees at least one member of $T_1$, and so its
trace on $Q_1$ is empty or a diagonal. Suppose the two traces are
nonempty and distinct. They have at most one vertex in common.
Delete their intersection from $Q_1$. What remains is connected,
sees both members of $T_2$, and contains no common neighbour of
the two, contrary to the path argument in \ref{six:meet}. Hence
the traces coincide whenever both are nonempty. The same holds with the indices
reversed.

\begin{lemma}\label{six:cell}
On $Q_1$ every other column has a uniform trace, empty or a diagonal.
No two vertices of a single cell are ends of an induced path of
length three in $G$.
\end{lemma}
\begin{proof}
Both checks below are in \file{D6_no_good_pair/verifier.cpp}.

\emph{Uniformity of a column.} We know that if both members of
$T_2$ see $Q_1$, they see the same diagonal. We want to exclude
the possibility that just one of them sees $Q_1$. For this it
is useful to keep $Q_2$ as well, and to ask the same question
with the subscripts interchanged.

In \texttt{pairs} take $T_1,T_2$, a marker for each row represented
and the two cycles. For each possible number of common rows, choose
which members of $T_2$ see $Q_1$ and which members of $T_1$ see
$Q_2$ (four choices in each case). By renumbering the cycles
independently, we may take every nonempty trace to be $\{0,2\}$.
For each successive vertex of $Q_2$ try all 32 masks on $Q_1$.
Here are the numbers left, where $0$ means that neither member
of the pair sees the other cycle, $1$ that both do, and
\emph{one-sided} that just one does.
\[
\begin{array}{c|rrrr|r}
\text{common rows}&00&01&10&11&\text{one-sided on either cycle}\\ \hline
0&361&456&456&84331&0\\
1&150&154&154&55453&0\\
2&150&154&154&55453&0
\end{array}
\]
The zeros in the last column prove the assertion for vertices
in different rows, since the choice of $T_2$ was arbitrary.
For two vertices in the same row, compare each with a third
vertex of their column in a different row.

\emph{Paths within a cell.}
Suppose $s$--$x$--$y$--$t$ is an induced path in $G$ with $s,t$
in the same cell. The two ends have the same neighbours in $U$,
so neither $x$ nor $y$ belongs to $U$. If $x$ belongs to a
module, $y$ must belong to it too, since all its outside neighbours
are in $U$; but then $s$ sees $y$. Thus $x,y\in D$, by symmetry.
Moreover $P(s),P(t)$ are comparable, since otherwise a marker from
each difference would extend our path to an induced $P_6$.

Choose $T_1$ to contain $s$, and choose $T_2$ in any other column
(there is one since $U$ is not stable). What we gain from the
comparability just proved is that even with $t$ added we can
choose one marker in each represented row seeing all the chosen
vertices of that row: their profiles still form a chain.
With these markers and the five boundary vertices fixed,
\texttt{cell} adds $x,y$ to give the prescribed path. Of the
$2^6$ choices of edges between $\{x,y\}$ and the three boundary
vertices other than $s,t$, the following numbers survive.
\[
\begin{array}{c|cccc}
\text{common rows}&0&1\ (s\text{ in it})&1\ (s\text{ outside it})&2\\ \hline
\text{choices}&7&1&5&1
\end{array}
\]
For each surviving choice we try to add $Q_1$ complete to $T_1$.
By the first assertion the members of $T_2$ have the same trace
on $Q_1$. At each vertex of $Q_1$ we allow all eight choices of
its neighbours in $\{t,x,y\}$. In none of the four cases can we
add the cycle. This proves the second assertion.
\end{proof}

\begin{lemma}\label{six:rows}
There are two or three rows, each with a unique marker and at
least four occupied cells.
\end{lemma}
\begin{proof}
How many columns must $S_i$ meet? Put $w_i=\chi(M_i)$ and take
a seven-colouring of $G\setminus M_i$. Partition $S_i$ by columns.
By \ref{six:cell} we can apply \ref{mark:kempe} to this partition,
and so arrange that the number of colours on $S_i$ is at most
the number of parts. If there are at most $7-w_i$ parts, this
leaves $w_i$ colours for $M_i$, a contradiction. Hence $S_i$
meets at least $8-w_i\geq4$ columns.

In particular, if there were four rows, we could choose one
vertex in each in turn, always in a column not yet used (at most
three columns have to be avoided). The four vertices would form
a $K_4$ by \ref{six:grid}. Also there is more than one row since
$U$ contains an edge.

Now suppose $i,j$ are distinct markers of the same row. By
\ref{mark:sets} we can take a vertex in each of $S_i\setminus S_j$
and $S_j\setminus S_i$. Their profiles are incomparable, so they
belong to the same cell by \ref{six:grid}, since every column meets
a second row. As the two vertices were arbitrary, the symmetric
difference of $S_i,S_j$ lies in one cell, $V$ say.

Fix $i$ and vary $j$. The cell $V$ does not change; for if $S_j$
and $S_k$ differed from $S_i$ in different cells, they would differ
from one another in both. Consequently the markers of this row
agree outside $V$, and each has a neighbour in $V$. If we could
give $V$ just one colour, all these markers would see exactly the
same colours.

This is why it suffices to keep a module of maximum weight in
the row. Delete the others, keeping all ordinary vertices, and
seven-colour the smaller graph. By \ref{six:cell} and \ref{mark:kempe}
we can indeed make $V$ monochromatic. The colours of the retained
module are now available for each of the deleted ones, and there
are enough of them by our choice of the module, a contradiction.
\end{proof}
\subsection{Two rows}

Call the rows $A,B$ with markers $i,j$, respectively. Every column
meets both rows, and there are at least four columns. We shall
either colour $D\cup B$ with six colours, using at most three on
$B$, or show that no induced path of length three in $D\cup B$
has both ends in $B$. The latter suffices too: $D\cup B\subseteq
H\setminus N_H[i]$ has a six-colouring by \ref{ind:active}, and then
\ref{mark:kempe} makes $B$ monochromatic. Give $A$ the seventh
colour in either case.

Choose four columns and representatives $a_k,b_k$ in rows $A,B$
of column $k$, for $1\leq k\leq4$. Take common cycles $Q_k$
as in \ref{six:meet}. We spell out the computation in
\file{D6_extra/two/verify.py}.

\emph{Which pairs of cycles extend to four columns?}
First retain the two representatives in each of columns 1 and 2,
the markers and the two corresponding cycles.
The six non-cycle positions induce the hexagon
\[
 i,\ a_1,\ b_2,\ j,\ b_1,\ a_2,\ i.
\]
The two-common-row line of the table in \ref{six:cell} gives
$150+154+154+55\,453=55\,911$ labelled descriptions. Normalise nonempty diagonals to
$\{0,2\}$ as before. Rotations and reversals preserving these
normalisations, and interchange of the two columns with their
cycles, give $7108$ orbits.

Adjoin the third and fourth representative pairs, in order, giving
each pair a uniform trace on each of $Q_1,Q_2$. Try all subsets, not
just diagonals, in this step. There are $461$ orbits admitting the
two pairs. For each placement require that $Q_3$ and $Q_4$ can be
added, tested separately. For each of these new cycles add five
vertices one by one, complete to their own pair, with equal contacts
to the two members of each other pair, and with arbitrary contacts
to $Q_1,Q_2$. It suffices to start at a vertex of least type, in any
fixed order of the possible types, by rotating the new cycle.
This leaves $86$ orbits.

We can now use the list to shorten itself. For each $h=3,4$,
require a placement of $Q_h$ for which \emph{both} $(Q_1,Q_h)$
and $(Q_2,Q_h)$ occur on the preceding list, up to arbitrary
dihedral labellings and interchange of the two cycles. In particular,
we use the same placement of $Q_h$ in these two tests.
No genuine configuration is lost: at each round the original four
columns supply every reordering needed to pass the next round.
The next two lists have sizes $85,85$. If we retain the placements
of the third and fourth pairs in the final test, we obtain $185$
descriptions on twenty positions, including $Q_1,Q_2$ but not
$Q_3,Q_4$.

\emph{The first outcome: lists of colours.}
For $178$ of these descriptions there are lists in \texttt{palettes.json}
for all types in $D\cup B$, using colours $1,\ldots,6$.
For $D$ try all traces missing the two markers. For $B$ give a
vertex its prescribed neighbours among the markers and the four
pairs according as it is in column 1, 2, 3, 4, or another column.
On each of the two cycles try all traces, subject to agreement
with an already chosen member of its column when that cycle is in
a different column. Vertices of $B$ are stable. On the $7878$ lists
in total the verifier checks the bounds and disjointness described
above, and checks for each description that the union of lists for
$B$ has size at most three. This gives the first outcome.

\emph{The second outcome: changing a cycle.}
Assume therefore that for every choice of columns, representatives
and common cycles we obtain one of the seven other descriptions.
On either retained cycle every other chosen column sees exactly
$\{0,2\}$. Number both cycles in cyclic order from 0 to 4. In the
table below, column $j$ in the first group gives the neighbours on
$Q_1$ of vertex $j$ of $Q_2$. We display the actual sets: for example,
the first row is stored in the program as $(8,1,10,0,5)$.
\[
\begin{array}{ccccc|rr}
 \multicolumn{5}{c|}{\text{traces on }Q_1}
 &\text{pairs of types}&\text{after replacement}\\
 0&1&2&3&4&&\\ \hline
 \{3\}&\{0\}&\{1,3\}&\emptyset&\{0,2\}&19&0\\
 \{3\}&\{0,2\}&\{1,3\}&\emptyset&\{0,2\}&21&0\\
 \{3\}&\{0,2\}&\{1,3\}&\{2\}&\{0\}&17&0\\
 \{1,3\}&\{0,2\}&\{1,3\}&\emptyset&\{0,2\}&27&0\\
 \{1,3\}&\{0,2\}&\{1,3\}&\{0\}&\{2\}&19&0\\
 \{1,3\}&\{0,2\}&\{1,4\}&\{0\}&\{2\}&15&0\\
 \{1,3\}&\{0,2\}&\{1,4\}&\{2\}&\{0\}&19&0
\end{array}
\]
The penultimate column counts the ordered pairs of types in $D$
that allow an induced path $b_1$--$x$--$y$--$b_2$. We still have
some freedom in choosing the two cycles, and it is here that we
use it. Suppose, for instance, that $x$ sees $a_k,b_k$ ($k=1$ or
$2$), and that for some $v\in Q_k$ the only neighbours of $x$ on
$Q_k\setminus\{v\}$ are the two neighbours of $v$ on $Q_k$.
Then we can use $x$ in place of $v$ and have another common induced
five-cycle. (Whether $x$ sees $v$ makes no difference.)

Our assumption applies to \emph{every} choice of the cycles.
In particular, each of the other three columns must still see
two positions on the new cycle, and these must be the same two
as before since only one position has changed. Also, the new
matrix must be one of the 36 images of the seven displayed
matrices under the normalised symmetries. We check both conditions
for every possible replacement by $x$ or $y$, rejecting a type
as soon as one of them fails. This applies also to a copy of a
base vertex, since two independent copies of one vertex cannot
both belong to an induced five-cycle.

As the last column shows, no pair remains. This proves the second
outcome: $b_1,b_2$ were arbitrary vertices of $B$ in different
columns, and for two in the same column we have \ref{six:cell}.

\subsection{Three rows}

Call the three rows $A,B,C$. As before, we can give $A$ colour 7.
We want to divide $D\cup B\cup C$ into two three-colourable sets,
but this time we have to look after the colours on \emph{both}
$B$ and $C$. We shall arrange that each row uses at most two
colours in the first set and at most one in the second. There
is one exception to this argument, when all twelve cells of
a three-by-four array are occupied.

\emph{A choice of column.}
Take $a\in A$, in column $c$ say, and put
$B'=B\setminus c$, $C'=C\setminus c$. Each occupies at least three
columns. Suppose that their sets of occupied columns are not one
and the same three-element set. We claim that
\[
 L=N_D(a)\cup B'\cup C'\quad\hbox{is three-colourable.}
\]

Suppose not. Since $L\subseteq N_H(a)$, it is triangle-free and
by \ref{basic:cleb} contains an induced
Gr\"otzsch graph $W$. Write $j,k$ for the markers of $B,C$. Each has
a neighbour in $W$ by \ref{ind:edge}, applied to an edge from $a$
to the corresponding row. The graph on $W\cup B'\cup C'\cup\{j,k\}$
is connected and triangle-free. It is therefore an independent
expansion of an induced subgraph of the Clebsch graph by
\ref{basic:cleb}. Let $p,q$ be the
positions of $j,k$, and $X,Y$ their respective traces on $W$.
The traces are nonempty by the choice of $W$, and disjoint since
$X=W\cap B'$ and $Y=W\cap C'$. Thus $p,q$ are distinct, and they
are nonadjacent because $j,k$ are markers.

Identify the vertices of $W$ with their positions in \eqref{order},
as in \ref{ind:traces}. Since the traces are disjoint, $\{p,q\}$
is one of the five pairs in \eqref{eq:matching}. Let us determine
the edges between $X$ and $Y$ (see also
\file{D6_no_good_pair/clebsch.py}). Number the five generators of
the Clebsch graph so that $q=p+g_1+g_2$. The two common neighbours
$p+g_1,p+g_2$ of $p,q$ both lie outside $W$. Each trace has size
at least three, and so
\[
 X=\{p+g_i:3\leq i\leq5\},\qquad
 Y=\{q+g_i:3\leq i\leq5\}.
\]
The five generators sum to zero and this is their only dependence.
Thus for $i\ne j$ the difference of $p+g_i$ and $q+g_j$ in the two
triples is the generator other than $g_1,g_2,g_i,g_j$, whereas for $i=j$ it is
$g_1+g_2$. Hence the edges between $X$ and $Y$ form a complete
bipartite graph minus a perfect matching. The two neighbours of
$p$ outside $X$ are also neighbours of $q$, and so miss $Y$ by
triangle-freeness. The same holds with $p,q$ interchanged.

By the array rule, the ends of each missing edge are in the same
column, and the three pairs are in distinct columns. Thus every
vertex of $B'$ sees at least two members of $Y$. Its position is
adjacent to $p$ and so belongs to $X$, by the preceding paragraph.
In particular it misses a member of $Y$, and so must be in the
column of that member. This puts all of $B'$ in the three columns
in question, and similarly for $C'$. Thus $B',C'$ occupy exactly
the same three columns, contrary to our choice of $a$.

\emph{Colouring the two sets.}
Now colour $L$ with $1,2,3$. We claim that $B'$ uses at most two
of these colours. For suppose it uses all three. Every colour
occurring on $C'$ then occurs also on $B'$, and consequently all
its occurrences in $B'\cup C'$ are in a single column (vertices in
different rows and different columns are adjacent). Since $C'$
meets at least three columns, it must use all three colours, one
in each of exactly three columns. But this puts $B'$ in the very
same three columns, a contradiction. The claim follows, and the
same holds for $C'$.

It remains to colour
\[
 R=(D\setminus N_D(a))\cup((B\cup C)\cap c)
\]
with $4,5,6$. This much follows from (A), since $R$ lies in the
antineighbourhood of the marked edge at $a$. We also want all the
vertices of $R$ in column $c$ to have the same colour, 4 say.
By \ref{mark:kempe} it suffices to show that no induced $P_4$ in
$R$ has both ends in this column. The two internal vertices of
such a path would belong to $D$, since $R\cap c$ is stable.
If the ends are in one row this contradicts \ref{six:cell},
and otherwise the two row markers extend the path to an induced
$P_6$. Thus $B$ and $C$ each use at most three colours in all,
as required.

\emph{The full array.}
It remains to consider the case when there is no such $a$. Then
deleting any column
occupied by $A$ leaves $B$ and $C$ occupying the same three
columns. Since each meets at least four columns, both must have
met the deleted column. Thus $B,C$ occupy the same four columns,
and these include all the columns of $A$. But $A$ too meets at
least four columns, so all twelve cells are occupied.

Choose one vertex in each cell. For each of the first two
columns take a five-cycle complete to its three chosen vertices,
by \ref{six:meet}. By \ref{six:cell} the three representatives
of any other column have the same trace on this cycle, either
empty or a diagonal. Note that no cycle vertex can see three full
columns, for then we could choose one vertex from each in distinct
rows and obtain a $K_4$.

The table counts the matrices between the two cycles that allow
us to add the third column, and then the fourth. In \texttt{grid}
(\file{D6_no_good_pair/verifier.cpp}) we keep the three markers,
normalise the two cross-traces independently to $\emptyset$ or
$\{0,2\}$, and try all matrices. For each new column we have six
choices on each cycle, the empty trace and the five diagonals.
We apply the local tests and the restriction on three full columns
just proved.
\[
\begin{array}{c|rrr}
\text{cross-traces}&\text{initial}&\text{third column}&
 \text{fourth column}\\ \hline
00&150&0&0\\
01&154&4&0\\
10&154&4&0\\
11&55453&5912&0
\end{array}
\]
Thus in every case we fail to add the fourth column. This rules
out the last possibility for $\chi(D)=6$ and proves \ref{six:main}.

\Needspace{9\baselineskip}

\section{Five colours on the interior: finding a good pair}\label{early:sec}

Recall that a vertex of $U$ is \emph{good} if it is a common
neighbour of two markers forming a good pair.
\begin{proposition}\label{early:main}
If $\chi(D)=5$ and $\chi(U)\leq3$, then there is a good pair,
and $H[U]$ has a triangle but none containing a good vertex.
\end{proposition}

Assume the hypotheses of \ref{early:main}. We have five colours
for $D$. If two others sufficed for $U$, there would still be five
available for each module, and we would be done. So $\chi(U)=3$.

Let us first see what happens if there is no good pair. We then
have the array of the preceding section, and we shall use the rows
and columns to choose our colours. Next, supposing that $U$ is
triangle-free, we shall see how to place $U$, together with certain
vertices of $D$, in the Clebsch graph. For the last assertion
we argue rather differently. Given a triangle
containing a good vertex, we can split $D$ into two sets, one
bipartite and the other triangle-free. We want to take a stable
set out of the latter so as to make it bipartite as well. This
saves us one colour, provided we can put back the vertices we took
out. It is this proviso that makes the choice of the stable set
somewhat delicate.

For types and independent copies we use the conventions of
Section~\ref{sec:six}. The checks in this section are run by
\texttt{early/run.py}; file names are relative to \texttt{early}.

\subsection{The array}

Suppose there is no good pair, and let us arrange $U$ as in
\ref{six:grid}. For each row we may combine all columns meeting
that row alone (if any) into one \emph{private column} of the
row, since this makes no difference to the adjacency rule.
Now choose a vertex from each of any number of occupied cells.
In any one row the profiles of the vertices chosen are comparable
by inclusion, and so some marker sees them all. (Take any marker
in the smallest of these profiles.) We shall often use this freedom
to choose the marker \emph{after} choosing the vertices of the row.

How many lines do we need to cover the occupied cells? At least
three, since each line is stable and $\chi(U)=3$. On the other hand,
regard each occupied cell as an edge joining its row to its column.
Four disjoint edges would give a $K_4$ in $U$. By K\H{o}nig's
matching theorem three lines suffice, and there are three disjoint
edges, giving a triangle in $U$.

\smallskip\noindent\emph{The cell test.}
Let us say that a cell is \emph{safe} if no two of its vertices
are the ends of an induced $P_4$ in $G$. No row with at most three
occupied cells can have all of them safe. For suppose it does, and
let $i$ be any marker of the row. Take a seven-colouring of
$G\setminus M_i$. The cells of the row partition $S_i$ into at
most three nonempty sets, and by \ref{mark:kempe} we can arrange
that at most three colours occur on $S_i$. This leaves four for
$M_i$, a contradiction.

To test a cell for safety, suppose $s,x,y,t$ in this order induce a
path with $s,t$ in the cell. Both $x,y$ lie in $D$. Neither can be in
$U$, and if one belonged to a module then so would the other, whereas
they distinguish the ends in opposite ways. The profiles of $s,t$ are
comparable, since otherwise two private markers would extend the path.
We can thus keep both $s,t$ as representatives of this cell and still
choose a single marker for each row.

Take one representative from each other cell under consideration.
For each, try all four choices of adjacency to $x,y$, rejecting any
configuration containing a $P_6$ or $K_4$. For example, either of the
following arrangements suffices to prove that cell $(0,0)$ is safe.
We list the required columns in each row, including cell $(0,0)$:
\[
  {\rm I}:\quad 012,\ 12,\ 0;\qquad
  {\rm II}:\quad 0,\ 0123,\ 123.
\]
There are respectively one and five possible neighbourhoods of $x$
before adding $y$, and no surviving pairs (\texttt{grid/validate.py}).

\smallskip\noindent\emph{Two colourings of the array.}
We shall use the following two rules to dispose of arrays for which
we do not find a safe row.

\smallskip\noindent
(1) Suppose $X$ is a stable union of rows and some $a\in X$ sees
all of $U\setminus X$. Give $X$ colour 7. Choose $i\in P(a)$.
The six-colouring in \ref{ind:active} restricted to
$D\cup (U\setminus X)$ suffices, since every $S_j$ not in $X$
is contained in $N_U(a)$. In particular, if $a$ is in a private
column we may take for $X$ the row containing $a$.

\smallskip\noindent
(2) Let $B,C$ be two rows such that $A=U\setminus(B\cup C)$ is stable.
Take $a\in A$, let $c$ be its column, and write $B'=B\setminus c$,
$C'=C\setminus c$. Suppose that $B',C'$ each meet at least three
columns and between them meet at least four. Suppose also that $c$
misses $B\cup C$ or that $B',C'$ have at least two columns in common.
We claim that
\[
 J=N_D(a)\cup B'\cup C'\cup
 \{j\in I:S_j\cap(B'\cup C')\ne\emptyset\}
\]
is three-colourable. Indeed, $J$ is triangle-free: all its ordinary
vertices see $a$, and the neighbours of any marker form a stable set.
Since $C'$ meets at least three columns, any two vertices of
$B'$ have a common neighbour in $C'$, and similarly with the rows
interchanged. Thus $B'\cup C'$ and all the markers in $J$ belong
to one component of $J$, $K$ say. All other components are
three-colourable by \ref{ind:edge}, since they lie in $N_D(a)$.
Suppose then that $K$ is not three-colourable. By \ref{basic:cleb},
$K$ contains a Gr\"otzsch graph $W$, and we can assign the vertices
of $K$ positions in the Clebsch graph $L$.

Choose a marker from each of the two rows in $J$. They occupy
nonadjacent positions, and these are distinct since the two
neighbourhoods in $J$ are nonempty and disjoint. How many neighbours
in $W$ can either marker have? At least three, since in \eqref{order}
$W$ has minimum degree three and each of the five remaining positions
of $L$ has three neighbours in $W$. But all these neighbours are
private to the marker in question, and in $L$ there are just three
such positions. Indeed, the two marker positions differ by the sum
of two generators. The other three generators give the three private
neighbours of each, with adjacency between the two triples just for
unequal generators. Thus the two triples in $W$ induce $K_{3,3}$
minus a perfect matching. By the array rule the three missing pairs
occupy three distinct columns common to $B',C'$.

Now there is a fourth column meeting one of $B',C'$, say $B'$.
Take a vertex of $B'$ in this column, and choose the markers afresh
so that each sees all the vertices we have taken in its row.
(The old marker of $B'$ need not see the extra vertex.)
The first three in either row still occupy distinct positions,
since the opposite triple distinguishes them. They therefore
exhaust the three private positions for the new markers as well.
So our extra vertex must miss one of the opposite triple, whereas
it sees all three since it is in a fourth column. This proves the claim.

The reason for including the markers in $J$ is now apparent.
Colour $J$ with 1--3. If $S_j$ meets $B'\cup C'$ then $j$ belongs
to $J$, and hence its neighbours there use at most two of these
colours. The set
\[
  (D\setminus N_D(a))\cup((B\cup C)\cap c)
\]
lies in $\anti{ia}$ for any $i\in P(a)$, and so takes colours 4--6.
We want just one of these colours on the vertices of this set in
column $c$. By \ref{mark:kempe} it suffices to exclude an induced
path of length three in the set with both ends in $c$. For ends
in the same row this follows from test I. Otherwise the two
internal vertices lie in $D$, and adjoining the row markers at the
two ends gives an induced $P_6$.
Thus each marker of $B$ or $C$ sees at most two colours off $c$
and at most one on $c$. Colour $A$ with 7.

\smallskip\noindent\emph{Which arrays remain?}
Let $B,C$ be rows with at least four columns in common, and put
$A=U\setminus(B\cup C)$. Then $A$ is stable: given an edge in $A$
we could choose two of the common columns missing its ends, and
take one vertex of $B$ in the first and one of $C$ in the second
to complete a $K_4$.

Take any $a\in A$ (there is one since $\chi(U)=3$). Deleting its
column must leave fewer than four common columns, for otherwise
we can use (2). Thus there were exactly four to start with, and
every vertex of $A$ is in one of them. Now test II applies to
\emph{each} occupied cell in $A$: use its column for 0 and the
other three common columns for 1, 2 and 3. So every row in $A$
meets all four columns, since a row with at most three safe cells
and no other occupied cell is impossible. There is only one such
row, by the stability of $A$. If $B$ meets a fifth column, take
$a$ there and use (2) with $A,B$ interchanged, and similarly for
$C$. This leaves the full three by four array, which we postpone.

Henceforth two rows have at most three columns in common.
Here are the details of the enumeration in \texttt{grid/sparse.cpp}.
It is often enough to keep only a few rows. Indeed, suppose that
on these rows the cell test succeeds, that is, it gives a row with
at most three occupied cells, all safe. The same row will do in
the original array. Indeed, we kept all its occupied cells,
and any path witnessing that one of them was unsafe would still
have been available to the test, since its two internal vertices
lie in $D$.
\begin{itemize}
\item Let there be just three rows. Suppose first that each meets
at least four columns. We can use (2) with $a$ in a private column
if there is one. If not, every column of the first row meets at
least one of the other two, so some two rows have at least two
columns in common. Together these two meet at least five columns,
since they share at most three. Choose $a$ in the third row outside
the common columns. Deleting its column leaves at least three
columns in each of the two rows, at least four in their union and
at least two in common, as required in (2).

It remains to enumerate the three-row arrays with a triangle and
with some row meeting at most three columns. Let $t$ be the number
of columns meeting all three rows; thus $0\le t\le3$.
Count the columns meeting just the
first two rows, just the first and third, and just the last two,
obtaining $x,y,z$ respectively. By permuting the rows we may
suppose $3-t\ge x\ge y\ge z\ge0$. For each row we still have the
choice of including a private column or not. This gives 171 arrays
after the two requirements above are imposed. The cell test
succeeds on 135 of them; in each of the other 36 we can take $a$
in a private column and use (1) or (2).

\item Now let there be at least four rows, and suppose that two
rows $B,C$ and a column $c$ cover the array. Keep $B,C$ and any
two other rows. The latter meet only $c$. If $B$ or $C$ has a
private column we use (1), so we may assume that every column
other than $c$ meets both $B$ and $C$. There are at least two
such columns since we have a triangle, and at most three.
With two there are four choices for the incidences of $B,C$
with $c$; with three we lose the choice in which both meet $c$.
All seven arrays pass the cell test.

\item A cover by three columns leaves us just three columns.
So does a cover by one row and two columns, since any further
columns are private to that row and we have combined them.
On three columns enumerate the multisets of four nonempty row
supports which give a triangle and have no repeated singleton.
All 117 pass the cell test.

To see why four rows suffice here, call a row large if it meets at
least two columns, and a singleton otherwise. If there are at least
three large rows, take any three of them.
If together they meet all three columns, they have distinct
representatives and we can add any fourth row. Otherwise add a row
meeting the missing column.

Suppose there are just two large rows. If all singleton rows are in
one column we have the preceding cover. Otherwise choose two singleton
rows in distinct columns so that a large row meets the third column.

With just one large row we can use the test if there are singleton
rows in all three columns. If there are singleton rows in just two,
take $a$ in the third column of the large row and use (1). Finally,
if every row is a singleton, group the rows by column and apply (1).
\end{itemize}

\subsection{Twelve occupied cells}

Consider now the full three by four array. Take any three columns,
one representative from each of their cells and a marker for each
row as before. Of the 512 possible neighbourhoods of a vertex $v\in D$ on
these nine representatives, precisely 22 survive the $P_6,K_4$ tests:
the unions of at most two lines (\texttt{grid/validate.py}). No two
differ in just one position. If $v$ were mixed on a cell, changing
its representative and reselecting the row markers if necessary would
give just such a pair. Thus $v$ is complete or anticomplete to each
cell. Of the $2^{12}$ masks, 29 restrict to one of the 22 allowed
masks on every triple of columns. Again these are the unions of at
most two lines.

The seven traces containing no column miss a row; call them light,
the others heavy. We record three tests with the twelve representatives
and three markers (\texttt{grid/grid\_layout.py}). Each added vertex is
in $D$; try the 29 traces and reject only $P_6,K_4$.
\begin{itemize}
\item On a light-light edge the traces are both empty or both the
same single row. A third vertex distinguishing its ends must have
that same trace.
\item On an edge of trace a single column at both ends, a vertex
distinguishing the ends has the same trace or empty trace. In the
latter case a further vertex seeing both ends, with either adjacency
to the distinguishing vertex, cannot have nonempty trace.
\item A trace consisting of a row and a column cannot be adjacent
to a heavy trace containing that column.
\end{itemize}
The light vertices form a stable set. Otherwise a nontrivial component
of one light trace class is a module of $H$, by the first test applied
to an edge distinguished by an outside vertex. Give the rows colours
5--7 and each light vertex the colour of a missed row.

It remains to give the heavy vertices colours 1--4. Suppose instead
that they contain a minimal induced subgraph $F$ requiring five
colours. We first show that no edge of $F$ has equal traces at its
ends. Such a trace cannot contain an edge, by $K_4$-freeness, so it
must be a single column.

Take a nontrivial component of this single-column class in $D$.
Since $H$ is prime, some vertex outside distinguishes the ends
of an edge of this component; by the second test it has empty trace.
Every heavy neighbour outside the component must be complete to the
component by the same test, and this is impossible by its last assertion.
The component is triangle-free since it has a common neighbour.
Thus if it met the connected graph $F$, it would contain $F$,
contrary to \ref{basic:cleb}.

For each column $c$ let $F_c$ be the set in $F$ seeing all of $c$.
Every vertex of $F\setminus F_c$ sees at most one of the three
representatives of $c$. Each component sees at most one: a shortest
path between two representatives through the component would extend
to a $P_6$ by the two row markers. Thus each component is in the
antineighbourhood of a representative and its row marker, and takes
three colours by (A). Thus $F_c$ contains an edge, for otherwise
a fourth colour on $F_c$ would suffice for $F$. We know already
that its ends have different traces, and by the third test neither
trace is the union of a row and a column. This leaves just four
possibilities for each end, namely $c$ itself and its unions with
any one of the other three columns.

For the last calculation (\texttt{grid/four\_columns.cpp}) choose
one such edge for each column. There are $\binom{4}{2}^4=6^4$
choices of the four pairs of traces, or 66 up to permutation of
the columns. Adjoin the eight ends in turn, using independent copies
if a vertex occurs more than once. Apart from the four prescribed
edges, try all choices of edges between vertices of different traces,
excluding $P_6$ and $K_4$ as before. This gives 1190 bases.

We want a four-colouring of $F$, and we should like to give all
vertices of any one type the same colour. When this fails, we use
one more vertex of $F$ to distinguish types, as follows.
\begin{enumerate}
\item For each heavy trace try all choices of adjacency to the eight
ends, forbidding edges within a trace. On the types passing the tests
form a graph by joining two of different traces if adjoining adjacent
representatives passes the tests.
\item A four-colouring of this graph, checked on every edge, gives
the desired colouring. Otherwise choose a type not yet represented
in the base. If it does not occur in $F$, delete it. If it does,
adjoin one representative to the base and split each type according
as its vertices see this representative or not. Keep all extensions
passing the tests and repeat the pair and colouring tests.
\end{enumerate}
Both alternatives are tried. (The representative itself is accounted
for by its independent copy.) The resulting trees have 5164 nodes
in all, and we never need more than six further representatives.
All 3177 leaves admit colourings. Thus $F$ is four-colourable, a
contradiction. This proves that there is a good pair.

\subsection{When the boundary has no triangle}

\begin{lemma}\label{early:cyclecover}
For every induced five-cycle in $U$ we can number its vertices
$0,1,2,3,4$ in cyclic order so that three markers have traces
$02,03,14$ on the cycle.
\end{lemma}
\begin{proof}
Choose an inclusion-minimal cover of the cycle by marker neighbourhoods.
Suppose that one of the markers sees just one vertex of the cycle,
$p$ say. Then no other chosen marker sees $p$, by minimality.
So $p$ and the two ends of the edge opposite $p$ have three private
markers, contrary to \ref{mark:private}. Thus the traces are
diagonals. They form a minimal edge cover of the cycle of diagonals,
so each has an end of degree one in the cover. This leaves a path
of length two and a disjoint edge, as required.
\end{proof}

Suppose now that $U$ is triangle-free. Since $\chi(U)=3$, a
shortest odd cycle in $U$ has length five. Number its vertices as
in \ref{early:cyclecover}, and let $i,j$ be the markers with traces
$02,03$ respectively. Thus $i,j$ form a good pair, with common
neighbour $0$ and private edge $23$.

If there are just two groups, it pays to give up our choice of $0$
as common neighbour. Take instead the $z$ given by \ref{six:two},
and use colours 4,5,6 on $V_0\cup R_z$, with only 4,5 on $V_0$.
We have four colours left for $N_D(z)\cup N_U(z)$. If $z$ is
inactive this is just the triangle-free graph on $N_D(z)$ and
we are done, since only 4,5,6 occur on $U$.

Otherwise $N_U(z)$ is stable, and by \ref{ind:edge} we can give
$N_D(z)$ colours 1,2,3. Give $N_U(z)$ colour 7. This may bring
the number of colours on $U$ up to four, but no marker sees both
6 and 7. Indeed,
a marker seeing a vertex of colour 7 misses $z$, and so by
\ref{mark:good} every neighbour of this marker outside $V_0$ is
in $N_U(z)$. Thus in either case we have four colours for each
module. We may therefore assume that there are at least three
groups.

\smallskip\noindent\emph{Components with constant trace.}
For the moment let $i,j$ be \emph{any} good pair with at least
three groups, and let $z$ be any active common neighbour. We
shall see that to know how a nontrivial component of
$D\setminus N_D(z)$ is joined to $U$ it suffices to look at just
one of its vertices.

It is convenient to start with a nontrivial component $K$ of
$R_z$. By \ref{mark:good} at most one group sees $K$. Here we
use the fact that there are at least three groups: from two
others take a private edge $ab$, with $a\in S_i$, $b\in S_j$.
Thus both $a,b$ miss $K$.
Suppose that a marker seeing $z$, or a vertex of
$N_U(z)$, is mixed on $K$. Call it $\ell$, and take an edge $xy$
of $K$ with $\ell$ adjacent to $x$ but not to $y$. Then $\ell$
sees $a$, since otherwise $a,i,z,\ell,x,y$ induce a $P_6$, and
similarly it sees $b$. This is impossible in either case: a marker
has stable neighbourhood, and a vertex of $N_U(z)$ would make a
triangle with $a,b$ in $U$.

In particular $K\cap U=\emptyset$. For a marker of a vertex in
$K\cap U$ would see $z$ by \ref{mark:good}, and could not be complete
to $K$ since $K$ contains an edge. Moreover no $t\in S_i\cap S_j$
is mixed on $K$ (otherwise extend $b,a,i,t$ by an edge of $K$),
and the same holds for private vertices by \ref{mark:good}.
All remaining vertices of $U$ lie in other components of $R_z$.

It follows that each nontrivial component of $D\setminus N_D(z)$
is bipartite and all its vertices have the same neighbours in $U$.
This common trace is stable, since an edge in it and an edge of
the component would give a $K_4$. Choose one representative of
each such component with nonempty trace.

Suppose we could colour $U$ and the representatives with 5--7.
We could then give the colour of each representative to the whole
side of its bipartition containing it. (For empty trace either side
can take any of 5--7.) Use 4 on the other sides and on the isolated
vertices of $D\setminus N_D(z)$, and 1--3 on $N_D(z)$ by
\ref{ind:edge}. This would give a seven-colouring of $G$. Thus
for \emph{every} such $z$ the representatives together with $U$
require at least four colours.

\smallskip\noindent\emph{Comparing different choices of $z$.}
Adjoin the markers to $U$ and the chosen representatives. The graph
so obtained is connected. Indeed $i,z,j$ link all of $S_i\cup S_j$,
and every vertex of $U$ outside this union either sees $z$ or shares
a marker with $z$. Each representative has a nonempty stable trace
on $U$ and misses all markers and all other representatives. Thus
the graph is also triangle-free, and by \ref{basic:cleb} we can assign
its vertices positions in the Clebsch graph.

Here is the calculation in \texttt{cycle/good\_cert.py}. In the
four-bit notation we may take the positions of the cycle and of
its three fixed markers to be
\[
  (0,1,3,7,8;\ 2,15,9).
\]
Indeed fix the first edge at $0,1$ by translation and permuting the
five generators. Trying each successive position with the required
adjacencies and nonadjacencies gives 24 embeddings, the images under
permutations of the last four generators. The sixteen positions have
distinct neighbourhoods on these eight. Hence every position already
identified is independent of the choice of $z$, including the position
of any vertex used as a representative more than once.

Write $P,J$ for the sets of positions of the markers and of $U$,
and $N$ for open neighbourhoods in the Clebsch graph.
Enumerate stable $P$ containing the three specified positions and
$J\subseteq N(P)$ containing the five cycle positions. For a good
pair of positions the private nonedges are a matching, as checked
on these sets. Thus the group count is the size of that matching
plus one for each side having unmatched positions. Repetition of
positions does not affect the count. Let $\Omega$ be the set in $J$ of
active common neighbours of good pairs with at least three groups.
Here and below the three-colour tests on the sixteen positions can
be made simply by trying two successive stable sets and checking
that the remainder is stable.
\begin{enumerate}
\item Keep pairs for which the first two markers give at least three
groups. For $w\in\Omega$ take $z$ at position $w$. The positions
$T_w$ of the representatives for this choice form a stable set outside
$N(P)\cup N(w)$ with $\chi(J\cup T_w)>3$. Requiring such a set
for $w=0$ leaves 48 pairs $(P,J)$; requiring one for every
$w\in\Omega$ leaves ten.
\item Let $T$ be the union of the representative positions over all
choices of $w\in\Omega$. We claim that $T_w=T\setminus N(w)$.
The inclusion from left to right is immediate. For the reverse,
a representative at a position in $T\setminus N(w)$ belongs to a
nontrivial component, so it lies on an edge in $D$ whose ends have
the same trace on $U$. Both ends miss $w$. The edge therefore
survives in the antineighbourhood for $w$, in a component with
the same trace. Its representative has the original position:
all representatives miss the markers, and the neighbourhood on the
eight fixed positions determines the position uniquely.
Trying all $T$ outside $N(P)$ subject to the preceding tests on each
$T\setminus N(w)$ gives in each case just
\[
 T=N(13)=\{2,5,9,12,15\},\quad P\subseteq T,\qquad
 \chi(J\cup(T\setminus P))\leq3.
\]
\end{enumerate}

\smallskip\noindent\emph{Removing the exceptional components.}
The last inequality gives the desired three-colouring of the boundary
and the representatives, except for representatives at marker positions.
We handle the corresponding traces separately.

For $t\in P$ call $J\cap N(t)$ a \emph{star}, also using this name for
its full inverse image in $U$. In each of the ten cases the stars
differ pairwise in at least two positions, and each covers at least
two positions of $\Omega$ and misses at least one. For each star remove
from $D$ the nontrivial components of the class of vertices with
exactly this trace on $U$. Such a component is bipartite, using
a missed position in $\Omega$. Every outside neighbour in $D$ sees
\emph{all} vertices at positions of $\Omega$ outside the star, since
missing any of them would put it in a component with this same trace.

For each of the ten bases take one vertex at each position of
$J$ and of $P$. We make two further checks, excluding only $P_6$
and $K_4$. All vertices added are in $D$; for each unspecified trace
try all subsets of $J$.
\begin{itemize}
\item Add an edge whose ends both have the same star as trace,
and a vertex seeing every position of $\Omega$ outside that star.
If the vertex sees one end of the edge and misses the other, its
only possible trace is $J$. No trace is possible if it sees both ends.
\item Add an induced path $x,a,b,y$ with $x,y$ complete to $J$ and
$a,b$ both adjacent to $w$, where $w\in\Omega$. For each choice of
$w$, the only possibilities for the two traces of $a,b$ are two
copies of the same star.
\end{itemize}

Now let $d\in D$ be an outside neighbour of one of the components
we removed. Take an edge of the component with at least one end
adjacent to $d$. By the first check $d$ sees just one end, and
has trace $J$. Since we could have chosen any representatives of the
positions in $J$, $d$ is complete to $U$. In particular no two of
the removed components are joined by an edge.

Let $D'$ be what remains of $D$, and take for $z$ the vertex at
position zero on our original cycle. We want to put back all the
removed components in colours 2 and 3. By what we have just proved,
it is enough to arrange that all vertices of $D'$ complete to $U$
receive colour 1. They form a stable set (since $U$ contains an
edge), and all belong to $N_{D'}(z)$.

Suppose two of them are the ends of an induced path $x,a,b,y$ in
$N_{D'}(z)$. Taking $w=0$ in the second check gives a common star
for $a,b$. Does this depend on our choice of representatives?
With $z$ fixed we may change any other representative, one at a
time. This cannot change the star, since two distinct stars differ
in at least two positions. But the star covers a second position
of $\Omega$, $w$ say. Fixing a representative at $w$ instead,
we may change the one at zero as well. Thus $a,b$ have the same
star trace on all of $U$, and their edge would have been removed.

By \ref{ind:edge} we can therefore colour $N_{D'}(z)$ with 1--3,
and by \ref{mark:kempe} arrange that all the vertices complete to
$U$ have colour 1. Each nontrivial component of
$D'\setminus N_{D'}(z)$ was already a component of
$D\setminus N_D(z)$, since every outside neighbour in $D$ of a
removed component sees $z$. Its trace cannot be a star (or we
would have removed it), so if it has a representative, the
position of that representative belongs to $T\setminus P$.
We may now use a three-colouring of $J\cup(T\setminus P)$ and
assign colours 4--7 as before. Putting back the removed components
in colours 2 and 3 gives the desired contradiction. This proves
that $U$ contains a triangle.

\subsection{A good vertex on a triangle}

Let $zhk$ be a triangle in $U$, where $z$ is a common neighbour of
a good pair $i,j$. Take a private edge $ab$, with $a\in S_i$,
$b\in S_j$, and choose $m\in P(h)$, $n\in P(k)$.
The nine vertices
\[
                   z,a,b,h,k,\ i,j,m,n
\]
are distinct by stability of the marker neighbourhoods. We call the
graph on them a \emph{pattern}. Only the neighbours of $h,k,m,n$
in $\{a,b\}$ remain to be specified. Each of $h,k$ has four choices,
and each of $m,n$ has three, since it cannot see both ends of $ab$.

We shall associate with each surviving pattern a partition of $D$
into a bipartite graph $B$ and a triangle-free graph $A$. The main
task will be to choose a stable set meeting every induced five-cycle
of $A$. We first explain the tests that restrict how such a cycle
can meet the pattern.

\smallskip\noindent\emph{Three tests on a base.}
The base may consist of just the nine vertices or may include
further vertices. We designate the four displayed markers and, in
some tests, one further marker. Call a vertex \emph{visible} if
it sees a designated marker. The visible vertices belong to $U$,
but a vertex missing all designated markers need not belong to $D$.

\begin{enumerate}
\item \emph{Local and marker tests.}
Apply the local tests of Section~\ref{sec:six}: exclude $P_6$ and
$K_4$ and check (A) for every triangle and each edge incident with
a designated marker. Check that the designated markers form a stable
set, that each has stable neighbourhood and that the visible vertices
are three-colourable. Apply \ref{ind:edge} to edges with both ends visible,
the private marker test of \ref{mark:private}, and the contact rule
and bipartiteness of $R_z$ in \ref{mark:good} for every visible good
pair. In the last test use only vertices known to be ordinary: besides
the visible vertices we may use the cycle in $D$ added below and all
its neighbours, since no marker sees $D$.

\item \emph{Edge test.}
For each visible vertex $v$, require an edge in $D$ with both ends
adjacent to $v$. Indeed, (A) on a marked edge at $v$ gives
$\chi(D\setminus N_D(v))\leq3$, whereas $\chi(D)=5$. Also, for each
nonadjacent pair of visible vertices with incomparable profiles on
the designated markers, require an edge in $D$ complete to the pair,
by \ref{mark:private}. Test these requirements separately. For each,
adjoin two adjacent vertices missing the designated markers and try
all other contacts with the base consistent with the requirement,
allowing equal traces.

\item \emph{Colouring test.}
Fix a designated marker $r$. We know how to seven-colour
$G\setminus M_r$; we want to arrange that at most three of these
colours occur on $S_r$. For this purpose we need to know which
pairs of vertices of $S_r$ can be the ends of an induced $P_4$.

Form a graph on the possible types of neighbours of $r$, trying
all traces on the base containing $r$. For two such types, not
necessarily distinct, add nonadjacent vertices $s,t$ of these
types. Try all traces of two further vertices $x,y$ on the base,
requiring $s,x,y,t$ in this order to induce a path. If some choice
survives, join the two types (put a loop at the type if they are
equal). We call this the \emph{conflict graph}. We may use (1)
and (2) to rule out types and conflicts, since omitting any of
these tests only enlarges the graph. Discard the base if, for
some $r$, the conflict graph is loopless and three-colourable.
\end{enumerate}

To justify (3), take an induced path $s,x,y,t$ in $G\setminus M_r$
with $s,t\in S_r$. At most one of $x,y$ belongs to a module $M_i$:
they are adjacent, so cannot belong to distinct modules, and $s$
distinguishes them, so they cannot belong to the same one.
Replace such a vertex, if there is one, by its marker in $H$.
If any vertex is already in the base, use an independent copy.
The copies cause no difficulty in (1) or (2). They inherit the
same profiles, and a bipartition of the part of $R_z$ being tested
extends by putting a copy on the side of its original. If the ends
of an edge required in (2) are already present, we may use copies
of them too.

Thus every such path gives an edge of the conflict graph, possibly
a loop. Suppose now that we can three-colour this graph. Give the
vertices of $S_r$ the colours of their types, for the moment just
to partition $S_r$. No two vertices in the same part can be the
ends of one of our paths. Applying \ref{mark:kempe} to these parts
and the seven-colouring of $G\setminus M_r$ leaves at least four
colours for $M_r$. This proves that we may discard the base.

\smallskip\noindent\emph{The patterns and the partition.}
Of our $4^2 3^2$ choices we keep those passing (1). They fall
into six orbits under the group generated by $(a\,b)(i\,j)$
and $(h\,k)(m\,n)$. We
give a representative of each in the table below. The entries under
$h,k,m,n$ are their respective sets of neighbours in $\{a,b\}$;
here and in column $Z$ we write sets by juxtaposition.

In two patterns we take $N_D(z)$ for $A$. In the other four we
can ask that every vertex of $A$ see a second good vertex as
well. In pattern 1, for instance, $a$ is
itself good: it sees $i,m$, and $zh$ is a private edge for this
pair. So here we take for $A$ the common neighbours of $z,a$ in
$D$. In patterns 3 and 4 we can again use $a$, this time with
$i,n$ and private edge $zk$; in pattern 6 we use $b$, with $j,m$
and private edge $zh$. Denote by $Z$ the set consisting of $z$
and the second vertex when we use one, as in the table. Thus we put
\[
           A=\bigcap_{v\in Z}N_D(v),\qquad B=D\setminus A.
\]
To see that $B$ is bipartite, we first show that each of its
components misses some $v\in Z$. This is clear if $Z=\{z\}$. Otherwise the
two members of $Z$ are nonadjacent and have incomparable profiles.
If both saw the component, a shortest path between them with
interior in it would have length at least three (their common
neighbours in $D$ are all in $A$). Adjoining their private markers
at the two ends gives an induced path on at least six vertices,
a contradiction. Thus the component lies in $R_v$ for a good pair
with common neighbour $v$, and is bipartite by \ref{mark:good}.

Consequently $A$ cannot be bipartite, since $\chi(D)=5$. On the
other hand $A\subseteq N_D(z)$, so $A$ is triangle-free and
three-colourable by $K_4$-freeness and \ref{ind:edge}. A shortest
odd cycle in $A$ therefore has length five.

\smallskip\noindent\emph{Recording a cycle.}
Let $Q=q_0q_1q_2q_3q_4q_0$ be any induced five-cycle in $A$.
Associate with $Q$ a word whose letter at position $s$ lists
the neighbours of $q_s$ among $a,b,h,k$. Since $z$ sees all of
$Q$, we suppress it in every letter. Thus, for instance, $a$
stands for $\{z,a\}$ and $\varnothing$ for $\{z\}$.
In the programs the nine pattern vertices are numbered from zero
in the displayed order,
and $q_0,\ldots,q_4$ have positions 9 to 13. The code of a letter $L$ is
\[
             1+\sum_{v\in L}w(v),\qquad
             (w(a),w(b),w(h),w(k))=(2,4,8,16).
\]
Choose the lexicographically least sequence of codes among all
rotations and reversals. In particular the notation for $q_0$ refers
to this order.

Try all words in which each full trace contains $Z$. The last three
columns count words after the local tests of Section~\ref{sec:six},
after the edge test, and among the latter those discarded by the
colouring test (\file{patterns/six_types.cpp}).
\[
\begin{array}{c|cccc|c|rrr}
\text{Pattern}& h&k&m&n& Z &\text{Local}&\text{Edge}&\text{Discarded}\\
\hline
1 &\varnothing&ab&a&\varnothing&za&2&2&0\\
2 &a&b&\varnothing&\varnothing&z&28&28&10\\
3 &a&b&\varnothing&a&za&2&2&0\\
4 &a&b&b&a&za&1&1&1\\
5 &a&ab&\varnothing&\varnothing&z&64&63&21\\
6 &a&ab&b&\varnothing&zb&3&3&3
\end{array}
\]
For example, in pattern 2 the constant word $a$ gives an admissible
graph. But $\anti{nk}$ contains $Q$ and the vertex $a$ complete to
$Q$, contrary to (A). This explains why the local tests go beyond
admissibility.

The table excludes patterns 4 and 6. We exclude the rest in the
order 3, 2, 1, 5. Once excluded, a pattern may be forbidden on
any nine positions with the indicated marker roles: the nine open
neighbourhoods within each pattern are distinct, so copying vertices
cannot introduce one.

\smallskip\noindent\emph{The choice to be made on all cycles at once.}
Fix a colouring of $U$ with colours 5--7. Call $q\in A$ \emph{free}
if every neighbour of $q$ in $B$ is isolated in $B$. We seek a
stable set $J\subseteq A$ meeting every induced five-cycle in $A$,
each of whose members is free or misses a colour on $U$.

Indeed, $A\setminus J$ would then be bipartite, since a shortest
odd cycle in it would be an induced five-cycle. Give $A\setminus J$
colours 1 and 2, and $B$ colours 3 and 4, using 4 on the isolated
vertices. Now 3 is available at every free vertex of $J$, and each
remaining vertex of $J$ can take a colour it misses on $U$. This
gives the required colouring, since $U$ still uses only three colours.

Here are the additional checks we use to make the choice. Write
$F_Q$ for the base consisting of the pattern and $Q$.
\begin{itemize}
\item To test whether $q$ is free, try to add an edge $de$ of $B$
with at least one end seeing $q$. Put $d,e$ in positions 14 and 15.
Try all pairs of traces on $F_Q$ missing the markers and with some
member of $Z$ missed by both ends, as required by the component
property of $B$. Repeat the necessary tests and the colouring test
on the enlarged base.
\item To check independence between choices on two cycles, try all
$2^5$ possible contacts of each vertex of the second cycle with the
first, or $2^7$ if $d,e$ are also present. The required edges or
nonedges may be prescribed in advance. Independent copies allow the
two cycles to overlap.
\end{itemize}

\smallskip\noindent\emph{Pattern 3: a neutral vertex.}
In both patterns 3 and 1 the only words are
\[
           (a,a,a,a,a),\qquad (a,abh,ak,abh,ak).
\]
Call a vertex of $A$ with letter $a$ \emph{neutral}. In the mixed
word $q_0$ has no neutral neighbour $v$ in $A$: otherwise
$j,b,k,q_4,q_0,v$ induce a $P_6$, since $q_4v$ is impossible in
the triangle-free graph $A$.

In pattern 3 every position of the neutral word and $q_0$ of the
mixed word are free. The edge check gives ten and four pairs of
traces respectively before the colouring test, none afterwards
(\file{patterns/edge_and_cycle.cpp}, \file{t3/check_type3.cpp}).
Fix one three-colouring of $A$. Take for $J$ all first vertices of
mixed cycles and all vertices of the third colour on entirely neutral
cycles. Every five-cycle uses the third colour. The chosen vertices
of that colour form a stable set, and no chosen first vertex of a mixed cycle has a
neutral neighbour. This proves both that $J$ meets every cycle in
question and that it is stable.

\smallskip\noindent\emph{Pattern 2: one exceptional word.}
Forbid patterns 3, 4 and 6. The colouring test now discards 19 of
the 28 words (\file{t2/traces.cpp}). Each of the nine remaining words
has the form
\[
                   (L_0,L_1,ak,bh,L_4).
\]
The following table gives all choices; the last two columns may
be chosen independently in each row.
\[
\begin{array}{c|cc}
L_0& L_1& L_4\\ \hline
\varnothing & bh\text{ or }abh & ak\text{ or }abk\\
a           & bh               & ak\text{ or }abk\\
b           & bh\text{ or }abh & ak\\
ab          & bh               & ak
\end{array}
\]
Choose $q_0$ whenever it is free and $q_1$ otherwise. We justify
this rule in two steps.

First, the edge check (\file{t2/edges.cpp}) shows that $q_0$ is free
except possibly for
\[
                    E=(\varnothing,abh,ak,bh,abk).
\]
For $E$ the vertex $q_1$ is free. Moreover, if an edge $de$ of $B$
touches $q_0$, its ends have the same trace on $F_Q$, with just two
possibilities:
\[
      N_{F_Q}(d)=N_{F_Q}(e)\in
        \big\{\{b,h,q_0,q_2\},\ \{a,k,q_0,q_3\}\big\}.
\]

Second, among the $\binom{10}{2}=45$ unordered word pairs with
repetition, none permits adjacent first vertices. For either of the
two traces above and each of the nine words on a second cycle $Q'$,
the test in \file{t2/cycle_pairs.cpp} also excludes $q_1q'_0$ when
$q'_0$ misses $d,e$. This covers every pair consisting of a replacement
and a free first vertex. Finally two replacements cannot be adjacent,
since both see the ends of $zh$. Thus the choice is stable.

\smallskip\noindent\emph{Pattern 1: changing the triangle.}
Use the two words and the choice of neutral vertices from pattern 3.
Here a neutral vertex $q_0$ is suitable if
\[
       q_0\text{ is free}\qquad\text{or}\qquad
       N_U(q_0)\subseteq N_U(k).
\]
In the second case it can take the colour of $k$. On an entirely
neutral cycle allow any vertex to be the first.

Failure of both conditions gives an edge $de$ of $B$ touching $q_0$
and a vertex $x\in U$ seeing $q_0$ but missing $k$. Try all traces
of $x$ on $F_Q\cup\{d,e\}$. If $x$ misses all four markers, add
a further marker seeing $x$ and any subset of $\{z,a,b,h,k\}$
subject to stability, missing $D$ and the other markers.

With patterns 2, 3, 4 and 6 excluded, \file{t1/boundary_side.cpp}
leaves no failure on an entirely neutral cycle. On a mixed cycle
the two traces of $d,e$ on $F_Q$ are comparable. Write the smaller
one first, retaining both choices of a single contact with $x$ when
the traces coincide. In all five remaining cases we have
\[
 N_{F_Q}(d)=\{k,q_0,q_3\},\qquad
 N_{F_Q}(x)=\{z,a,b,h,n,q_0,q_2\}.
\]
The five cases differ only as follows:
\[
\begin{array}{c|l}
N_{F_Q}(e)&N_{\{d,e\}}(x)\\ \hline
\{k,q_0,q_3\}     & \varnothing,\ \{d\},\ \{e\}\\
\{k,q_0,q_1,q_3\} & \{d\},\ \{e\}
\end{array}
\]
Notice that we can use the triangle $zhx$ in place of $zhk$.
Indeed $x$ misses $k$ and has the same neighbours as $k$ among
$a,b$ and the four markers. We thus have pattern 1 again, with
$A,B$ unchanged. Since the only neighbours of $x$ on the cycle
are $q_0,q_2$, we recover the same mixed word by reading the cycle
in the order $q_4,q_3,q_2,q_1,q_0$.

We therefore choose $q_4$ in place of the unsuitable $q_0$. Here
are the two checks in \file{t1/change_centre.cpp} which justify this
choice. We keep the original subscripts.
\begin{itemize}
\item The vertex $q_4$ is free. For otherwise, with $x$ in place
of $k$ and $q_4$ first on the cycle, $k$ itself witnesses failure
of the other condition: it sees $q_4$ and misses $x$. For a putative edge
of $B$ touching $q_4$, try the two pairs of traces listed above in
this new order, with arbitrary adjacencies from the two ends to
$k,d,e$. None survives.
\item No originally neutral vertex of $A$ seeing $q_4$ can miss
both $d,e$, as is checked by trying its $2^8$ traces on
$Q\cup\{d,e,x\}$. Moreover, such a vertex must see $x$: otherwise
it would still be neutral after the change, adjacent to the first
vertex of a mixed cycle. Thus it fails both selection criteria.
\end{itemize}
Consequently the replacements miss all the selected neutral
vertices. They are pairwise nonadjacent since each sees both ends
of $zk$. This gives $J$ in pattern 1.

\smallskip\noindent\emph{Pattern 5: separating the two kinds of cycles.}
With all other patterns forbidden, \file{t5/count_words.cpp} leaves
33 words, listed in \file{t5/words.h}. Let us first take the
cycles missed by both $h$ and $k$. Their words are
\[
  (\varnothing,a,\varnothing,a,a),\quad
  (\varnothing,a,a,a,a),\quad (a,a,a,a,a).
\]
Fix a three-colouring of $A$. On each of these cycles we take
all vertices of the third colour. (There is at least one, since
the cycle is odd.) For the other 30 words, which we call mixed,
there is no need to use the colouring of $A$: just one vertex,
$q_0$, misses both $h,k$, and we take it. We shall use below the
fact that on each mixed cycle some vertex sees $h$.

Now consider our colouring of $U$. Since the triangles $zhk,abk$
have $k$ in common, the same two colours occur on $z,h$ as on
$a,b$. The edge $ah$ tells us which is which. We may therefore
suppose that $z,a$ have colour 5, $h,b$ colour 6 and $k$ colour 7.

Let $q$ be a vertex we have taken. It sees $z$ and misses $h,k$.
If $q$ is not free, fix an edge $de$ of $B$ with at least one end
seeing $q$. We want either 6 or 7 to be available at $q$. To
prevent the use of 6 there must be a neighbour of $q$ in $U$
of colour 6, and such a neighbour misses both $b,h$. (If $q$
sees $b$, we can use an independent copy of $b$ itself.) Similarly
a neighbour preventing the use of 7 must miss $k$.

For a fixed $q,d,e$ we look for the two witnesses \emph{separately}.
Thus we need not decide whether the witnesses are adjacent. We
allow an extra marker if necessary and repeat the full colouring
test on each enlarged base, as in pattern 1. We do this for
\emph{every} position on the three displayed words, since any of
them might have the third colour, and only for the first position
on a mixed word. In each of the 54 cases requiring the check, one
or both lists of witnesses are empty (\file{t5/palette.cpp}).
Hence each vertex we have taken is free or misses a colour on $U$.

It remains to check that $J$ is stable. For two mixed cycles we
need only compare their first vertices. None of the
$\binom{31}{2}=465$ unordered pairs of words, allowing repetition,
permits an edge between them (\file{t5/independence.cpp}).
On the other cycles all the vertices we chose have the same colour
in our fixed colouring of $A$.

Finally, a mixed cycle and one that is not mixed cannot even lie
in the same component of $A$. To see this, recall that the former
meets $N(h)$, whereas the latter misses $h$.
Let $C$ be a component of $A$ meeting $N(h)$, and let $K$ be a
component of $C\setminus N(h)$. By connectivity some $t\in N_C(h)$
sees $K$. Now $m,h,t$ is a prefix for a short contact of $t$ with
$K$ (recall that $m$ is a marker, and $K\subseteq D$).
By \ref{short}(i), $K\setminus N(t)$ is stable, and $N_K(t)$
is stable since $A$ is triangle-free. Hence $C\setminus N(h)$
is bipartite, as required. This proves that $J$ is stable.

All six patterns have now been excluded. No triangle in $U$
contains a good vertex, completing the proof of \ref{early:main}.

\section{Five colours on the interior: the last good pair}\label{five:section}

Suppose that $\chi(D)=5$ and $\chi(U)\leq3$. By \ref{early:main}
there is a triangle in $U$, and there are two markers forming a
good pair. Can we choose the triangle and the pair so that some
vertex of the triangle sees both markers? We shall prove that we
can, contrary to the last assertion of \ref{early:main}.

Recall that a vertex of $U$ is \emph{good} if it sees both members
of some good pair, and \emph{active} if it has a neighbour in $U$.

\begin{proposition}\label{five:main}
Suppose that in the extremal counterexample $\chi(D)=5$,
$\chi(U)\leq3$, and $U$ contains a triangle. If there is a good
pair of markers, then some triangle of $H[U]$ contains a good vertex.
\end{proposition}

For the moment we assume only $\chi(D)\geq5$ and $\chi(U)\leq3$.
Besides \ref{mark:private} we shall often use the following rule,
from \ref{mark:good}(ii). Let $z$ see both members of a good pair
$i,j$. If $v\in U$ misses $i,j$ and $z$, then every marker of $v$
sees $z$; in other words $P(v)\subseteq P(z)$.

\subsection{Two dominating subgraphs}

\begin{lemma}\label{five:triangle}
If $p\in U$ is anticomplete to a triangle $abc$ of $H[U]$, then
$P(p)$ contains $P(a)\cup P(b)\cup P(c)$, and $p$ is not active.
\end{lemma}

\begin{proof}
The three profiles of the triangle are pairwise disjoint. If neither
$P(a)$ nor $P(b)$ is contained in $P(p)$, then
$P(p)\subseteq P(a)\cup P(b)$, since otherwise $p,a,b$ have three
private markers. Applying this to the three pairs, at least two of
the three profiles are contained in $P(p)$: if none were, $P(p)$
would be empty, and if just one were, it would be contained in the
union of the other two. Say $P(a),P(b)\subseteq P(p)$. Markers
$i\in P(a)$ and $j\in P(b)$ form a good pair with common neighbour
$p$, so the rule gives $P(c)\subseteq P(p)$.

Suppose $pw$ is an edge of $H[U]$. Since $P(w)$ is disjoint from
$P(p)$, $w$ cannot miss two vertices of the triangle, by
\ref{mark:private}. It cannot see all three. Say it sees $a,b$
and misses $c$. Now $N_D(w)\cap N_D(c)$ contains an edge by
\ref{mark:private}. Each vertex $d$ of this intersection misses at
least one of $a,b$ by the exclusion of $K_4$, say $b$. If $d$ misses
$p$, then $i$--$p$--$j$--$b$--$c$--$d$ is an induced $P_6$.
Thus the intersection is complete to the edge $pw$, a contradiction.
\end{proof}

\begin{lemma}\label{five:cycle}
Every induced five-cycle in $U$ dominates the active vertices of $U$.
Consequently $U\setminus N_U(z)$ is bipartite for every active $z$.
\end{lemma}

\begin{proof}
Suppose $p$ misses an induced five-cycle in $U$. The proof of
\ref{early:cyclecover} uses only $\chi(D)\geq5$, by \ref{mark:private}.
Thus we can number the vertices cyclically
$0,1,2,3,4$ so that three markers $i,j,k$ have respective traces
$02,03,14$, where $02$ denotes $\{0,2\}$, and similarly for the others.
Then $p$ sees all three markers. Indeed, if it sees none, any marker
in $P(p)$ misses the ends of some edge of the cycle, giving three
private markers on that edge and $p$. If $p$ sees exactly one marker,
use the edge $34$, $12$ or $23$ according as this marker is $i$,
$j$ or $k$ for the same contradiction. If $p$ sees two markers, they
are a good pair, and the remaining marker has a neighbour on the
cycle outside their union of neighbourhoods. The rule then applies.

Each of $1,2,3,4$ sees just one of $i,j,k$. The other two form a
good pair at $p$; hence
\[
 P(v)\subseteq P(p)\qquad (v=1,2,3,4).
\]
If $w\in N_U(p)$, then $w$ misses some $q\in\{1,2,3,4\}$:
otherwise it misses $0$ by $\chi(U)\leq3$, and the active vertex
$0$ misses the triangle $w,2,3$, contrary to \ref{five:triangle}.
Now $P(q)\subseteq P(p)$, whereas $P(w)$ is disjoint from $P(p)$.
By \ref{mark:private} there is an edge in $N_D(w)\cap N_D(q)$.
At least one end $d$ misses $p$, for otherwise the two ends,
together with $p,w$, would form a $K_4$.

Since $d$ sees $q$, either it sees the whole path $1$--$2$--$3$--$4$
or it distinguishes the ends of some edge $uv$ of the path.
In the first case $1$--$d$--$3$--$j$--$p$--$i$ is an induced $P_6$.
In the second, let $d$ see $u$ and miss $v$. Of the three markers
$i,j,k$ one, say $h$, sees $v$, and another, $h'$ say, misses both
ends. But then $d$--$u$--$v$--$h$--$p$--$h'$ is an induced $P_6$.
This proves that $p$ has no neighbour in $U$.

Consequently an active $z$ cannot miss an induced five-cycle in $U$,
nor can it miss a triangle by \ref{five:triangle}. A shortest odd
cycle in $U\setminus N_U(z)$ would have to be one of these two.
\end{proof}

\subsection{Isolated vertices of the boundary}

Now assume, contrary to \ref{five:main}, that there is a good pair
but that no triangle in $U$ contains a good vertex. We retain all
the other hypotheses of \ref{five:main} for the rest of the section.

\begin{lemma}\label{five:isolate}
The graph $H[U]$ has no isolated vertex.
\end{lemma}

\begin{proof}
Let $Y$ be the set of isolated vertices of $H[U]$, and suppose
$y\in Y$. Choose a triangle $abc$ in $U$ and markers $i,j,k$
of $a,b,c$ respectively. By \ref{five:triangle} every vertex of
$Y$ sees all three markers, so any two of $i,j,k$ form a good pair.
Let $C$ consist of the vertices of $U\setminus Y$ seeing at most one
of $i,j,k$, and put $B=(U\setminus Y)\setminus C$. The triangle
lies in $C$, and by \ref{five:triangle} every other vertex of $C$
has a neighbour on it. In particular $C$ is connected.
The set $B$ is stable since any two of its members share a marker.
Every vertex of $B$ sees a vertex of the triangle, so the possible
types are $B_a,B_b,B_c$, where a vertex of $B_a$ sees $a,j,k$ and
misses $b,c,i$, and likewise cyclically. Write $C_i=C\cap S_i$ and
define $C_j,C_k$ similarly. Each $u\in C$ misses two of the three
markers, so $P(u)\subseteq P(y)$ by the rule.

Put $E=D\setminus N_D(y)$. Then $E$ is anticomplete to $C$. Indeed,
a vertex $d\in E$ seeing $C$ cannot be complete to it, and hence
there is an edge $uv$ in $C$ with $d$ seeing just $u$. Take
$\ell\in P(v)$, and choose $h$ among $i,j,k$ missing $u,v$.
Then $d$--$u$--$v$--$\ell$--$y$--$h$ is an induced $P_6$.

In fact $E$ is stable. Otherwise a component of $E$ containing an
edge is not a module of $H$, so there is an edge $de$ in it and an
outside vertex $f$ seeing just $e$. The only possibilities for $f$
give the following induced paths, renaming the triangle as necessary:
\[
\begin{array}{ll}
 f\in N_D(y),\ fa\notin E(H): & d,e,f,y,i,a;\\
 f\in Y:                    & d,e,f,i,a,b;\\
 f\in B_a:                  & d,e,f,a,i,y.
\end{array}
\]
In the first case $f$ must miss some vertex of the triangle.

Let $B^+$ be the members of $B$ with a neighbour in $E$. Each
$p\in B_a\cap B^+$ satisfies $N_U(p)\subseteq C_i$. For take
$d\in E$ adjacent to $p$. A neighbour $v$ of $p$ in $U$ belongs to
$C$; if $v$ misses $i$, take $\ell\in P(v)$ and obtain the induced
path $d$--$p$--$v$--$\ell$--$y$--$i$.

It is enough to colour $U$ with $5,6,7$, avoiding $7$ on $Y\cup B^+$.
For then we give $E$ colour $7$ and use $1,\ldots,4$ on the
triangle-free set $N_D(y)$ and on every module. Give $Y$ colour $5$.
If $B^+$ is empty we are done by $\chi(U)\leq3$.

Otherwise choose $p\in B^+$, say in $B_a$. Since
$N_U(p)\subseteq C_i$, \ref{five:cycle} shows that
$U\setminus C_i$ is bipartite. Thus we can give the stable set
$C_i$ colour $7$ and the rest of $U$, including $Y\cup B^+$,
colours $5,6$.
\end{proof}

\subsection{The neighbours of a good vertex}

Fix a good pair $i,j$ and put
\[
 A=S_i\setminus S_j,\qquad B=S_j\setminus S_i,\qquad
 Z=S_i\cap S_j,\qquad V_0=S_i\cup S_j.
\]
Use the $q$ groups of \ref{six:two}; call a group meeting both
$A$ and $B$ a \emph{block}. For any $z\in Z$ put
\[
 W_z=N_U(z),\quad D_1=N_D(z),\quad D_0=D\setminus D_1,\qquad
 R_z=(D\cup U)\setminus(V_0\cup N_H(z)).
\]
Since $z$ is good, no triangle of $H[U]$ contains $z$. Thus $W_z$
is stable, and by \ref{five:isolate} it is nonempty. Also $R_z$
is bipartite by \ref{mark:good}, and $D_0\subseteq R_z$.

We shall use the following colouring several times. Colour $D_1$
with $1,2,3$ by \ref{ind:edge}, give $W_z$ colour $7$, and colour
$V_0$ with $4,5$. It suffices to colour $R_z$ with $4,5,6,7$,
respecting this colouring and using $7$ only on vertices of $D_0$.
To see why, consider a marker. If it misses $W_z$, its neighbours
have colours in $\{4,5,6\}$, since it misses $D$. Otherwise it
misses $z$, and by \ref{mark:good} all its neighbours outside $V_0$
belong to $W_z$. In this case it sees only $4,5,7$. Either way
we have four colours left for its module.

If $q=2$, \ref{six:two} gives a choice of $z$ and a colouring of
$V_0\cup R_z$ with $4,5,6$, using only $4,5$ on $V_0$.
We may therefore assume that $q\geq3$.

\begin{lemma}\label{five:diagonal}
For each $z\in Z$ some marker $m$ is complete to $W_z$.
Moreover, $D_1$ contains an induced five-cycle $Q$ such that
every vertex of $W_z$ sees a diagonal of $Q$, and three of
these diagonals cover $Q$.
\end{lemma}

\begin{proof}
Put $Y=N_{D_1}(W_z)$. We would like to use one of the three
colours of $D_1$, say $3$, on all of $W_z$. For this it is enough
to keep $3$ off $Y$. Suppose that $Y$ is bipartite, and colour it
with $1,2$, giving $1$ to all its isolated vertices. We shall see
that this colouring extends to $D_1$.

Let $K$ be a component of $D_1\setminus Y$. If $K$ is a singleton,
give it colour $3$. If it misses $Y$, we have all three colours at
our disposal, and we know already that $D_1$ is three-colourable.
So suppose $K$ contains an edge and $y\in Y$ sees $K$. Choose
$t\in W_z$ seeing $y$. For any $k\in P(t)$ the path
$k$--$t$--$y$ gives $y$ a short contact with $K$. Since
$D_1\cup W_z$ is triangle-free (all its vertices see $z$), both
$N_K(y)$ and $K\setminus N(y)$ are stable, the latter by the short
contact. Thus two colours suffice for $K$.

We claim that $y$ is isolated in $H[Y]$. For suppose $y'$ is a
neighbour of $y$ in $Y$, and choose $s\in W_z$ seeing $y'$. Then
$t$--$y$--$y'$--$s$ is an induced path, by triangle-freeness and
the stability of $W_z$. Some marker $k$ sees both $s,t$, since
otherwise we could extend this path at both ends by markers.
Take $v\in K$ seeing $y$ and a neighbour $v'$ of $v$ in $K$.
Now $y$ misses $v'$ and $s,t$ miss $K$, so
$s$--$k$--$t$--$y$--$v$--$v'$ is an induced $P_6$, a contradiction.
This proves the claim. Hence every neighbour of $K$ in $Y$ was
given colour $1$, and we may use $2,3$ on $K$.

We can now give $W_z$ colour $3$ as proposed. Use $4,5$ on $D_0$
and $6,7$ on $U\setminus W_z$ by \ref{five:cycle}. Since the only
colours on $U$ are $3,6,7$, we can use $1,2,4,5$ on every module,
a contradiction.

Thus $Y$ is not bipartite. A shortest odd cycle $Q$ in $Y$ has
length five, since $Y$ is triangle-free and $P_6$-free. Number its
vertices modulo five. For $u\in W_z$ the set $N_Q(u)$ is stable,
and cannot be a singleton: a marker of $u$, then $u$, then four
consecutive vertices of $Q$ starting at the unique neighbour would
induce a $P_6$.

The nonempty traces of $W_z$ on $Q$ are therefore diagonals, and
by the choice of $Y$ they cover $Q$. Take a minimal such cover.
In the cycle of diagonals it consists of a two-edge path and a
disjoint edge. Thus, renumbering if necessary, there are $p,r,s\in W_z$
with traces $02,13,24$ respectively.

The two paths
$3$--$r$--$1$--$0$--$p$ and $0$--$p$--$2$--$3$--$r$
show that $P(p)=P(r)$: a marker distinguishing $p,r$ would extend
one of them to an induced $P_6$. Reflection about $2$ gives
$P(r)=P(s)$. Write $P$ for their common profile.

We would like to take for $m$ any member of $P$. Let us see what
this entails. Take $u\in W_z$, and suppose first that $u$ sees
some $k\in P$. Then $u$ sees $Q$, for otherwise
$u$--$k$--$p$--$0$--$4$--$3$ is an induced $P_6$. We claim that
$u$ sees all of $P$. For suppose it misses $\ell\in P$.
If $t\in\{p,r,s\}$ misses both ends of an edge $vv'$ of $Q$,
so does $u$: otherwise, naming the end seen by $u$ first, we have
the induced path $\ell$--$t$--$k$--$u$--$v$--$v'$.
But $s$ misses $01$ and $p$ misses $34$, leaving only $2$ for $u$,
whereas $u$ sees a diagonal. This proves the claim.

It remains to show that $u$ cannot miss all of $P$. Suppose it
does, and choose $n\in P(u)$ and $m\in P$.
If $u$ sees $v\in Q$, take a neighbour $v'$ of $v$ on $Q$ and
$t\in\{p,r,s\}$ seeing $v'$. Then $n$--$u$--$v$--$v'$--$t$--$m$
is an induced $P_6$. Hence $u$ misses $Q$.

By \ref{mark:private} there is an edge $de$ in $N_D(p)\cap N_D(u)$.
Both ends see $r,s$ as well, for if $d$ misses $t\in\{r,s\}$ we
have $t$--$m$--$p$--$d$--$u$--$n$. Also $d$ sees an end of every
edge $vv'$ of $Q$: otherwise choose $t\in\{p,r,s\}$ seeing $v$
and use $n$--$u$--$d$--$t$--$v$--$v'$. The same holds for $e$.
Thus $d,e$ each see at least three vertices of $Q$. A common
neighbour on $Q$, together with its neighbour in $\{p,r,s\}$ and
$d,e$, gives a $K_4$.
\end{proof}

\subsection{A component at a block}

\begin{lemma}\label{five:block}
Let $z\in Z$ and let $K$ be a component of $R_z$ containing an edge.
If $K$ has a neighbour in a block, then $K\subseteq D_0$ and $K$ is
anticomplete to $W_z$.
\end{lemma}

\begin{proof}
Choose $a\in A$ and $b\in B$ in such a block. Since $q\geq3$, choose
$r\in A$ and $s\in B$ in two other distinct groups. This is possible
since at most one group is confined to each side. Then
$a$--$s$--$r$--$b$ is an induced path. By \ref{mark:good}, $K$ is
complete to $a,b$ and anticomplete to $r,s$. If a member of $K$
belonged to $U$, it would close the path to an odd cycle in
$U\setminus W_z$, contrary to \ref{five:cycle}. This proves the first
assertion.

Suppose that $t\in W_z$ sees $K$. Choose an edge $de$ of $K$ with
$td$ an edge, and take $m,Q$ as in \ref{five:diagonal}. Since $m$
misses $z$, it sees both or neither of $a,b$: otherwise, up to
symmetry, $m$--$a$--$i$--$z$--$j$--$b$ is an induced $P_6$.
The following restrictions apply to every $u\in W_z$.
\begin{itemize}
\item On the three edges $as,rb,rs$, $u$ must see an end of
each edge missed by $m$. Otherwise $i,j,m$ would be three private
markers. Also $u$ misses every neighbour of $m$.
\item If $u$ sees both $d,e$, then it misses $a,b$ by the
exclusion of $K_4$.
\item If $u$ sees $d$ and misses $e$, it sees both $r,s$; otherwise
use $r$--$i$--$z$--$u$--$d$--$e$ or its reflection. If $m$ misses
$a,b$, then $u$ must also see $a,b$, by
$e$--$a$--$i$--$z$--$u$--$m$ and its reflection.
The same applies with $d,e$ exchanged.
\end{itemize}

Here is the finite check that these conditions imply $\chi(D)\leq4$.
Start with the vertices, in order,
\[
 z,i,j,m,a,r,b,s,t,d,e.
\]
The common edges are
\[
 zi,zj,zt,mt,ia,ir,jb,js,as,rb,rs,de,ad,ae,bd,be.
\]
The remaining edges are given in the table, up to exchanging
$i,j$, $a,b$ and $r,s$ simultaneously. Indeed, if $m$ misses $a,b$
it sees at most one of $r,s$, while if it sees $a,b$ it misses both
$r,s$. Apply the three restrictions to $t$.
\[
\begin{array}{clrrrr}
\toprule
 & \text{Additional edges}&\text{Words}&\text{Orbits}&
      \text{Covered orbits}&\text{Extensions}\\
\midrule
0& td,te,tr,ts               &469&88&40&90\\
1& td,te,ts,mr               &239&68&23&55\\
2& td,ta,tb,tr,ts            &555&136&11&11\\
3& ma,mb,td,te,tr,ts         &342&74&35&81\\
4& ma,mb,td,te,ts            &325&97&36&75\\
5& ma,mb,td,tr,ts            &0&0&0&0\\
\bottomrule
\end{array}
\]

Here and below the three designated markers are $i,j,m$. We test
only the absence of induced $P_6$ and of $K_4$, and three-colourability
of the antineighbourhoods of all triangles and all edges incident
with the three markers. Independent copies are permitted as in
Section~\ref{sec:six}.

First adjoin $Q$ by listing all words of five neighbourhoods on the
eleven vertices. Each must contain $z$, miss the markers, and may
contain any subset of the other seven vertices. Require the edges
of a chordless cycle and the tests just stated at each step. The
first count has a smallest mask in the first position. Retain words
on which $t$ sees a diagonal, up to the dihedral group of the cycle,
reflection of the two sides in rows $0,2,3,5$, and interchange of
$d,e$ in rows $0,1,3,4$. These are the orbits in the table.

There is still a choice to be made even when the word for $Q$ is
fixed. We need three vertices of $W_z$ whose diagonals together
cover $Q$; call them the \emph{witnesses}. No two can give the same
diagonal, for then at most four vertices would be covered. We need
not decide whether $t$ is one of the three: if it is, we take an
independent copy of it for the witness.

For each orbit take its representative word. A witness sees $z,m$,
misses $i,j,t$ and sees a diagonal of $Q$. This leaves us to choose
its neighbours among $a,r,b,s,d,e$, subject to the three restrictions
above. Of the resulting masks take every unordered triple covering
$Q$, adjoining the three vertices as a stable set and applying the
tests as before. In row $0$, for instance, only $40$ of the $88$
orbits admit a triple, but these $40$ give $90$ choices in all.
These are the two counts in the last two columns. Summing the
last column we obtain $312$ bases, each on $11+5+3=19$ vertices.

Fix one such base. We want to colour $D_1$ with $1,2,3$ in such a
way that we can use $3$ again, together with $4$, on the components
of $D_0$ containing an edge.
\begin{enumerate}
\item A vertex of $D$ misses the three markers. Try all subsets of the
other sixteen vertices as its neighbourhood in the base, retaining
as types those that pass the tests. For each pair of types adjoin
the ends of an edge, one of each type. If the tests succeed, join
the two types. We do this also
when the types are equal, putting a loop at a type if two vertices
of that type may be adjacent. A vertex of $D$ in the base has a
type too: use its independent copy in this calculation.
\item A type belongs to $D_1$ if it sees $z$, and to $D_0$ otherwise.
In $D_0$ mark the types incident with a possible edge within $D_0$,
counting loops. For each looped type in $D_1$ we try to add an
induced five-cycle all of whose vertices have that type. No such
cycle passes the tests. The vertices of this type are all neighbours
of $z$, so they induce a triangle-free graph. Since an odd hole of
length at least seven contains an induced $P_6$, the graph is bipartite.
\item Give each type in $D_1$ a list of colours from $\{1,2,3\}$,
two colours for a looped type and one for any other. Distinct types
joined by a possible edge must have disjoint lists. We also forbid
$3$ on the list of any type that may have a neighbour of marked type.
Such lists exist for all $312$ bases. The files are in
\texttt{D5/02\_blocks} for the first three rows of the table and
\texttt{D5/04\_supplement} for the last three, both under \texttt{modules}.
In each directory \texttt{certificate.py} runs the tests for cycles,
covers and types, and checks the lists.
\end{enumerate}
Now colour $D_1$ from the lists, using the two colours of each
looped type on the two sides of its bipartition. Let $K$ be a
component of $D_0$ with an edge. Each vertex of $K$ has a neighbour
in $K$ and so has marked type. Thus $3$ does not occur on
$N_{D_1}(K)$. Since $K$ is bipartite, we may use $3,4$ on $K$ as
intended. Giving $4$ to the isolated vertices of $D_0$ completes
a four-colouring of $D$, contrary to $\chi(D)=5$.
\end{proof}

\subsection{Changing the common neighbour}

\begin{proof}[Proof of \ref{five:main}]
We keep the pair $i,j$ fixed, but shall have occasion to change
its common neighbour $z$. Take any $z\in Z$ and colour $D_1,W_z$
as before. Give $A$ colour $4$ and $B$ colour $5$. Either of
these colours will do for the whole of $Z$ as far as $A,B$ are
concerned. Let us see what the components of $R_z$ require of us.

We can give $6$ to every singleton. If a component with an edge
sees a block, then by \ref{five:block} it lies in $D_0$ and misses
$W_z$. Thus we are free to use $7$ as well as $6$ on it. If it
has no private neighbour at all, we can use $6$ and the colour in
$\{4,5\}$ not given to $Z$.

Only two groups can still matter. These are the set $A_0$ of
vertices in $A$ complete to $B$ and the set $B_0$ of vertices in
$B$ complete to $A$. Each remaining component touches just one of
them. If none touches $B_0$, give $Z$ the colour of $A$, namely
$4$. Then all the remaining components can use $5,6$. Similarly
if none touches $A_0$ we give $Z$ colour $5$ and use $4,6$.

Suppose then that both groups are touched, and let $K_A,K_B$ be
any two nontrivial components of $R_z$ touching $A_0,B_0$ respectively.
We shall show that all such components have the same neighbours in $Z$.

First, no $v\in Z$ is mixed on $K_A$. Choose $r\in A$ and $s\in B$
in distinct groups other than $A_0$. If $v$ sees just one end $d$
of an edge $de$ of $K_A$, then
$r$--$s$--$j$--$v$--$d$--$e$ is an induced $P_6$.
The same argument applies to $K_B$.

Now suppose $v\in N_Z(K_A)\setminus N_Z(K_B)$. Choose $d\in K_A$,
$e\in K_B$, a vertex $b_0\in B_0$ seeing $K_B$, and $r\in A$ in a
third group. Since $v$ is complete to $K_A$ and misses $K_B$,
$d$--$v$--$i$--$r$--$b_0$--$e$ is an induced $P_6$. By symmetry
$N_Z(K_A)=N_Z(K_B)$. This proves the assertion, since $K_A$ and
$K_B$ were arbitrary. If this common neighbourhood is empty, each
remaining component can use $6$ and the colour in $\{4,5\}$ not
used on the group it touches.

Otherwise choose $v$ in the common neighbourhood. We keep $i,j$
and all the private groups, but use $v$ in place of $z$.
Suppose a nontrivial component $K'$ of $R_v$ touches $B_0$.
It is disjoint from $K_A$, since $v$ misses $K'$ and is complete
to $K_A$. Choose $b_0\in B_0$ seeing $K'$ and $r\in A$ in a third
group. Consider again the sequence
$d$--$v$--$i$--$r$--$b_0$--$e$, this time with $d\in K_A$ and
$e\in K'$. Its only possible chord is $de$, so $de$ is an edge
for every such choice of $d,e$. But now an edge of $K_A$ and
an edge of $K'$ form a $K_4$.

By symmetry no nontrivial component of $R_v$ touches $A_0$ either.
Thus, on applying \ref{five:block} with $v$ in place of $z$, we
can give $Z$ either colour. This proves \ref{five:main}.
\end{proof}

\clearpage
\section{Proof of the main result}

\begin{proof}[Proof of \ref{main}]
The example in Section~1 proves the lower bound. For the upper
bound let $G$ be the extremal counterexample chosen in
Section~\ref{sec:reduce}. If $I=\emptyset$, then $G=H$ is prime by
\ref{modules}, and so satisfies \textup{(E)} by \ref{prime:E}.
But then $G$ is seven-colourable by \ref{local}.

Hence there is a marker. By \ref{ind:main} the boundary $U$ contains
an edge, and by \ref{bdy:main} we can colour $U$ with $5,6,7$.
If $\chi(D)\leq4$, we can use $1,2,3,4$ on $D$ and the same four
colours on each $M_i$, since these sets are pairwise anticomplete.
This gives a seven-colouring of $G$.

Thus $\chi(D)\geq5$, and equality holds by \ref{six:main}.
Now \ref{early:main} gives a good pair of markers and a triangle
in $U$, but no triangle of $H[U]$ contains a good vertex.
But by \ref{five:main} some triangle in $U$ does contain a good
vertex, a contradiction.
\end{proof}

\subsection*{Reproducing the finite checks}
Run \file{python3 run.py} in \file{anc/verification} in the source
archive. This runs all eight checks, using the enclosed catalogue and
colouring certificates. The prerequisites are in \file{README.md};
\file{AUDIT.md} identifies the part of the proof checked by each
program. All calculations on the finite sets are exact; they use only
integer arithmetic and tests of adjacency. Section~\ref{sec:finite} explains why a check on
finitely many types suffices for graphs of arbitrary order. We check
the entries of the catalogue of $80$ graphs, but rely on~\cite{CGSZ}
for its completeness.

\paragraph{Use of generative AI}
I used ChatGPT to assist in choosing a single palette that avoids both saturated triangles and marked cycles in $R$ (Section~8.C) and in constructing a stable set $J \subseteq A$ meeting every induced five-cycle in $A$ (Section~11.D). I also used it to help write and test the verification programs, and to polish the exposition. All proofs and computational checks have been independently verified by me.


\begin{thebibliography}{9}
\bibitem{CHM} K.~Cameron, S.~Huang and O.~Merkel,
An optimal $\chi$-bound for $(P_6,\mathrm{diamond})$-free graphs,
\emph{J. Graph Theory} \textbf{97} (2021), 451--465.
\href{https://doi.org/10.1002/jgt.22668}{doi:10.1002/jgt.22668}.
\bibitem{CGSZ} M.~Chudnovsky, J.~Goedgebeur, O.~Schaudt and M.~Zhong,
Obstructions for three-coloring graphs without induced paths on six vertices,
\emph{J. Combin. Theory Ser. B} \textbf{140} (2020), 45--83.
\href{https://doi.org/10.1016/j.jctb.2019.04.006}{doi:10.1016/j.jctb.2019.04.006}.
\bibitem{GHM} S.~Gravier, C.~T.~Ho\`ang and F.~Maffray,
Coloring the hypergraph of maximal cliques of a graph with no long path,
\emph{Discrete Math.} \textbf{272} (2003), 285--290.
\href{https://doi.org/10.1016/S0012-365X(03)00197-3}{doi:10.1016/S0012-365X(03)00197-3}.
\bibitem{HX} X.~Hong and B.~Xu,
Coloring of $(P_6,\mathrm{dart},K_4)$-free graphs,
\emph{Discrete Appl. Math.} \textbf{365} (2025), 223--230.
\href{https://doi.org/10.1016/j.dam.2025.01.034}{doi:10.1016/j.dam.2025.01.034}.
\bibitem{HZZ} S.~Huang, Yidong Zhou and Yuwen Zhou,
A quasi-polynomial $\chi$-bound for $P_6$-free graphs,
\href{https://arxiv.org/abs/2610.33407}{arXiv:2610.33407} (2026).
\bibitem{Myc} J.~Mycielski,
Sur le coloriage des graphs,
\emph{Colloq. Math.} \textbf{3} (1955), 161--162.
\href{https://doi.org/10.4064/cm-3-2-161-162}{doi:10.4064/cm-3-2-161-162}.
\bibitem{Oum} S.-i.~Oum,
Coloring graphs with no long induced path,
\href{https://arxiv.org/abs/2609.08847v3}{arXiv:2609.08847v3} (2026).
\bibitem{RST} B.~Randerath, I.~Schiermeyer and M.~Tewes,
Three-colourability and forbidden subgraphs. II: polynomial algorithms,
\emph{Discrete Math.} \textbf{251} (2002), 137--153.
\href{https://doi.org/10.1016/S0012-365X(01)00335-1}{doi:10.1016/S0012-365X(01)00335-1}.
\bibitem{ZL} Y.~Zhou and K.~Lan,
The optimal $\chi$-bound for $\{P_6,\mathrm{dart},K_4\}$-free graphs,
\href{https://arxiv.org/abs/2607.14667}{arXiv:2607.14667} (2026).
\end{thebibliography}
\end{document}